\documentclass[12pt,reqno,psfig,openbib]{amsart}

\usepackage[pagebackref=true, colorlinks=true, citecolor=blue]{hyperref}
\usepackage{amssymb,amsmath,graphicx,amsfonts,euscript}
\usepackage{fancyhdr}
\usepackage{epsfig}
\usepackage{setspace}
\usepackage{dsfont}
\usepackage{graphics}
\usepackage[all]{xy}
\usepackage{amsmath}
\usepackage{enumitem}
\graphicspath{ {./figures/} }

\usepackage{caption}
\usepackage{subcaption}

\usepackage{soul}

\usepackage{float}

\usepackage{xcolor}

 \usepackage{pst-grad} %
 \usepackage{pst-plot} %

\newtheorem{theorem}{Theorem}[section]

\newtheorem{lemma}[theorem]{Lemma}

\newtheorem{proposition}[theorem]{Proposition} 

\newtheorem{remark}[theorem]{Remark}

\numberwithin{equation}{section}
\numberwithin{figure}{section}
\numberwithin{table}{section}

 \usepackage[left=1.25in,top=1.15in,right=1.25in]{geometry}
\usepackage{verbatim}

\newcommand{\spacer}{\vspace{1.5mm}}
\renewcommand{\epsilon}{\varepsilon}
\newcommand{\ep}{\varepsilon} 
\newcommand{\pa}{\partial}

\newcommand{\tht}{\theta}
\newcommand{\Tht}{\Theta}

\newcommand{\blds}{\boldsymbol}


\begin{document}

\title[FVNN methods for Burgers equations in a square domain]{Finite Volume Neural Networks for viscous Burgers equations in a square domain}

\author[G.-M. Gie]{Gung-Min Gie$^{1, 2}$}

\author[C.-Y. Jung]{Chang-Yeol Jung$^3$}

\author[J. Kim]{Junghwa Kim$^1$}

\address{$^1$ Department of Mathematics, University of Louisville, Louisville, KY 40292}
\address{$^2$ Research Institute of Mathematics, Seoul National University, Seoul, Korea}
\address{$^3$ Department of Mathematical Sciences, Ulsan National Institute of Science and Technology, 
Ulsan 44919, Korea}

\email{{\tt gungmin.gie@louisville.edu}}
\email{{\tt cjung@unist.ac.kr}}
\email{{\tt junghwa.kim@louisville.edu}}

\begin{abstract} 
We develop Finite Volume Neural Network (FVNN) and singular-layer Finite Volume Neural Network (sl-FVNN) methods for stationary viscous Burgers equations in a square domain. 
In the vanishing-viscosity limit, incompatibility between the boundary conditions for the viscous and inviscid limit problems generates thin layers along the outflow sides.  We derive nonlinear boundary layer correctors in local polar coordinates and combine the side profiles near the corners to construct a global composite approximation. 
For the scalar Burgers equation, we establish corrector estimates and justify the asymptotic expansion and vanishing viscosity limit under a stationary stability condition. 
For the vector system, we derive a formally motivated layer construction based on the sequential structure of the side-layer equations. 
The FVNN and sl-FVNN methods use the same finite volume residuals and the same neural network architectures. 
Numerical experiments show that the standard FVNN may fail to resolve thin outflow layers, whereas the sl-FVNN remains stable by incorporating the layer structure  directly into the trial function.
\end{abstract}

\maketitle

\section{Introduction}\label{S.Intro}
We study Finite Volume Neural Network (FVNN) approximations for singularly perturbed Burgers equations in a square domain. 
More precisely,  we 
look for the 2D  
velocity vector field in a square domain $\Omega$, 
$$
\blds{u} = (u,v) : \Omega = (0, 1)^2 \subset \mathbb{R}^2 \rightarrow \mathbb{R}^2,
$$
that satisfies 
the stationary 2D Burgers equations,   
\begin{equation}\label{e:Burgers}
\left\{
\begin{array}{rl}
    \spacer
    - \varepsilon \Delta \blds{u} + (\blds{u}\cdot\nabla)\blds{u}
        = \blds{f}(x,y), 
        &
        \text{ in } \Omega, \\
    \blds{u} = 0, 
        &
        \text{ on } \pa\Omega.
\end{array}
\right.
\end{equation}
Here   
$0<\varepsilon \ll 1$ is a small viscosity parameter and $\blds{f} = (f_1, f_2)$ is a given smooth external force. 
In component form, the system (\ref{e:Burgers})  reads 
\begin{equation}\label{e:Burgers_vector}
\left\{
\begin{array}{rl}
\displaystyle \spacer
- \varepsilon \Delta u + u\,{\partial_x u} 
+ v\,{\partial_y u} 
&= f_1(x,y), 
\quad \text{in } \Omega,
\\
\displaystyle \spacer
- \varepsilon \Delta v + u\, {\partial_x v} 
+ v\, {\partial_y v} 
&= f_2(x,y),
\quad \text{in } \Omega,
\\
u = v &= 0,
\quad \text{on } \partial \Omega .
\end{array}
\right.
\end{equation}

As $\ep \to 0$, the second order elliptic system (\ref{e:Burgers}) formally reduces to a first-order nonlinear transport system. 
Since the reduced system can generally accommodate boundary conditions only on its inflow boundaries, the homogeneous Dirichlet condition imposed on the viscous problem cannot be retained on the whole boundary in the limit problem. The resulting mismatch produces thin viscous boundary layers near the outflow part of the boundary; see, e.g., \cite{book18, HK82, OM08, RST96, SK87}, and \cite{CHJL2023, CJL19} for the Burgers equations. Thus, for small $\ep>0$, the solution remains relatively smooth in the interior while varying rapidly within narrow regions (boundary layers) near the outflow boundary. Resolving these two distinct scales simultaneously becomes increasingly difficult as $\ep$ decreases and constitutes the principal numerical challenge addressed in this article.

Standard neural network methods related to Physics Informed Neural Networks (PINNs) have been used extensively to approximate solutions of partial differential equations; see, e.g., 
\cite{KKLPWY21, KZK19, LLF98, LMMK21, LPYWVJ21, MZK20, GLK19, RPK19, WTP21, YMK21}.
\par
Over the past few years, PINNs and related methods have been developed in several directions; see, e.g., the recent reviews \cite{BWJ25, CDGRRP22, MPGVK25, TOVZDWK24}. These developments include new network architectures, such as networks with hard constraints \cite{LPYWVJ21} and physics-informed Kolmogorov--Arnold networks \cite{TOVZDWK24}, residual-based adaptive sampling of the collocation points \cite{WZTKL23}, and training strategies that balance the terms of the loss function \cite{WTP21, WYP22}. For multiscale and singularly perturbed problems, analytic information on the solution has been used in the loss function or in the training procedure, for example, through a parameter asymptotic strategy \cite{Tony9} or through the inner and outer expansions in theory-guided PINNs \cite{ACD}.
\par
However, when a solution contains thin boundary layers, a standard neural network trained through the loss function alone may have difficulty learning the smooth interior behavior and the steep layer behavior simultaneously; 
see, e.g., \cite{ACD, pinn_bl01, Tony9, CF21, pinn_lim, FSF22, FT20, RB19}. 
In contrast, singular-layer neural network constructions, introduced recently in, 
e.g., \cite{CGHJ_Burgers, CGHJ_PPF, GHJ, GHJ25, GHJL, GHJM, GJK26, GK26, JKN25, MGHJ}, incorporate analytic information about the boundary layers directly into the ansatz. 
The trainable neural network then approximates primarily the smoother remainder, which improves the stability and accuracy of the approximation even for small values of $\ep$.

Following the methodology in {  
\cite{GJK26, GK26}}, 
the present work develops semi-analytic neural network methods for stationary Burgers equations in a square domain. 
We introduce Finite Volume Neural Networks (FVNNs) and their semi-analytic modification called singular-layer Finite Volume Neural Networks (sl-FVNNs). 
The FVNN approximation uses a standard neural network satisfying the homogeneous boundary condition through a hard constraint. 
The sl-FVNN approximation modifies this construction by adding explicitly derived boundary layer correctors near the outflow sides. 
The correctors are obtained from matched asymptotic analysis and are written in local polar coordinates near the four corners of the square. This allows us to describe both side layers and their corner interactions in a unified way.
\par
The relation of the present work to our previous works is as follows. The sl-PINN methods in \cite{GHJ25, GHJM} embed explicit side and corner layer correctors into the trial function, where the amplitudes of the correctors are given by the boundary traces of the trainable network. The sl-PINN method for the Burgers equation in \cite{CGHJ_Burgers} uses a nonlinear layer profile whose amplitude and decay rate both depend on the network. The FVNN and sl-FVNN were introduced in \cite{GK26} for one-dimensional problems and extended in \cite{GJK26} to linear reaction-diffusion and convection-diffusion equations in a rectangle, with a finite volume residual in place of the pointwise residual of PINNs. Compared with these works, the new ingredients of the present article are the nonlinear correctors for the two-dimensional stationary Burgers equations in local polar coordinates and the analysis of the resulting expansion for the scalar equation. The relation of the finite volume residual to the control volume PINNs \cite{PMTWLTC22} and to the finite volume neural networks of \cite{KPOONB22} is explained in Remark \ref{rem:CV_burgers}.
\par

We begin with the scalar stationary Burgers equation in (\ref{e:Burgers_scalar}) below. 
This scalar model captures the main singular perturbation mechanism while allowing a clear  boundary layer analysis. 
In the regime considered in this article, the reduced limit solution is assumed to be smooth and strictly negative in the domain; see (\ref{inflow}). 
Under this sign condition, the sides $x=1$ and $y=1$ serve as inflow boundaries for the reduced first-order equation, whereas the sides $x=0$ and $y=0$ are outflow boundaries where viscous layers appear.

Following the idea in { 
\cite{GHJ25, GJK26}},  the scalar boundary layer correctors are constructed using local polar coordinates near the vertices of the square. The resulting correctors are combined by simple interpolation and partition functions to produce a global composite approximation satisfying the homogeneous boundary condition on $\pa \Omega$.  
In these works, the numerical experiments showed the effectiveness of the same type of corner correctors, but a rigorous convergence analysis was not provided. One of the main contributions of the present article is to establish corrector estimates and justify the resulting composite asymptotic expansion for the scalar Burgers equation under a stationary stability condition; see Theorem \ref{thm:scalar}, which gives the rate $\ep^{1/2}$ in $L^2$ away from the inflow corner $(1,1)$ and the rate $\ep^{1/3}$ in $L^2(\Omega)$.

We then extend the singular-layer construction to the full vector Burgers system. The vector problem is more complicated because the boundary layer equations are coupled and nonlinear. However, in the square geometry considered here, the layer systems have a triangular structure along each side. 
This allows us to construct explicit vector-valued correctors, whose two components share a decay rate determined by the normal transport coefficient, and to formulate the corresponding sl-FVNN approximation.
The present paper develops the rigorous boundary layer convergence analysis only for the scalar equation, while the vector case is treated at the level of layer construction and numerical approximation.

As the main computational part of this article, 
we compare standard FVNN approximations with the proposed sl-FVNN approximations for both scalar and vector stationary Burgers equations. 
The numerical experiments lead to a few main conclusions. 
First, standard FVNN approximations are effective when the solution is relatively regular but fail in most or all runs for $\ep\leq10^{-3}$ in our experiments, where the outflow layers are not resolved by the control volumes, even with more control volumes, neurons, or hidden layers.
Second, the sl-FVNN, whose trial function contains the layer correctors, gives stable approximations for $\ep$ down to $10^{-6}$ and, for the limit solution in (\ref{e:u0_example}), which satisfies the assumptions of Theorem \ref{thm:scalar}, its $L^2(\Omega)$ error with respect to the limit solution decreases at the rate $\ep^{1/2}$. Third, for very small $\ep$, the error of the sl-FVNN is dominated by the approximation and optimization errors of the network in the interior.
These observations demonstrate the broader value of combining asymptotic analysis with finite volume residual losses for multiscale nonlinear problems.

The paper is organized as follows. 
In Section \ref{S.BL_analysis}, we derive the scalar boundary layer correctors and state the required corrector estimates and the scalar convergence theorem. We also present the vector-valued corrector construction and explain the additional analytical difficulties associated with the vector convergence problem. 
In Section \ref{S.Comp}, we introduce FVNN and sl-FVNN approximations for the scalar and vector Burgers equations and present numerical experiments illustrating the effectiveness of the singular-layer ansatz. 
Appendix \ref{app:coercivity} contains the proofs of Lemma \ref{l:tht_est} and Theorem \ref{thm:scalar}.

\section{Stationary 2D Burgers equations}\label{S.BL_analysis}

\subsection{Stationary scalar Burgers equation}\label{S.Burgers_scalar} 

We consider first the simplified scalar  version of \eqref{e:Burgers} with $u=v$ in the form, 
\begin{equation}\label{e:Burgers_scalar}
\left\{
\begin{array}{rl}
\spacer
- \varepsilon \Delta u
+
u ({\partial_x  } 
+{\partial_y  } ) u
= f,
& \text{in } \Omega = (0, 1)^2, \\ 
u = 0,
& \text{on } \partial\Omega,
\end{array}
\right.
\end{equation}
where   
$0<\varepsilon \ll 1$ is the small viscosity parameter  and ${f}$ is a prescribed smooth function.  
For each fixed $\ep>0$, the problem (\ref{e:Burgers_scalar}) has at least one weak solution $u\in H^1_0(\Omega)$; see Remark \ref{rem:thm_scalar}(i). We are interested in the asymptotic behavior of solutions $u$ as the parameter $\ep$ tends to zero.

As our primary interest is the singularly perturbed regime in which the viscous
solution $u=u^\varepsilon$ of (\ref{e:Burgers_scalar}) develops boundary layers as
$\varepsilon \to 0$, 
we restrict our attention to the case where
the corresponding limit solution at the vanishing viscosity $\ep=0$, denoted by $u^0$, is smooth up to the boundary
and strictly negative in $\Omega$; that is,
\begin{subequations}\label{inflow}
\begin{align}
&u^0 \in C^2(\overline{\Omega}),\\
&u^0(x,y) < 0
\quad \text{in } \Omega .
\end{align}
\end{subequations}

The corresponding limit  problem is  obtained by formally
setting $\varepsilon=0$ in (\ref{e:Burgers_scalar}): 
\begin{equation}\label{e:Burgers_scalar_inviscid}
\left\{
\begin{array}{rl}
\spacer
u^0 \, {\partial_x u^0} 
+ u^0 \, {\partial_y u^0} 
= f,
& \text{in } \Omega = (0, 1)^2, \\ 
u^0 = 0,
& \text{at } x = 1, \, y=1, \,\, (\text{inflow boundaries}). 
\end{array}
\right.
\end{equation}
Since $u^0<0$, the sides $x=1$ and $y=1$ are the inflow boundaries for the reduced first-order equation, whereas $x=0$ and $y=0$ are the outflow boundaries.
\par
The reduced problem (\ref{e:Burgers_scalar_inviscid}) can be solved along the characteristic lines $x-y=\text{const}$. Writing it in the form $(\partial_x+\partial_y)\bigl((u^0)^2/2\bigr)=f$ and integrating from the inflow boundary, we find
\begin{equation}\label{e:u0_formula}
\bigl(u^0(x,y)\bigr)^2
=
-2\int_0^{1-\max\{x,y\}} f(x+s,\,y+s)\,ds .
\end{equation}
Hence, if $f<0$ in $\Omega$, the reduced problem (\ref{e:Burgers_scalar_inviscid}) has exactly one solution that is negative in $\Omega$, namely the negative root of (\ref{e:u0_formula}), and the sign condition in (\ref{inflow}) selects this branch. The smoothness of $u^0$ up to the boundary depends on $f$. If $u^0\in C^1(\overline{\Omega})$, then $f=u^0(\partial_x+\partial_y)u^0$ vanishes on the inflow sides $x=1$ and $y=1$, since $u^0=0$ there.
\par

The viscous solution $u = u^\ep$ satisfies the homogeneous Dirichlet condition on the entire boundary, but the limit solution $u^0$ generally does not vanish on the outflow sides. 
The mismatch
$$
u - u^0 = -u^0 \neq 0, \quad \text{ on the outflow boundaries at } x = 0, \, y = 0, 
$$
produces viscous boundary layers adjacent to these two sides.
Without assumption \eqref{inflow}, additional characteristic or parabolic
boundary layers may arise. For instance, in the linearized Burgers
equations (convection–diffusion equations), parabolic boundary layers
appear; see, e.g.,  \cite{GJK26}.
\smallskip

We assume further that the limit solution $u^0$ satisfies the stationary stability
condition,
\begin{equation}\label{e:stability_condition}
(\partial_x+\partial_y)u^0\ge \sigma_0\,r_3
\qquad
\text{in } \Omega ,
\qquad
r_3(x,y):=\sqrt{(x-1)^2+(y-1)^2},
\end{equation}
for some constant $\sigma_0>0$ independent of $\varepsilon$, where $r_3$ denotes the distance to the inflow corner $(1,1)$.
This technical condition is used in the boundary layer analysis below to close the stationary energy estimate, and it compensates for the lack of a time derivative in the stationary problem (\ref{e:Burgers_scalar}).
\par
Note that, since $u^0=0$ on both inflow sides, we have $\nabla u^0=0$ at the inflow corner $(1,1)$, and hence $(\partial_x+\partial_y)u^0$ vanishes there. This is why the weight $r_3$ appears in (\ref{e:stability_condition}). For example, the functions
\begin{equation}\label{e:u0_example}
u^0(x,y)=-(1-x)(1-y),
\qquad
f(x,y)=-(1-x)(1-y)(2-x-y),
\end{equation}
satisfy (\ref{e:Burgers_scalar_inviscid}), (\ref{inflow}), and (\ref{e:stability_condition}) with $\sigma_0=1$, since $(\partial_x+\partial_y)u^0=(1-x)+(1-y)\geq r_3$.
\par
\bigskip
 
We emphasize here that the construction of boundary layer correctors near a corner 
is nontrivial even for linear
convection--diffusion equations, where boundary layers generated along adjacent
sides interact near polygonal corners.  
For the Burgers equation considered in this article, 
the situation is more delicate because the convection term is nonlinear: 
the
boundary layer equations themselves are nonlinear, and their profiles depend on
the reduced solution $u^0$.

\bigskip

\noindent
{\bf Local coordinates near the vertices.} 
To analyze the boundary layers associated with the equation (\ref{e:Burgers_scalar}) in the square domain $\Omega = (0, 1)^2$, 
we set the vertices $P_i$ and boundaries $\Gamma_i$, $1 \leq i \leq 4$, as 
\begin{equation}\label{e:Points}
\begin{array}{l}
    P_1 = (0, 0), 
    \quad
    P_2 = (1, 0), 
    \quad
    P_3 = (1, 1), 
    \quad
    P_4 = (0, 1),
\end{array}
\end{equation}
and 
\begin{equation}\label{e:Boundaries}
    \Gamma_i = \overline{P_{i} P_{i+1}}, 
    \quad
    1 \leq i \leq 4, 
    \quad
    \text{with }
    P_5 = P_1.
\end{equation} 
{We also set
\begin{equation}\label{e:Tri_boundary}
    L_i = \overline{P_{i-1} P_{i+1}}, 
    \quad 
    1 \leq i \leq 4, 
    \quad
    \text{with }
    P_0 = P_4, \,
    P_5 = P_1.
\end{equation}
}

Near each vertex $P_i = (x_i, y_i)$, $1 \leq i \leq 4$,  
we introduce local polar coordinates $(r_i, \eta_i)$ by  
\begin{equation}\label{e:polar_coordinates}
r_i=\sqrt{(x-x_i)^2+(y-y_i)^2},\qquad
\eta_i=\operatorname{atan2}(y-y_i,x-x_i)\ (\mathrm{mod}\ 2\pi),  
\end{equation}
with 
\begin{equation}\label{e:polar_coordinates_1}
0 < r_i < 1, \qquad
\dfrac{\pi}{2} (i-1) = \eta_{i, L} 
    < 
        \eta_i 
            <
                    \eta_{i, R} = \dfrac{\pi}{2} i,
\end{equation}
so that %
\begin{align}\label{e:polar_coordinates_2}
x &= x_i + r_i \cos \eta_i, \quad
y = y_i + r_i \sin \eta_i.
\end{align} 
Here and below, $\Omega_i$ denotes the local sector near the vertex $P_i$ in which
the polar coordinates $(r_i,\eta_i)$ are used;  
\begin{equation}\label{e:Omega_i}
\Omega_i
:=
\left\{
(x,y)\in\Omega:
0<r_i<1,\ 
\eta_{i,L}<\eta_i<\eta_{i,R}
\right\}.
\end{equation}

The differential operators appearing in (\ref{e:Burgers_scalar}) are written in terms of $(r_i,\eta_i)$ near $P_i$, $1 \leq i \leq 4$,  as 
\begin{equation}\label{pol_op}
\begin{array}{c}
\displaystyle \spacer
\pa_x
    =
    \cos\eta_i\,
    \pa_{r_i}%
    -
    \frac{\sin\eta_i}{r_i}\,
    \pa_{\eta_i} %
\qquad
\pa_y %
    =
    \sin\eta_i \, 
    \pa_{r_i} %
    +
    \frac{\cos\eta_i}{r_i}\,
    \pa_{\eta_i}%
\\
\displaystyle
\Delta
    =
    \pa^2_{r_i}%
    +
    \frac{1}{r_i}
    \pa_{r_i}%
    +
    \frac{1}{r_i^2}
    \pa^2_{\eta_i}. %
\end{array}
\end{equation}
Conversely, we also have 
\begin{equation}
\begin{array}{c}
\displaystyle
\pa_{r_i} %
    =
    \cos\eta_i \,
    \pa_x %
    +
    \sin\eta_i \,
    \pa_y %
\qquad
\frac{1}{r_i}
\pa_{\eta_i} %
    =
    -\sin\eta_i \,
    \pa_x %
    +
    \cos\eta_i \,
    \pa_y. %
\end{array}
\end{equation}

In this local representation, $r_i$ is used as the tangential-like/radial variable along the adjacent side, 
while $\eta_i$ is the normal/angular variable. 
In fact, the small boundary layer scale near each outflow boundary is measured by the stretched variable $r_i \, \zeta_i/\ep$ where $\zeta_i$ denotes the angular distance ($\eta_i - \eta_{i, L}$ or $\eta_{i, R} - \eta_i$) from the corresponding outflow side.
\bigskip

\noindent
{\bf Elementary scalar layer profiles.} 
{To explain the technical difficulties in managing the boundary layer near each side $\Gamma_i$ and their interactions near the corners at the same time,} 
we first focus our analysis near the corner at $(0, 0)$:
 
In a sector centered at $P_1 = (0,0)$ with angular interval $(0, \pi/2)$, 
we temporarily write $(r_1, \, \eta_1) = (r, \, \eta)$ so that 
$0< r < 1$ and 
$\eta_L = 0 < \eta < \eta_R = \pi/2$.  
Then the equation \eqref{e:Burgers_scalar} is written as 
\begin{align}
-\varepsilon
\left(
\pa^2_r u %
+
\frac{1}{r}
\pa_r u %
+
\frac{1}{r^2}
\pa^2_\eta u %
\right)
+
u\left(
(\cos\eta+\sin\eta)
\pa_r u %
+
\frac{\cos\eta-\sin\eta}{r}
\pa_\eta u %
\right)
=
f.
\end{align}

\medskip

To balance the discrepancy between the values of $u$ and $u^0$ at $\eta=\eta_L = 0$, i.e., along the side $\Gamma_1 = \overline{P_1P_2}$ at $y = 0$, 
we 
follow the approach in \cite{CJL19, book18, GJK26},   
and seek an asymptotic expansion of $u$ as 
\begin{align}\label{e:expansion_u}
u \sim u^0 + \bar{\theta}, 
\end{align}
where the corrector $\bar{\theta}$ 
resolves the mismatch between $u$ and $u^0$ on $\eta = \eta_L = 0$.

Performing a matched asymptotic analysis of the difference between the two equations (\ref{e:Burgers_scalar}) and (\ref{e:Burgers_scalar_inviscid}), we find that the 
size of the boundary layers near $y = 0$ is of order $\ep$. Then, keeping the leading angular diffusion and angular transport terms in the difference equation,  
we find that 
the leading-order boundary layer profile
$\bar{\theta}=\bar{\theta}(r,{\eta})$
satisfies the asymptotic boundary layer equation, 
\begin{align}\label{obl_0}
\begin{cases}
-\dfrac{\varepsilon}{r^2}
\pa^2_{\eta} \bar{\theta}
+
\left(
u^0|_{\eta=\eta_L}
+
\bar{\theta}
\right)
\dfrac{\cos\eta_L - \sin\eta_L}{r}
\pa_\eta \bar{\theta}
=0,
\quad 
\eta > \eta_L=0, 
\\ 
\bar{\theta}
=
-\,u^0|_{\eta=\eta_L},
\qquad \text{at } \eta=\eta_L=0,
\\ 
\bar{\theta}\rightarrow 0,
\qquad \text{as } { {\eta}}\rightarrow\infty .
\end{cases}
\end{align}

Since $u^0<0$, the profile of $\bar{\theta}$ decays into the interior. Its explicit form is given by 
\begin{subequations}\label{theta0_explicit_bar}
\begin{align}
\bar{\theta}(r,\eta)
=
\frac{
2\bigl(-u^0|_{\eta=\eta_L}\bigr)
\exp \bigl({ M_L}(\eta-\eta_L)\bigr)
}{
1+\exp \bigl({ M_L}(\eta-\eta_L)\bigr)
},
\\
{ M_L}
=
\frac{
\bigl(u^0|_{\eta=\eta_L}\bigr)
\bigl(-\sin\eta_L+\cos\eta_L\bigr)r
}{\varepsilon}.
\end{align}
\end{subequations}

\medskip

Next, to resolve the discrepancy $u-u^0$ at $\eta=\eta_R = \pi/2$, i.e., along the side $\Gamma_4 = \overline{P_4P_1}$ at $x = 0$, 
we introduce the right-side corrector $\tilde{\theta}=\tilde{\theta}(r,{\eta})$, which satisfies 
\begin{align}\label{obl_1}
\begin{cases}
-\dfrac{\varepsilon}{r^2}
\pa^2_\eta \tilde{\theta}
+
\left(
u^0|_{\eta=\eta_R}
+
\tilde{\theta}
\right)
\dfrac{-\sin\eta_R+\cos\eta_R}{r}
\pa_\eta \tilde{\theta}
=0,
\quad 
\eta < \eta_R = \pi/2, 
\\ 
\tilde{\theta}
=
-\,u^0|_{\eta=\eta_R},
\qquad \text{at } \eta=\eta_R = \pi/2,
\\ 
\tilde{\theta}\rightarrow 0,
\qquad
\text{as } {{\eta}}\rightarrow - \infty .
\end{cases}
\end{align} 

Because $\sin\eta_R-\cos\eta_R \neq 0$ for $\eta_R = \pi/2$,   
the explicit expression for $\tilde{\theta}$ is given by
\begin{subequations}\label{theta0_explicit_tilde}
\begin{align}
\tilde{\theta}(r,\eta)
=
\frac{
2\bigl(-u^0|_{\eta=\eta_R}\bigr)
\exp \bigl({ M_R}(\eta_R-\eta)\bigr)
}{
1+\exp \bigl({ M_R}(\eta_R-\eta)\bigr)
},
\\
{ M_R}
=
\frac{
\bigl(u^0|_{\eta=\eta_R}\bigr)
\bigl(\sin\eta_R-\cos\eta_R\bigr)r
}{\varepsilon}.
\end{align}
\end{subequations}

For each vertex $P_i$, the same construction is carried out in the local coordinates $(r_i, \eta_i)$. 
The left-side and right-side elementary profiles are denoted by 
\begin{equation}\label{e:tht_i_L_R}
    \bar{\theta}_i 
    \quad
    \text{ and }
    \quad
    \tilde{\theta}_i, 
\end{equation}
where 
$\bar{\theta}_i$ is associated with the side $\eta_i = \eta_{i, L}$ and
$\tilde{\theta}_i$ is associated with the side $\eta_i = \eta_{i, R}$.
We combine the two local side correctors near $P_i$ by the linear angular interpolation,
\begin{equation}\label{e:tht_i}
      \theta_i (r_i, \eta_i)
        = 
            { 
            \Big( i -  \dfrac{2}{\pi} \eta_i \Big)
            \bar{\theta}_{i} (r_i, \eta_i)
            +
            \Big( 1 - i + \dfrac{2}{\pi} \eta_i \Big)
            \tilde{\theta}_{i} (r_i, \eta_i)
            .
            }
\end{equation}
The coefficient of $\bar{\theta}_{i}$ is equal to $1$ on $\eta_i = \eta_{i, L}$ and $0$ on $\eta_i = \eta_{i, R}$. 
The coefficient of $\tilde{\theta}_{i}$ has the opposite behavior. 
Hence the two side correctors do not interfere with each other at the endpoints of the local angular sector.

\bigskip
In the present setting of the square domain, however, this construction simplifies considerably.
Indeed, since the limit solution satisfies the boundary condition in (\ref{e:Burgers_scalar_inviscid}), 
there is no mismatch between $u$ and $u^0$ on the inflow
boundaries $\Gamma_2$ and $\Gamma_3$.  
Hence the correctors
associated with these two sides vanish identically:
\begin{equation}\label{e:SIMPLE_scalar}
\bar\theta_2 \equiv 0, \qquad
\bar\theta_3 \equiv 0, \qquad
\tilde\theta_3 \equiv 0, \qquad
\tilde\theta_4 \equiv 0.
\end{equation}
Consequently, the local corrector near $P_3=(1,1)$ is identically zero,
while the correctors near $P_2=(1,0)$ and $P_4=(0,1)$ contain only the
components corresponding to the outflow sides $y=0$ and $x=0$, respectively, and we write  
\begin{equation}\label{e:Corrector_scalar_SIMPLE}
\begin{array}{l}
\displaystyle
\spacer
\theta_1
=
\left(1-\frac{2}{\pi}\eta_1\right)\bar\theta_1
+
\frac{2}{\pi}\eta_1\,\tilde\theta_1,
\qquad
\theta_2
=
\left(-1+\frac{2}{\pi}\eta_2\right)\tilde\theta_2,\\
\displaystyle
\theta_3 \equiv 0,
\qquad
\theta_4
=
\left(4-\frac{2}{\pi}\eta_4\right)\bar\theta_4.
\end{array}
\end{equation}

Using the local construction of corrector $\tht_i$ above near each $P_i$, we define a (global) corrector $\tht$ in the whole domain $\Omega$ in the form,  
\begin{align}\label{e:tht_Burgers_scalar}
    \tht
        =
            \sum_{i=1, 2, 4} \theta_{i} \, \operatorname{ReLU}(\rho_i),
\end{align}
where, using the line equations for $L_i$ in (\ref{e:Tri_boundary}), we set
\begin{equation}\label{e:rho}
\begin{array}{lll}
    \rho_1(x,y) = -(x + y -1),  & \quad
    \rho_2(x,y) = x - y, %
    & \quad
    \rho_4(x,y) = -(x - y).
\end{array} 
\end{equation} 
The functions $\operatorname{ReLU}(\rho_1)$ and $\operatorname{ReLU}(\rho_2)$ form a partition of unity on the outflow side $y=0$. 
Similarly, $\operatorname{ReLU}(\rho_1)$ and $\operatorname{ReLU}(\rho_4)$ form a partition of unity on the outflow side $x=0$. 

Consequently,  
introducing the asymptotic expansion of the Burgers solution $u$ as 
\begin{equation}\label{e:asymptotic_exp_scalar}
    u  
        \sim u^0 + \tht,      
\end{equation}
we notice finally that 
\begin{equation}\label{e:BV_zero_scalar}
    u  - (u^0 + \tht) = 0, 
    \quad 
    \text{on } \pa\Omega.
\end{equation}
\bigskip

\noindent
{\bf Estimates for the scalar corrector. }
Now, we state
some estimates on the corrector $\tht$ that play essential roles in the boundary layer analysis later in Theorem \ref{thm:scalar}:

\begin{lemma}\label{l:tht_est}
\textnormal{
Assuming that the limit solution $u^0$ of (\ref{e:Burgers_scalar_inviscid}) satisfies (\ref{inflow}) and (\ref{e:stability_condition}),
the correctors $\theta_i$, $i=1, 2, 4$, defined in (\ref{e:Corrector_scalar_SIMPLE}) satisfy, for $0<\varepsilon\le1/2$,   
\begin{equation}\label{e:Cor_est_1}
\|\theta_i\|_{L^2(\Omega_i)}
\le
C \varepsilon^{1/2}, 
\end{equation}
\begin{equation}\label{e:Cor_est_2}
\|\partial_{\eta_i}\theta_i\|_{L^2(\Omega_i)}
\le
C \varepsilon^{-1/2}, 
\end{equation} 
\begin{equation}\label{e:Cor_est_3}
\left\|
\frac{1}{r_i}\partial_{\eta_i}\theta_i
\right\|_{L^2(\Omega_i)}
\le
C \varepsilon^{-1/2},
\end{equation}
and 
\begin{equation}\label{e:Cor_est_4}
\|\partial_{r_i} \theta_i\|_{L^2(\Omega_i)}
\le
C, 
\end{equation}
for a constant $C > 0$ depending on the data, but independent of $\ep$. 
The same estimates hold for the elementary profiles $\bar\theta_i$ and $\tilde\theta_i$. Moreover, $\|\theta\|_{L^2(\Omega)}\le C\varepsilon^{1/2}$ and $\|\nabla\theta\|_{L^2(\Omega)}\le C\varepsilon^{-1/2}$.
}
\end{lemma}
The proof of Lemma \ref{l:tht_est} is given in Appendix \ref{app:profiles}.

\noindent 
{\bf 
Validity of the asymptotic expansion and  vanishing viscosity limit.} 
We introduce the difference $w$ between the viscous solution $u$ and the proposed asymptotic expansion as 
\begin{equation}\label{e:difference_sol}
w = u - U ,
\qquad 
U = u^0+\theta. 
\end{equation}
Performing the boundary layer analysis,  
we state the following convergence result, whose proof is provided in Appendix \ref{app:coercivity}.

\begin{theorem}\label{thm:scalar} 
\textnormal{
Assume that the limit solution $u^0$ of (\ref{e:Burgers_scalar_inviscid}) satisfies (\ref{inflow}) and (\ref{e:stability_condition}).
Then, for $0<\varepsilon\le1/2$ and every weak solution $u\in H^1_0(\Omega)$ of (\ref{e:Burgers_scalar}), we have the validity of our asymptotic expansion (\ref{e:asymptotic_exp_scalar}) in the sense that
\begin{align}\label{w_err2}
\|r_3^{1/2} w \|_{L^2(\Omega)}
+
\ep^{\frac{1}{2}}
\|\nabla w \|_{L^2(\Omega)} \leq C \, \ep^{\frac{1}{2}},
\end{align}
and
\begin{align}\label{w_err3}
\|w\|_{L^2(\Omega)}\leq C\varepsilon^{\frac13},
\qquad
\|w\|_{L^2(\{r_3\geq\delta\})}\leq C\delta^{-\frac12}\varepsilon^{\frac12},
\quad 0<\delta<1,
\end{align}
for a constant $C>0$ depending on the data, but independent of $\ep$ and $\delta$.  
Moreover  %
the vanishing viscosity limit of $u $ to $u^0$ holds true as 
\begin{align}\label{e:VVL_scalar}
\big\|u - u^0 \big\|_{L^2(\Omega)}
    \leq
    C \, \ep^{\frac{1}{3}},
\qquad
\big\|u - u^0 \big\|_{L^2(\{r_3\geq\delta\})}
    \leq
    C \, \delta^{-\frac12}\ep^{\frac{1}{2}}.
\end{align} 
}
\end{theorem}

\par
\begin{remark}\label{rem:thm_scalar}
(i) For each $\varepsilon>0$, the problem (\ref{e:Burgers_scalar}) has at least one weak solution $u\in H^1_0(\Omega)$. Indeed, since $\int_\Omega u^2(\partial_x+\partial_y)u\,dxdy=\frac13\int_\Omega(\partial_x+\partial_y)(u^3)\,dxdy=0$ for $u\in H^1_0(\Omega)$, every solution of $-\varepsilon\Delta u=\tau\bigl(f-u(\partial_x+\partial_y)u\bigr)$ in $H^1_0(\Omega)$, $0\leq\tau\leq1$, satisfies $\varepsilon\|\nabla u\|_{L^2(\Omega)}^2=\tau\int_\Omega fu\,dxdy$, and hence $\|\nabla u\|_{L^2(\Omega)}\leq C\varepsilon^{-1}\|f\|_{L^2(\Omega)}$. The existence then follows from the Leray--Schauder fixed point theorem; see, e.g., \cite[Theorem 11.3]{GT01}. Note that we do not assume the uniqueness of $u$.

(ii) The weight $r_3$ in (\ref{w_err2}) comes from the stability condition (\ref{e:stability_condition}). Away from the inflow corner $(1,1)$, (\ref{w_err3}) gives the rate $\varepsilon^{1/2}$, and the global rate $\varepsilon^{1/3}$ follows from (\ref{w_err2}) and the Hardy inequality near $(1,1)$; see the end of Appendix \ref{app:coercivity}. Since the solution has no boundary layer near the inflow corner $(1,1)$, we expect the rate $\varepsilon^{1/2}$ also in $L^2(\Omega)$, which is consistent with the errors of the sl-FVNN with respect to $u^0$ in Section \ref{S.COMP_scalar}; its proof requires a local regularity estimate near $(1,1)$, which we do not pursue in the present article.
\end{remark}
\par

\subsection{Stationary vector Burgers equations}\label{S.Burgers_vector}
We consider in this section the stationary 2D Burgers equations (\ref{e:Burgers_vector}) 
where $0 < \ep \ll 1$ is a small viscosity parameter and 
$\blds{f} = (f_1, f_2)$ is a given smooth forcing. 
 
Our main interest is the asymptotic behavior of the viscous solution 
$\blds{u} = (u, \, v)$ as $\ep \rightarrow 0$ where the viscous boundary layers may occur near the outflow part of the boundary.

As in the scalar case (\ref{e:Burgers_scalar}), we focus on the regime in which the corresponding vanishing-viscosity limit
$
\blds{u}^0=(u^0,v^0)
$
is sufficiently smooth and strictly negative in both components; that is,
\begin{equation}\label{inflow_vector}
\begin{array}{l}
\spacer
u^0,\; v^0 \text{ are sufficiently smooth}, \\
u^0(x,y),\; v^0(x,y) < 0,
\qquad \forall (x,y)\in\Omega .
\end{array}
\end{equation}
Under this assumption, the limit problem at the vanishing viscosity obtained by formally
setting $\varepsilon=0$ in (\ref{e:Burgers_vector}) is
\begin{equation}\label{e:Burgers_vector_inviscid}
\left\{
\begin{array}{rl}
\displaystyle \spacer
 u^0\,{\partial_x u^0} 
+ v^0\,{\partial_y u^0} 
&= f_1(x,y), 
\quad \text{in } \Omega,
\\
\displaystyle \spacer
 u^0\, {\partial_x v^0} 
+ v^0\, {\partial_y v^0} 
&= f_2(x,y),
\quad \text{in } \Omega,
\\
u^0 = v^0 &= 0,
\quad \text{at } x = 1, \, y=1, \,\, (\text{inflow boundaries}).
\end{array}
\right.
\end{equation} 
Since both $u^0$ and $v^0$ are negative, the sides $x=1$ and $y=1$ are the
inflow boundaries for the reduced transport system of $\blds{u}^0$.  Therefore the
mismatch between the homogeneous boundary condition imposed on
$\blds{u}^\varepsilon$ on the whole boundary $\partial\Omega$ and the limit 
solution $\blds{u}^0$ occurs only on the outflow boundaries $x=0$ and $y=0$, and 
boundary layer corrections are needed only near these two outflow sides.
\medskip

To define a corrector to resolve the mismatch between $u$ and $u^0$ along the boundary of $\Omega$, we follow the approach in Section \ref{S.Burgers_scalar} and use the local polar coordinates $(r_i,\eta_i)$ centered at each vertex
$P_i=(x_i,y_i)$, as introduced in (\ref{e:polar_coordinates})--(\ref{e:polar_coordinates_2}). 
\bigskip

\noindent
{\bf Asymptotic expansion.} 
To construct the local layer correctors near each vertex $P_i$, we write (\ref{e:Burgers_vector}) in the local polar coordinates $(r_i,\eta_i)$ using (\ref{pol_op}).
Near the left angular bound 
$\eta_i=\eta_{i,L}$, we 
seek an expansion of $\blds{u}$ in the form, 
\begin{equation}\label{e:expansion_u_v_L}
    u \sim u^0+\bar\theta_{u,i},
\qquad
    v \sim v^0+\bar\theta_{v,i}.
\end{equation} 
Performing a matched asymptotic analysis with respect to a small viscosity $\ep$, we write the asymptotic equation for the pair
$(\bar\theta_{u,i},\bar\theta_{v,i})$ as 
\begin{equation}\label{e:corrector_eqn_vector_L}
\begin{cases}
-\dfrac{\varepsilon}{r_i^2}
\dfrac{\partial^2\bar\theta_{u,i}}{\partial\eta_i^2}
+
\dfrac{
-\left(\left.u^0\right|_{\eta_i=\eta_{i,L}}+\bar\theta_{u,i}\right)
\sin\eta_{i,L}
+
\left(\left.v^0\right|_{\eta_i=\eta_{i,L}}+\bar\theta_{v,i}\right)
\cos\eta_{i,L}
}{r_i}
\dfrac{\partial\bar\theta_{u,i}}{\partial\eta_i}=0,\\[2mm]
-\dfrac{\varepsilon}{r_i^2}
\dfrac{\partial^2\bar\theta_{v,i}}{\partial\eta_i^2}
+
\dfrac{
-\left(\left.u^0\right|_{\eta_i=\eta_{i,L}}+\bar\theta_{u,i}\right)
\sin\eta_{i,L}
+
\left(\left.v^0\right|_{\eta_i=\eta_{i,L}}+\bar\theta_{v,i}\right)
\cos\eta_{i,L}
}{r_i}
\dfrac{\partial\bar\theta_{v,i}}{\partial\eta_i}=0.
\end{cases} 
\end{equation}
The equations above are supplemented with the boundary and matching conditions $\bar\theta_{u,i}=-\left.u^0\right|_{\eta_i=\eta_{i,L}}$ and $\bar\theta_{v,i}=-\left.v^0\right|_{\eta_i=\eta_{i,L}}$ at $\eta_i=\eta_{i,L}$, and $\bar\theta_{u,i},\bar\theta_{v,i}\to0$ as $\eta_i\to\infty$.
\smallskip

Similarly, near the right angular bound $\eta_i=\eta_{i,R}$, we seek an expansion $u\sim u^0+\tilde\theta_{u,i}$, $v\sim v^0+\tilde\theta_{v,i}$. The corrector $(\tilde\theta_{u,i},\tilde\theta_{v,i})$ satisfies (\ref{e:corrector_eqn_vector_L}) with $\eta_{i,L}$, $\bar\theta_{u,i}$, and $\bar\theta_{v,i}$ replaced by $\eta_{i,R}$, $\tilde\theta_{u,i}$, and $\tilde\theta_{v,i}$, together with the conditions $\tilde\theta_{u,i}=-\left.u^0\right|_{\eta_i=\eta_{i,R}}$ and $\tilde\theta_{v,i}=-\left.v^0\right|_{\eta_i=\eta_{i,R}}$ at $\eta_i=\eta_{i,R}$, and $\tilde\theta_{u,i},\tilde\theta_{v,i}\to0$ as $\eta_i\to-\infty$.
\bigskip

\noindent
{\bf Sequential structure of the correctors.} 
Now we explain how the two components of $(\bar{\tht}_{u, i}, \bar{\tht}_{v, i})$ (or of $(\tilde{\tht}_{u, i}, \tilde{\tht}_{v, i})$) are obtained successively for a
fixed vertex $P_i$. 
At the coordinate directions appearing in the square,
the coupled nonlinear boundary layer system (\ref{e:corrector_eqn_vector_L}) (or its analogue near $\eta_{i,R}$) has a triangular structure.  
That is, if the
side is horizontal, i.e., $\eta_i=0$ or $\eta_i=\pi$, then $\sin\eta_i=0$ and
the angular transport coefficient involves only the $v$-component:
\[
B=(v^0+\theta_v)\cos\eta_i.
\]
Hence the equation for $\theta_v$ is a scalar nonlinear boundary layer equation
that can be solved first as in (\ref{obl_0}) or (\ref{obl_1}).  Once $\theta_v$ is known, the equation for
$\theta_u$ becomes a linear equation that is easy to solve. 
If the side is vertical,
namely $\eta_i=\pi/2$ or $\eta_i=3\pi/2$, then $\cos\eta_i=0$ and 
one solves first for $\theta_u$, and then the equation for
$\theta_v$ becomes linear and can be solved sequentially.   
Thus, although the
boundary layer system (\ref{e:corrector_eqn_vector_L}) (or its analogue near $\eta_{i,R}$) is nonlinear and coupled in general, the square 
geometry allows the two components to be solved sequentially.
\bigskip

For the left-side corrector $\bar{\blds{\tht}}_i = (\bar\theta_{u,i}, \bar\theta_{v,i})$ near $P_i$, we define
\begin{equation}\label{e:M_i_L}
M_{i,L}(r_i)
=
\frac{
\left(
-\left.u^0\right|_{\eta_i=\eta_{i,L}}\sin\eta_{i,L}
+
\left.v^0\right|_{\eta_i=\eta_{i,L}}\cos\eta_{i,L}
\right)r_i
}{\varepsilon}.
\end{equation}
Then, following the sequential way to solve (\ref{e:corrector_eqn_vector_L}) as above, we find that  both components $\bar\theta_{u,i}$ and $\bar\theta_{v,i}$ share the
same scalar layer factor: 
\begin{equation}\label{e:tht_u_i_bar}
\bigl(\bar\theta_{u,i},\bar\theta_{v,i}\bigr)(r_i,\eta_i)
=
\Bigl(-\left.u^0\right|_{\eta_i=\eta_{i,L}},\,-\left.v^0\right|_{\eta_i=\eta_{i,L}}\Bigr)
\frac{
2\exp\left(M_{i,L}(\eta_i-\eta_{i,L})\right)
}{
1+\exp\left(M_{i,L}(\eta_i-\eta_{i,L})\right)
}.
\end{equation}

Similarly, 
for the right-side corrector $\tilde{\blds{\tht}}_i = (\tilde\theta_{u,i}, \tilde\theta_{v,i}) $ near $P_i$, defining
\begin{equation}\label{e:M_i_R}
M_{i,R}(r_i)
=
-\frac{
\left(
-\left.u^0\right|_{\eta_i=\eta_{i,R}}\sin\eta_{i,R}
+
\left.v^0\right|_{\eta_i=\eta_{i,R}}\cos\eta_{i,R}
\right)r_i
}{\varepsilon}, 
\end{equation}
we find that
\begin{equation}\label{e:tht_u_i_tilde}
\bigl(\tilde\theta_{u,i},\tilde\theta_{v,i}\bigr)(r_i,\eta_i)
=
\Bigl(-\left.u^0\right|_{\eta_i=\eta_{i,R}},\,-\left.v^0\right|_{\eta_i=\eta_{i,R}}\Bigr)
\frac{
2\exp\left(M_{i,R}(\eta_{i,R}-\eta_i)\right)
}{
1+\exp\left(M_{i,R}(\eta_{i,R}-\eta_i)\right)
}.
\end{equation}

Concerning the outflow sides retained in this construction, the sign
condition in (\ref{inflow_vector}) implies that the relevant quantities $M_{i,L}$
and $M_{i,R}$ are negative, and therefore the exponential factors
decay away from the boundary.
\bigskip

As in (\ref{e:tht_i}), we combine the two elementary side correctors near each vertex $P_i$ by the linear angular interpolation.

In our setting in a square domain $\Omega$, because 
$
u^0=v^0=0$ on $x=1$ and $y=1$, 
the correctors associated with the inflow sides $\Gamma_2$ and
$\Gamma_3$ vanish identically. 
Hence we observe that  
\begin{equation}\label{e:tht_u_v_i_simple}
\left\{
\begin{array}{l}
\displaystyle \spacer
\theta_{u,1}
=
\left(1-\frac{2}{\pi}\eta_1\right)\bar\theta_{u,1}
+
\frac{2}{\pi}\eta_1\,\tilde\theta_{u,1},
\qquad
\theta_{v,1}
=
\left(1-\frac{2}{\pi}\eta_1\right)\bar\theta_{v,1}
+
\frac{2}{\pi}\eta_1\,\tilde\theta_{v,1},\\
\displaystyle \spacer
\theta_{u,2}
=
\left(-1+\frac{2}{\pi}\eta_2\right)\tilde\theta_{u,2},
\qquad
\theta_{v,2}
=
\left(-1+\frac{2}{\pi}\eta_2\right)\tilde\theta_{v,2},\\
\displaystyle \spacer
\theta_{u,3}=\theta_{v,3}\equiv0,\\
\displaystyle
\theta_{u,4}
=
\left(4-\frac{2}{\pi}\eta_4\right)\bar\theta_{u,4},
\qquad
\theta_{v,4}
=
\left(4-\frac{2}{\pi}\eta_4\right)\bar\theta_{v,4}.
\end{array}    
\right.
\end{equation}

Using the same partition functions $\operatorname{ReLU}(\rho_i)$, with $\rho_i$ introduced in (\ref{e:rho}), we define the global vector corrector $\boldsymbol\theta=(\theta_u,\theta_v)$ by
\begin{equation}\label{e:corrector_Burgers_vector_global_details}
\theta_u
=
\sum_{i=1, 2, 4} \theta_{u, i} \, \operatorname{ReLU}(\rho_i),
\qquad
\theta_v
=
\sum_{i=1, 2, 4} \theta_{v, i} \, \operatorname{ReLU}(\rho_i).
\end{equation}
As in the scalar case, $\boldsymbol\theta=-\blds u^0$ on the outflow sides $x=0$ and $y=0$, and hence the proposed asymptotic expansion
\begin{equation}\label{e:EXPANSION_BURGERS_vector_F}
\blds{u} \sim  \blds{u}^0+\boldsymbol\theta
\end{equation}
satisfies the homogeneous Dirichlet boundary condition on the whole
boundary.  
\bigskip

\noindent
{\bf Analytical status of the vector construction.} 
The asymptotic expansion (\ref{e:EXPANSION_BURGERS_vector_F}) provides the semi-analytic structure used in the sl-FVNN approximation for the vector Burgers system in Section \ref{S.Burgers_vector_comp}. 
It should not, however, be interpreted as a rigorous vector composite expansion. 
Unlike the scalar case, the vector side and corner layers are coupled and nonlinear, and the normal transport coefficient is modified by the layer itself. 
Moreover, the scalar coercivity argument based on the stability condition (\ref{e:stability_condition}) does not extend directly to the vector system, where the corresponding quadratic form involves the symmetric part of the Jacobian matrix 
$\nabla \blds{u}^0$. For these reasons, the present article uses the vector profiles as a formally motivated computational ansatz, while a rigorous convergence analysis is deferred to a separate future study.

\section{Numerical experiments}\label{S.Comp}

In this section, we develop Finite Volume Neural Network (FVNN) and singular-layer Finite Volume Neural Network (sl-FVNN) approximations for the stationary scalar and vector Burgers equations considered in Section \ref{S.BL_analysis}.

The standard FVNN and the proposed sl-FVNN use the same finite volume residuals and the same basic trainable neural-network architecture. Their principal difference lies in the form of the trial function. 
The standard FVNN imposes the homogeneous boundary condition through a conventional polynomial hard constraint. 
The sl-FVNN instead incorporates the analytic outflow-layer profiles (correctors) derived in Section \ref{S.BL_analysis} and leaves the trainable neural network to represent primarily the smoother interior component. 
This comparison therefore focuses on the effect of adding asymptotic layer information to the approximation space. In all the computational examples below, we consider {\em boundary-incompatible}, {\em layer-forming} singular perturbation problems.

Throughout the numerical experiments, we use a two-layer neural-network architecture, that is, a fully connected network with one hidden layer. The input layer consists of the two coordinates $(x,y)$, the hidden layer has $n$ neurons with the activation function (\ref{e:sigmoid}), and the output layer has one neuron without bias for each scalar component of the network. Two hidden layers are used only in the tests in Table \ref{table_sens}.
This choice gives a reasonable balance between computational cost and approximation accuracy and is consistent with the network architectures used in our previous singular perturbation studies; see, {e.g., \cite{CGHJ_Burgers, CGHJ_PPF, GHJ, GHJ25, GHJL, GHJM, GJK26, GK26, JKN25, MGHJ}.} Unless otherwise specified, all experiments use the following settings:

\begin{enumerate}
\item Optimizer and stopping criterion: \texttt{LBFGS} in PyTorch with learning rate $1$, at most $5000$ iterations and $5000$ evaluations of the loss (\texttt{max\_iter}, \texttt{max\_eval}), no tolerance on the change of the loss, the default gradient tolerance $10^{-7}$ and history size $100$, and the strong Wolfe line search. The training stops after $5000$ evaluations of the loss, or earlier when one of the other stopping conditions of \texttt{LBFGS} is met, for example, when the gradient tolerance is reached or the search direction is not a descent direction.
\item Number of neurons in the hidden layer: $n=32$.
\item Number of control volumes for the finite volume loss: $M^2$
with $M = M_x = M_y$ specified in each experiment, that is, all control volumes $K_{ij}$, $1\le i,j\le M$, in (\ref{e:points_Omega_2}), including those adjacent to $\pa\Omega$.
\item Loss function: mean squared error (MSE), implemented as \texttt{MSELoss}
in PyTorch.
\item Precision and initialization: double precision throughout, and the default initialization of PyTorch. Each computation is repeated with five random initializations, given by the seeds $0,\ldots,4$ of PyTorch. The tables report the mean and the standard deviation of the errors over the five runs, and the number of failed runs, that is, of the runs whose relative $L^2(\Omega)$ error is larger than $0.3$ with respect to the reference solution $u^\ep$ in Section \ref{S.COMP_scalar} for $\ep\geq10^{-3}$ and with respect to $u^0$ for $\ep\leq10^{-4}$; for the vector system, see Section \ref{S.COMP_vector}. The figures show the run with the seed $0$. The computations are done with PyTorch 2.5.1 on AMD EPYC 9174F processors of the Zurada system at the University of Louisville. Each training uses one thread and takes at most $75$ seconds.
\item Error evaluation: the relative $L^2(\Omega)$ errors are computed by a tensor-product Gauss--Legendre rule on a mesh graded geometrically toward the outflow sides $x=0$ and $y=0$, down to the size $\ep/8$. The errors in $\Omega'=(0.1,0.9)^2$ and the figures use a uniform $500\times500$ grid on $[0,1]^2$. The errors with respect to the reference solution $u^\ep$ are computed by the trapezoidal rule on its grid.
\end{enumerate}

\subsection{Scalar stationary Burgers equation}\label{S.Burgers_scalar_comp} 
For the scalar Burgers equation (\ref{e:Burgers_scalar}), we consider sufficiently small values of $\ep>0$, for which the viscous solution develops boundary layers near the outflow boundaries $x=0$ and $y=0$. 
Motivated by the asymptotic analysis in Section \ref{S.Burgers_scalar}, we construct below the FVNN
and sl-FVNN approximations for the scalar Burgers equation and compare their
performance.

\subsubsection{Finite Volume Neural Network (FVNN) approximations}

We introduce a two-layer scalar neural network
\begin{equation}\label{e:NN}
\widehat u(x,y;\Theta)
=
\sum_{j=1}^n c_j\sigma(w_{1j}x+w_{2j}y+b_j), 
\end{equation}
where
\begin{equation}
\Theta=(w_{11},\ldots,w_{1n},w_{21},\ldots,w_{2n},b_1,\ldots,b_n,c_1,\ldots,c_n)
\end{equation}
denotes the collection of all learning parameters.  We use the logistic sigmoid
activation function
\begin{equation}\label{e:sigmoid}
\sigma(s)=\frac{1}{1+e^{-s}}. 
\end{equation}

The corresponding inviscid limit problem (\ref{e:Burgers_scalar_inviscid}) of (\ref{e:Burgers_scalar}) is invariant under the sign transformation.  
In fact, if $u^0$ is a solution to  (\ref{e:Burgers_scalar_inviscid}), then 
$-u^0$ satisfies the same problem as well. 
The viscous problem (\ref{e:Burgers_scalar}) is not invariant under this transformation because of the linear diffusion term. Nevertheless, for sufficiently small viscosity $\ep$, 
the neural-network residual landscape may contain competing low-loss states associated with the two limit branches  $\pm u^0$. 
A residual loss alone may therefore fail to guide the optimizer consistently toward the desired negative branch considered in Section  \ref{S.Burgers_scalar}.

To guide the training toward the desired {\em negative} branch satisfying (\ref{inflow}),  
we   introduce the (branch-biased) FVNN approximation as 
\begin{equation}\label{e:FVNN_scalar}
    u_\Theta(x,y;\Theta)
    = x(1-x)y(1-y)\widehat{u}(x,y;\Theta) + g(x,y).
\end{equation}
The homogeneous Dirichlet boundary condition is enforced as a hard constraint by the polynomial factor $x(1-x)y(1-y)$ and 
by choosing a smooth auxiliary function  $g \in H^1_0(\Omega)$
satisfying
$$
g(x, y) < 0 \quad \text{in } \Omega.
$$ 
The role of $g$ is to bias the optimization toward the negative reduced branch. 
It does not impose a hard sign constraint on the approximation, since the trainable part of the network can, in principle, compensate for $g$.

Two natural choices of $g$ are    
\begin{equation}\label{e:g_direction}
    g_1(x,y)
        = -10\bigl(1- e^{-x}\bigr)\bigl(1- e^{-y}\bigr)(1-x)(1-y),
\quad 
    g_2(x,y)
        = -10xy(1-x)(1-y),
\end{equation}
which 
are negative in the interior of $\Omega$ and 
vanish on $\pa\Omega$. 
Other smooth functions having the same sign and boundary properties could also be used. 
The particular choice of $g$ affects the optimization path but does not alter the finite volume residual or the analytic form of the singular-layer corrector. In all experiments below, we use $g=g_1$.    

To define a finite volume loss function, we introduce 
\begin{equation}\label{e:points_Omega_1}
\mathcal T=\bigl\{(x_i,y_j):0\le i\le M_x+1,
\ 0\le j\le M_y+1\bigr\}\subset[0,1]^2 
\end{equation}
as a uniform set of collocation points, with boundary points included.  For each
interior point \((x_i,y_j)\), we define the control volume
\begin{equation}\label{e:points_Omega_2}
K_{ij}=(x_{i-1},x_{i+1})\times(y_{j-1},y_{j+1}),
\qquad
1\le i\le M_x,
\quad
1\le j\le M_y. 
\end{equation}
We set
\begin{equation}\label{e:points_Omega_3}
h_x=x_{i+1}-x_{i-1},
\qquad
h_y=y_{j+1}-y_{j-1},
\qquad
|K_{ij}|=h_xh_y.
\end{equation}
Note that the control volumes $K_{ij}$ and $K_{i+1,j}$ overlap, whereas $K_{ij}$ and $K_{i+2,j}$ share a face.

Because the nonlinear term in the Burgers equation (\ref{e:Burgers_scalar}) can be written as 
\begin{equation}
u\partial_xu+u\partial_yu
=\frac12\partial_x(u^2)+\frac12\partial_y(u^2),
\end{equation}
we integrate (\ref{e:Burgers_scalar}) over a control volume $K_{ij}$ and integrate by parts to define the (approximating)
finite volume residual by
\begin{equation}\label{e:FV_residual}
\begin{aligned}
R^s_{ij}(u)
={}&
-\frac{\varepsilon}{h_x}
\left(\partial_x u(x_{i+1},y_j)-\partial_x u(x_{i-1},y_j)\right)
-\frac{\varepsilon}{h_y}
\left(\partial_y u(x_i,y_{j+1})-\partial_y u(x_i,y_{j-1})\right)
\\
&+
\frac{u(x_{i+1},y_j)^2-u(x_{i-1},y_j)^2}{2h_x}
+
\frac{u(x_i,y_{j+1})^2-u(x_i,y_{j-1})^2}{2h_y}
-f(x_i,y_j).
\end{aligned} 
\end{equation}
Using this residual, we define the finite volume loss to train $u_\Theta$ for (\ref{e:Burgers_scalar}) as 
\begin{equation}\label{e:loss_scalar}
L^s_{FV}(\Theta;\mathcal T)
=
\frac{1}{M_xM_y}
\sum_{i=1}^{M_x}\sum_{j=1}^{M_y}
\left|R^s_{ij}(u_\Theta  )\right|^2. 
\end{equation} 
Note that only first derivatives of the neural network are evaluated in (\ref{e:FV_residual})--(\ref{e:loss_scalar}). This is an important practical advantage of the finite volume formulation over a pointwise strong-form loss in PINNs, which would require direct evaluation of second order derivatives of the network.

\par
\begin{remark}[Control volumes, quadrature, and local conservation]\label{rem:CV_burgers}
The FVNN approximation (\ref{e:FVNN_scalar}) and the sl-FVNN approximation (\ref{e:sl_FVNN_scalar}) below are global trial functions, and the unknowns are the network parameters $\Theta$, not cell averages. The finite volume structure enters only through the residual (\ref{e:FV_residual}), as in the control volume PINNs \cite{PMTWLTC22}, whereas, in the finite volume neural networks of \cite{KPOONB22}, networks learn the numerical fluxes inside a finite volume scheme.

The residual (\ref{e:FV_residual}) is obtained from the balance of (\ref{e:Burgers_scalar}) on $K_{ij}$ by the midpoint rule for the four face integrals and for the cell integral of $f$. For a smooth function $u$, the errors of the midpoint rule on opposite faces cancel to leading order, and
\[
R^s_{ij}(u)
=
\frac{1}{|K_{ij}|}\int_{K_{ij}}\Bigl(-\varepsilon\Delta u+u(\partial_x+\partial_y)u-f\Bigr)\,dxdy
+\mathcal{O}(h_x^2+h_y^2),
\]
where the constant depends on the derivatives of $u$ up to the fourth order. These derivatives are large in the boundary layers, so that (\ref{e:FV_residual}) approximates the cell balance accurately only where the solution is resolved on the scale of the control volumes. In the sl-FVNN below, the layers are carried by the trial function.

Since the convective term of (\ref{e:Burgers_scalar}) is in the divergence form $\frac12(\partial_x+\partial_y)(u^2)$, the flux $\bigl(-\varepsilon\partial_xu+u^2/2\bigr)(x_{i+1},y_j)\,h_y$ through the face shared by $K_{ij}$ and $K_{i+2,j}$ enters the two balances with opposite signs, and the sum of the residuals over a union of such cells reduces to the fluxes through its boundary. After training, the residuals measure the flux imbalance of the network in each cell. For the sl-FVNN with $f=-1$ in Section \ref{S.COMP_scalar} and $\ep\leq10^{-3}$, the root mean square of the residuals is, on average over the five runs, $(1.3$--$1.8)\times10^{-2}$ on the training cells and $(1.8$--$2.4)\times10^{-2}$ on the cells of the same size centered at $\bigl((x_i+x_{i+1})/2,(y_j+y_{j+1})/2\bigr)$.
\end{remark}
\par

As we shall see in Section \ref{S.COMP_scalar}, in a boundary-incompatible singular perturbation regime,  the standard network may fail to learn the sharp layers entirely from the finite volume residual while simultaneously representing the smoother interior solution. We believe that this limitation is not caused by the finite volume formulation itself. Rather, it arises because the standard trial space in (\ref{e:FVNN_scalar}) contains no explicit information about the location, thickness, or nonlinear profile of the outflow layers. This observation motivates the sl-FVNN construction below.

\subsubsection{Singular layer Finite Volume Neural Network (sl-FVNN) approximations}

Aiming to construct a semi-analytic modification of FVNN approximations (\ref{e:FVNN_scalar}),
we recall the asymptotic expansion and the corresponding corrector function of (\ref{e:Burgers_scalar}) constructed in Section \ref{S.Burgers_scalar}.

Using the two-layer scalar neural network $\hat{u} (x, y; \Theta)$ in (\ref{e:NN}), we first define the outer part of the trial function,
\begin{equation}\label{e:u_c_scalar}
    \widehat{u}_c (x, y; \Theta)
        = \bigl(\widehat{u} (x, y; \Theta)-1\bigr)(1-x)(1-y) + g(x, y),
\end{equation}
where $g$ is the function used in (\ref{e:FVNN_scalar}). Since $g$ vanishes on $\pa\Omega$, the constant $-1$ biases the traces of $\widehat u_c$ on the outflow sides toward the negative branch, as $g$ does in the interior.
We then define the network-dependent corrector ${\theta}^\Tht (x, y; \Theta)$ by following the local and global constructions in (\ref{e:Corrector_scalar_SIMPLE})--(\ref{e:rho}), with $u^0(x, y)$ replaced by $\widehat{u}_c (x, y; \Theta)$.
More precisely, we define
\begin{equation}\label{e:tht^Tht}
{\theta}^{\Tht}
    =
    {\theta}_1^{\Tht} {\operatorname{ReLU}}(\rho_1)
    + {\theta}_2^{\Tht} {\operatorname{ReLU}}(\rho_2)
    + {\theta}_4^{\Tht} {\operatorname{ReLU}}(\rho_4),
\end{equation}
where $\theta_i^\Tht$ is given by (\ref{e:Corrector_scalar_SIMPLE}) with $\bar\theta_i$ and $\tilde\theta_i$ replaced by $\bar\theta_i^\Tht$ and $\tilde\theta_i^\Tht$. These profiles are given by (\ref{theta0_explicit_bar}) and (\ref{theta0_explicit_tilde}) in the local coordinates $(r_i,\eta_i)$, with $u^0$ replaced by $\widehat u_c$, and with $M_L$ and $M_R$ replaced by their negative parts $M^\Tht_{i,L}=-\operatorname{ReLU}(-M_L)$ and $M^\Tht_{i,R}=-\operatorname{ReLU}(-M_R)$. Thanks to the $\operatorname{ReLU}$ truncation, the magnitudes of the layer profiles do not increase away from the boundary, even when the traces of $\widehat u_c$ do not satisfy the sign condition at intermediate training steps. The derivatives of $\theta^\Tht$ in (\ref{e:FV_residual}) are computed by automatic differentiation in PyTorch, with $\operatorname{ReLU}'(0)=0$ on the lines $\rho_i=0$.

Using the corrector $\tht^\Tht$ in (\ref{e:tht^Tht}), we define the sl-FVNN approximation by
\begin{equation}\label{e:sl_FVNN_scalar}
\widetilde u_\Theta(x,y)
=
\widehat u_c(x,y;\Theta)+\theta^\Theta(x,y; \Tht),
\end{equation}
and use the loss function defined in (\ref{e:loss_scalar}) to train this sl-FVNN approximation.

The factor \((1-x)(1-y)\) in (\ref{e:u_c_scalar}) enforces the inflow boundary condition on
\(x=1\) and \(y=1\), where the corrector $\theta^\Theta$ vanishes as well because either the angular weight in (\ref{e:Corrector_scalar_SIMPLE}) or $\operatorname{ReLU}(\rho_i)$ vanishes on the inflow sides, while the corrector \(\theta^\Theta\)
cancels the trace of  $\widehat{u}_c$
 on the outflow boundaries  \(x=0\) and \(y=0\).
Since $g=0$ on $\pa \Omega$, the resulting ansatz satisfies the homogeneous Dirichlet condition on the whole boundary.

In (\ref{e:sl_FVNN_scalar}), the singular part of the approximation is neither learned by an independent network nor prescribed using a fixed approximation of the limit solution.
Instead, the layer amplitudes and decay rates are determined dynamically from the boundary traces of the outer part $\widehat u_c$ of the trial function, which contains the same trainable interior network, as in the sl-PINN method for the Burgers equation in \cite{CGHJ_Burgers}.
Consequently, the trainable network is relieved of the task of reproducing an $\mathcal{O}(\ep)$-scale transition through its smooth activation functions alone.
\par
Where the traces of $\widehat u_c$ on the outflow sides are negative, the profiles $\bar\theta_i^\Tht$ and $\tilde\theta_i^\Tht$ solve the layer equations (\ref{obl_0}) and (\ref{obl_1}) with $u^0$ replaced by $\widehat u_c$. Since these equations balance the diffusive and convective fluxes normal to the outflow side, the residual (\ref{e:FV_residual}) formally captures the leading-order flux balance also in the control volumes adjacent to the outflow boundary, although the layers are not resolved by the collocation points.
\par

\subsubsection{Numerical Comparison}\label{S.COMP_scalar}

To compare the FVNN and sl-FVNN approximations applied to the scalar 2D Burgers equation (\ref{e:Burgers_scalar}), 
we choose smooth forcing
functions $f$ for which the corresponding limit solution is negative in
$\Omega$, 
in accordance with the layer analysis in Section \ref{S.Burgers_scalar}.  
More precisely, 
we  consider:
\begin{equation}\label{e:Ex_scalar_1}
    f = -1, 
\end{equation}
and
\begin{equation}\label{e:Ex_scalar_2}
    f(x, y)
        = 
        \cos ( 4 \pi x + 4 \pi y) - 2. 
\end{equation}
As both external forces are negative throughout $\Omega =(0, 1)^2$, 
we infer from (\ref{e:Burgers_scalar_inviscid}) and the negative branch of (\ref{e:u0_formula}) that 
\begin{equation}\label{e:positive_characteristic}
    (\pa_x + \pa_y) u^0  
    =
        \dfrac{f}{u^0}
        > 0, 
\end{equation}
wherever $u^0$ is differentiable. Since neither forcing vanishes on the inflow sides, $u^0$ behaves like the square root of the distance to the inflow sides by (\ref{e:u0_formula}), and these two examples are not covered by Theorem \ref{thm:scalar}. We also consider the forcing in (\ref{e:u0_example}), which is covered by Theorem \ref{thm:scalar}.  
\bigskip
 
\begin{figure}
    \centering
    \includegraphics[width=0.95\textwidth]{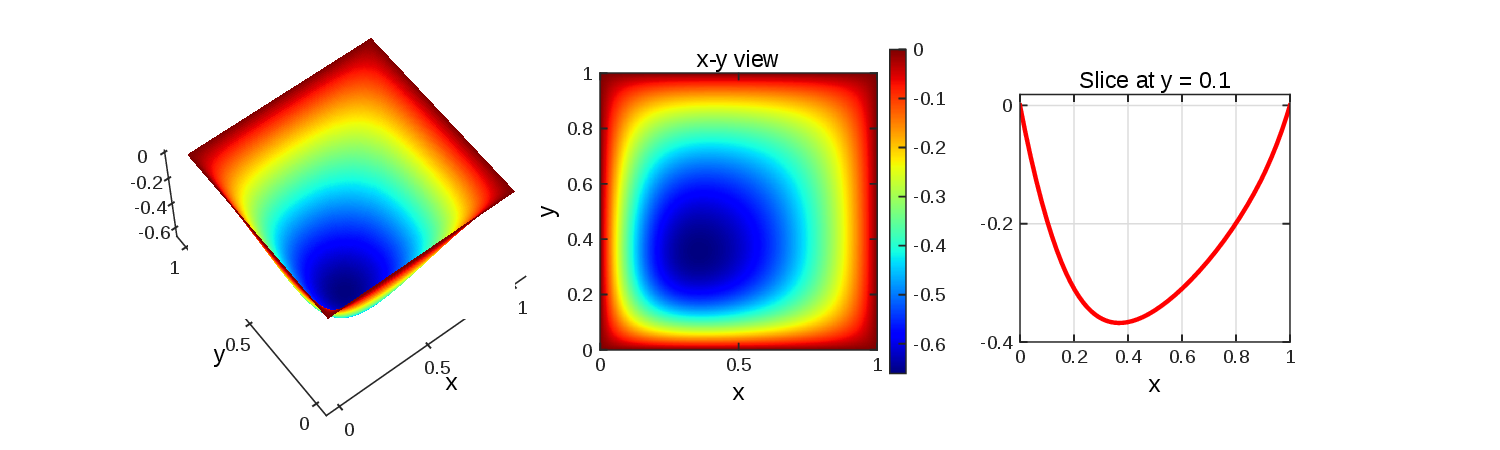}

    \vspace{0.5em}
    \includegraphics[width=0.95\textwidth]{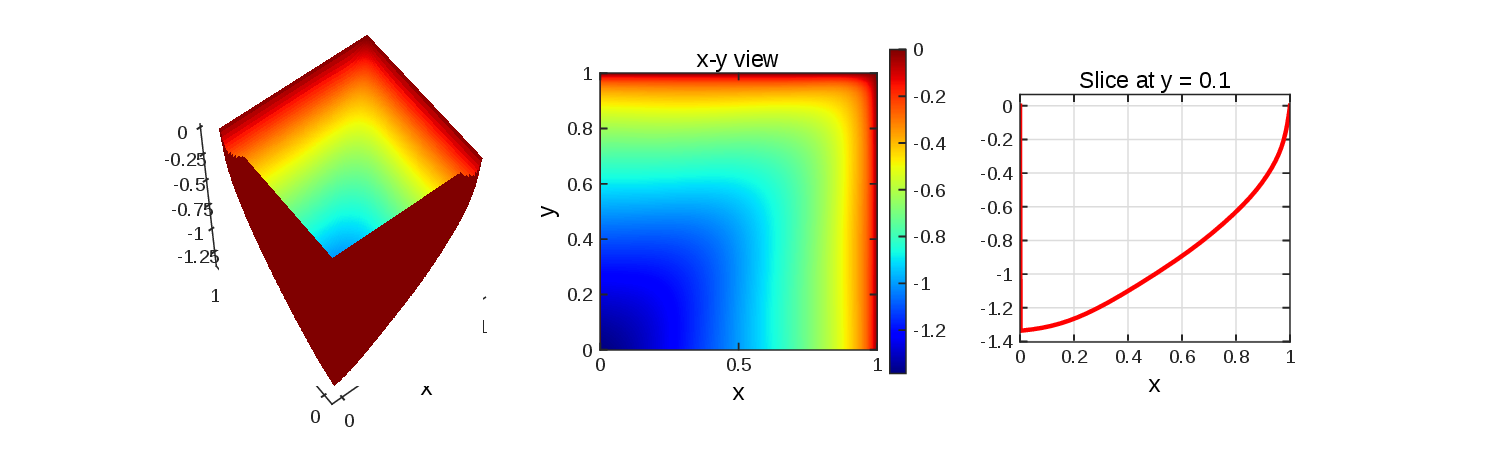}

    \vspace{0.5em}
    \includegraphics[width=0.95\textwidth]{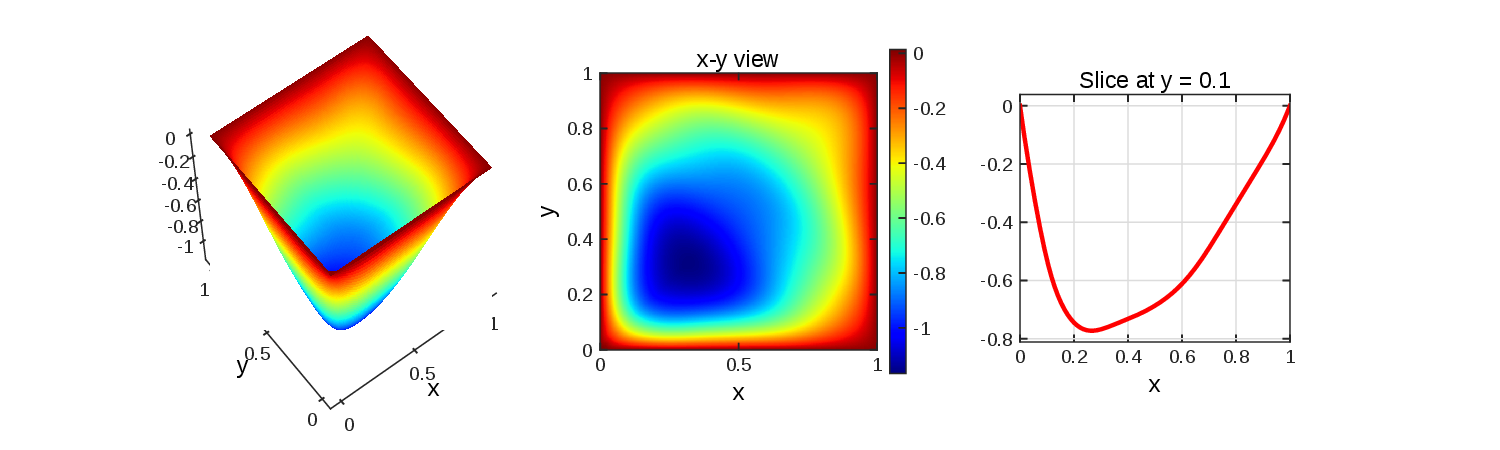}

    \vspace{0.5em}
    \includegraphics[width=0.95\textwidth]{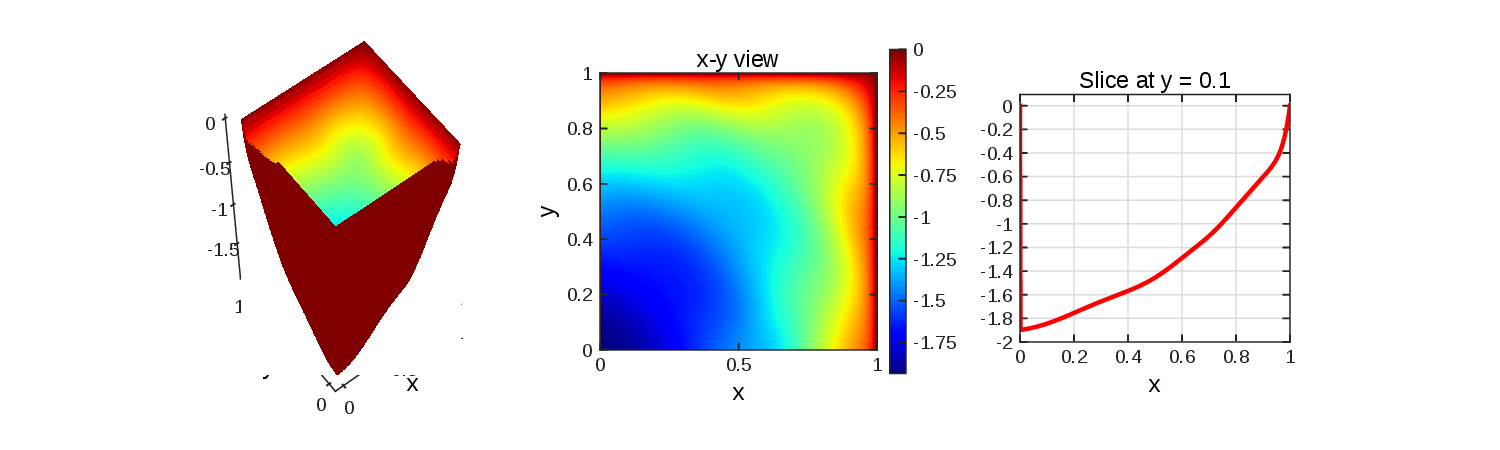}
        \caption{sl-FVNN predictions $\widetilde{u}_\Theta$ for the solution $u$ to (\ref{e:Burgers_scalar}) in a square domain with $M_x = M_y = 20$: $f=-1$ with $\ep=10^{-1}$ (first row) and $\ep=10^{-5}$ (second row), and $f=\cos(4\pi x+4\pi y)-2$ with $\ep=10^{-1}$ (third row) and $\ep=10^{-5}$ (fourth row).}
    \label{f:Burgers_scalar_1}
\end{figure}

\noindent 
{\bf Qualitative resolution of outflow layers.}
The numerical results for sl-FVNNs are reported in Figure \ref{f:Burgers_scalar_1} for $\ep=10^{-1}$ and $\ep=10^{-5}$.
For $f=-1$ and $\ep = 10^{-1}$, diffusion acts over a relatively broad portion of the domain, and the transition between the homogeneous boundary values and the negative interior state is gradual.
As $\ep>0$ decreases, the interior profile stabilizes, while the changes required to satisfy the boundary condition become increasingly concentrated near the outflow sides $x=0$ and $y=0$, and the two layers meet near the corner $P_1=(0,0)$. The sl-FVNN does not approximate these steep transitions solely through the smooth network $\hat{u}$.
Instead, the corner-compatible corrector in
(\ref{e:tht^Tht}) represents the dominant singular structure explicitly.
For the oscillatory forcing (\ref{e:Ex_scalar_2}), the network approximates a genuinely nonuniform two-dimensional interior profile while the corrector simultaneously resolves the thin layers near the two adjacent outflow sides; see the last two rows of Figure \ref{f:Burgers_scalar_1}. For $\ep=10^{-6}$, two of the five runs with this forcing have large values near the boundary, while their errors in $\Omega'$ are about $4\times10^{-2}$, as for the other runs.
\bigskip

\noindent
{\bf Discussion on the vanishing viscosity limit for $f = -1$.} 
When the external force is given by \(f=-1\), 
the inviscid solution $u^0$ of \eqref{e:Burgers_scalar_inviscid}, which is the expected vanishing viscosity limit of the viscous solution $u$ of  \eqref{e:Burgers_scalar}, is
\begin{align}\label{limit_sol_f_-1}
    u^0(x,y) = -\sqrt{2\bigl(1-\max\{x,y\}\bigr)}.
\end{align}

We compare the FVNN and sl-FVNN predictions with the limit solution $u^0$ for all $\ep$ and, for $\ep\geq10^{-3}$, with a reference solution $u^\ep$ of the viscous problem.  
By examining, e.g., 
$$
\widetilde u_\Theta - u^0
    =
        (\widetilde u_\Theta - u^\ep)
        +
        (u^\ep - u^0),
$$
we find that the difference $\widetilde{u}_\Theta-u^0$ consists of two
contributions: the first represents the combined neural-network
approximation, finite volume discretization, and optimization error,
while the second represents the vanishing-viscosity discrepancy. The discrepancies reported below therefore measure both effects simultaneously.

\begin{figure}
    \centering
    \includegraphics[width=\linewidth]{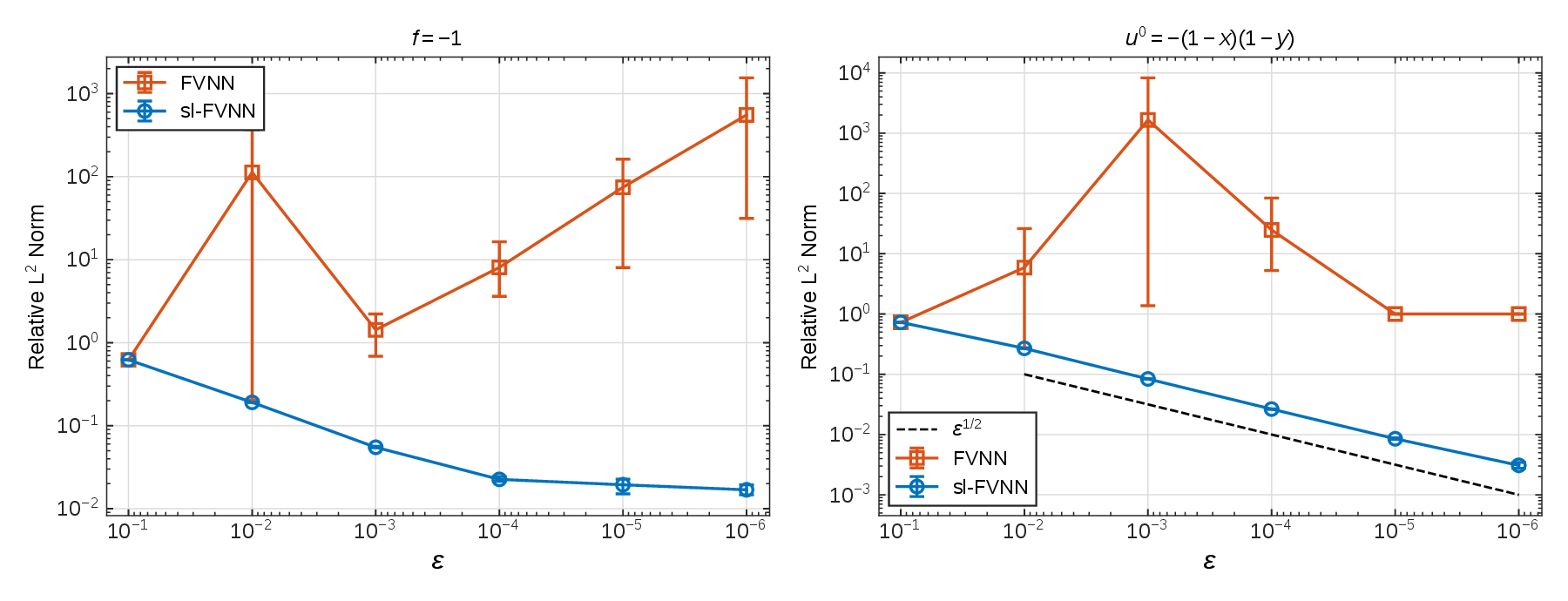}
       \caption{Relative \(L^2(\Omega)\) errors versus \(\ep\) for the FVNN and sl-FVNN predictions, measured by \(u_\Theta-u^0\) and \(\widetilde{u}_\Theta-u^0\), respectively, with \(M_x=M_y=20\), for $f=-1$ (left) and for the forcing in (\ref{e:u0_example}) with $u^0=-(1-x)(1-y)$ (right). The markers show the mean and the bars the range over five random initializations.}
        \label{plot_rel_l2_slfvnn}
\end{figure}

The relative errors between the FVNN (or sl-FVNN) approximations and $u^0$ are reported in Table \ref{table2}, and the relative \(L^2(\Omega)\) errors are plotted in the left panel of Figure \ref{plot_rel_l2_slfvnn}.

\begin{figure}
    \centering
    \includegraphics[width=0.75\linewidth]{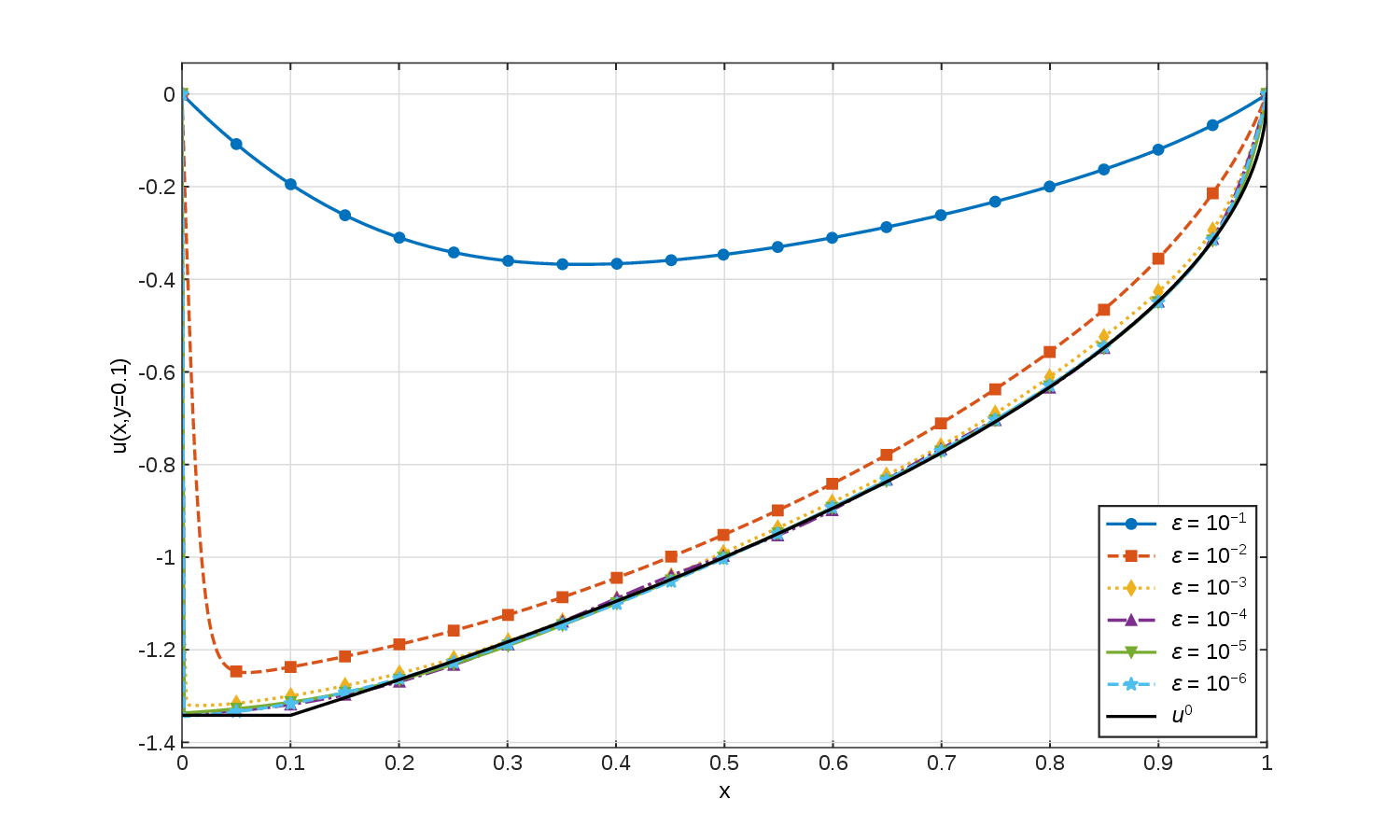}
       \caption{Slices of the sl-FVNN prediction \(\widetilde{u}_\Theta\) for \(u\) at \(y=0.1\), shown for different orders of \(\ep\). Here, \(f=-1\), \(M_x=M_y=20\), and the limit solution \(u^0\) is given in \eqref{limit_sol_f_-1}.}
        \label{slfvnn_ep_conv_f_-1}
\end{figure}

In Table \ref{table2}, we see that the sl-FVNN  exhibits a stable approach toward the limit solution over the entire tested viscosity range, and the five random initializations give similar errors. The error in $L^2(\Omega)$ decreases to $1.7\times10^{-2}$ at $\ep=10^{-6}$, which is close to the error in $\Omega'$.
For $\ep\leq10^{-4}$, the asymptotic error $u^\ep - u^0$ becomes difficult to distinguish from the neural-network approximation, finite volume discretization, and optimization errors.
In contrast, the standard FVNN does not exhibit a stable error trend; it fails in three of the five runs for $\ep=10^{-2}$, with large values near the boundary, and in all runs for $\ep\leq10^{-3}$.
Figure \ref{slfvnn_ep_conv_f_-1} illustrates the approach of the sl-FVNN predictions toward \(u^0\)
 as $\ep$ decreases.

\noindent
{\bf Reference solution.}
For $\ep=10^{-1},10^{-2},10^{-3}$, we compute a reference solution $u^\ep$ of (\ref{e:Burgers_scalar}) by finite differences, with central differences for the diffusion and a conservative upwind flux with linear extrapolation to the cell faces for the convection. The nonlinear system is solved by Newton's method with a line search, stopped when the maximum norm of the residual is below $10^{-10}$, with continuation in $\ep$ through $10^{-1},3\times10^{-2},10^{-2},3\times10^{-3},10^{-3}$. The tensor grid of $(N+1)^2$ points equidistributes the density $1+100e^{-s/0.01}+10e^{-(1-s)/0.03}$ in each coordinate $s=x,y$, so that it is clustered at the outflow sides, where the layers have the width $\ep$, and at the inflow sides, where $u^\ep$ smooths the square root behavior of $u^0$. For a manufactured solution with exponential layers, the scheme converges at second order. For the three examples, the solutions with $N=200$, $300$, and $400$ give the observed orders $1.7$--$2.0$ and an estimated relative $L^2(\Omega)$ error below $5\times10^{-4}$ for $N=400$. We use the Richardson extrapolation $u_{400}+(u_{400}-u_{300})/((4/3)^2-1)$ of the solutions with $N=300$ and $N=400$, where $u_{300}$ is interpolated bicubically to the grid with $N=400$. Table \ref{table_ueps} shows that, for $f=-1$ and $\ep=10^{-3}$, the error of the sl-FVNN with respect to $u^\ep$ is $1.1\times10^{-2}$, whereas $\lVert u^\ep-u^0\rVert/\lVert u^0\rVert=5.5\times10^{-2}$. Hence, for $\ep\geq10^{-3}$, the errors with respect to $u^0$ in Table \ref{table2} consist mostly of the vanishing-viscosity discrepancy $u^\ep-u^0$.

\noindent
{\bf Convergence for a smooth limit solution.}
For the forcing in (\ref{e:u0_example}), the limit solution $u^0=-(1-x)(1-y)$ satisfies the assumptions of Theorem \ref{thm:scalar}. The right panel of Figure \ref{plot_rel_l2_slfvnn} shows that the relative $L^2(\Omega)$ error of the sl-FVNN with respect to $u^0$ decreases at the observed rate $\ep^{1/2}$, from $8.4\times10^{-2}$ for $\ep=10^{-3}$ to $3.1\times10^{-3}$ for $\ep=10^{-6}$, which is the rate of $\|\theta\|_{L^2(\Omega)}$ in Lemma \ref{l:tht_est}. For the viscous solution, Theorem \ref{thm:scalar} gives the rate $\ep^{1/2}$ away from the inflow corner $(1,1)$ and the rate $\ep^{1/3}$ in $L^2(\Omega)$; see Remark \ref{rem:thm_scalar}. The error in $\Omega'$ is below $3\times10^{-3}$ for $\ep\leq10^{-3}$, whereas the FVNN fails for $\ep\leq10^{-3}$.

\noindent
{\bf Number of control volumes and size of the network.}
Table \ref{table_sens} shows the errors for $f=-1$ and for the forcing in (\ref{e:u0_example}) when we increase the number of control volumes to $M=40$, the number of neurons to $n=64$, or the number of hidden layers to two, one at a time. The FVNN still fails in most runs for $\ep=10^{-3}$ and in all runs for $\ep\leq10^{-4}$. The errors of the sl-FVNN change little; with two hidden layers, the error for $f=-1$ and $\ep=10^{-6}$ decreases from $1.7\times10^{-2}$ to $1.2\times10^{-2}$. One run of the sl-FVNN with $M=40$, $f=-1$, and $\ep=10^{-4}$ has large values near the boundary.

\begin{table}[]
\footnotesize
\setlength{\tabcolsep}{4pt}
\begin{tabular}{|l|ll|ll|}
\hline
 & \multicolumn{2}{c|}{\textbf{FVNN}} & \multicolumn{2}{c|}{\textbf{sl-FVNN}} \\ \hline
 & $L^{2}(\Omega)$ & $L^{2}(\Omega')$ & $L^{2}(\Omega)$ & $L^{2}(\Omega')$ \\ \hline
$\epsilon=10^{-1}$ & 6.21E-1$\pm$5.3E-5 (0) & 4.97E-1$\pm$3.8E-5 & 6.21E-1$\pm$1.9E-5 (0) & 4.97E-1$\pm$9.9E-6 \\
$\epsilon=10^{-2}$ & 1.13E2$\pm$1.7E2 (3) & 9.74E-2$\pm$4.7E-3 & 1.91E-1$\pm$5.8E-4 (0) & 9.49E-2$\pm$7.9E-4 \\
$\epsilon=10^{-3}$ & 1.43E0$\pm$7.0E-1 (5) & 1.08E0$\pm$1.0E0 & 5.49E-2$\pm$9.7E-4 (0) & 2.20E-2$\pm$2.0E-3 \\
$\epsilon=10^{-4}$ & 8.07E0$\pm$5.7E0 (5) & 9.97E-1$\pm$6.2E-1 & 2.25E-2$\pm$1.2E-3 (0) & 1.26E-2$\pm$2.4E-3 \\
$\epsilon=10^{-5}$ & 7.45E1$\pm$6.6E1 (5) & 4.62E0$\pm$3.8E0 & 1.94E-2$\pm$3.1E-3 (0) & 1.52E-2$\pm$4.2E-3 \\
$\epsilon=10^{-6}$ & 5.54E2$\pm$7.1E2 (5) & 3.28E0$\pm$2.8E0 & 1.69E-2$\pm$1.8E-3 (0) & 1.27E-2$\pm$2.7E-3 \\ \hline
\end{tabular}
\caption{Relative $L^2$ errors in $\Omega$ and in $\Omega'=(0.1,0.9)^2$ of the FVNN and sl-FVNN approximations,
\(\lVert u_\Theta-u^0\rVert/\lVert u^0\rVert\)
and
\(\lVert\widetilde{u}_\Theta-u^0\rVert/\lVert u^0\rVert\),
respectively, for \eqref{e:Burgers_scalar} with \(f=-1\) and \(M_x=M_y=20\): mean and standard deviation over five random initializations, and the number of failed runs in parentheses. The limit solution \(u^0\) is given in \eqref{limit_sol_f_-1}.}
\label{table2}
\end{table}

\begin{table}[]
\footnotesize
\setlength{\tabcolsep}{4pt}
\begin{tabular}{|l|l|l|l|l|}
\hline
forcing & $\epsilon$ & $\lVert u^\epsilon-u^0\rVert/\lVert u^0\rVert$ & FVNN & sl-FVNN \\ \hline
$f=-1$ & $10^{-1}$ & 6.20E-1 & 3.35E-3$\pm$9.1E-5 (0) & 3.38E-3$\pm$4.8E-5 (0) \\
 & $10^{-2}$ & 1.87E-1 & 1.27E2$\pm$1.9E2 (3) & 9.56E-3$\pm$7.6E-4 (0) \\
 & $10^{-3}$ & 5.46E-2 & 1.45E0$\pm$7.2E-1 (5) & 1.05E-2$\pm$2.3E-3 (0) \\ \hline
(\ref{e:Ex_scalar_2}) & $10^{-1}$ & 5.30E-1 & 7.30E-3$\pm$2.9E-3 (0) & 5.78E-3$\pm$2.1E-3 (0) \\
 & $10^{-2}$ & 1.55E-1 & 6.01E0$\pm$5.9E0 (3) & 2.14E-2$\pm$7.6E-3 (0) \\
 & $10^{-3}$ & 4.50E-2 & 2.29E0$\pm$1.1E0 (5) & 4.30E-2$\pm$1.8E-2 (0) \\ \hline
(\ref{e:u0_example}) & $10^{-1}$ & 7.25E-1 & 6.47E-3$\pm$2.7E-5 (0) & 6.63E-3$\pm$2.3E-4 (0) \\
 & $10^{-2}$ & 2.59E-1 & 6.37E0$\pm$1.3E1 (3) & 1.74E-2$\pm$6.6E-4 (0) \\
 & $10^{-3}$ & 8.32E-2 & 1.66E3$\pm$3.7E3 (5) & 4.45E-3$\pm$1.9E-4 (0) \\ \hline
\end{tabular}
\caption{Relative $L^2(\Omega)$ errors $\lVert u_\Theta-u^\epsilon\rVert/\lVert u^\epsilon\rVert$ and $\lVert\widetilde u_\Theta-u^\epsilon\rVert/\lVert u^\epsilon\rVert$ with respect to the finite difference reference solution $u^\epsilon$, with $M_x=M_y=20$: mean and standard deviation over five random initializations, and the number of failed runs in parentheses. The third column is the relative difference between $u^\epsilon$ and the limit solution $u^0$.}
\label{table_ueps}
\end{table}

\begin{table}[]
\scriptsize
\setlength{\tabcolsep}{3pt}
\begin{tabular}{|l|l|l|l|l|l|}
\hline
 & & $\epsilon=10^{-2}$ & $\epsilon=10^{-3}$ & $\epsilon=10^{-4}$ & $\epsilon=10^{-6}$ \\ \hline
\multicolumn{6}{|l|}{$f=-1$} \\ \hline
FVNN & default & 1.13E2$\pm$1.7E2 (3) & 1.43E0$\pm$7.0E-1 (5) & 8.07E0$\pm$5.7E0 (5) & 5.54E2$\pm$7.1E2 (5) \\
FVNN & $M=40$ & 2.10E-1$\pm$1.5E-2 (0) & 8.43E0$\pm$1.6E1 (3) & 2.39E0$\pm$7.6E-1 (5) & 7.22E1$\pm$7.0E1 (5) \\
FVNN & $n=64$ & 2.04E-1$\pm$1.7E-3 (0) & 2.43E0$\pm$1.6E0 (5) & 1.54E1$\pm$3.0E0 (5) & 9.53E2$\pm$1.2E3 (5) \\
FVNN & two hidden & 2.16E-1$\pm$1.6E-2 (0) & 1.98E0$\pm$1.8E0 (5) & 2.73E0$\pm$2.8E0 (5) & 1.58E1$\pm$3.3E1 (5) \\ \hline
sl-FVNN & default & 1.91E-1$\pm$5.8E-4 (0) & 5.49E-2$\pm$9.7E-4 (0) & 2.25E-2$\pm$1.2E-3 (0) & 1.69E-2$\pm$1.8E-3 (0) \\
sl-FVNN & $M=40$ & 1.89E-1$\pm$3.2E-4 (0) & 5.64E-2$\pm$1.1E-3 (0) & 2.27E1$\pm$5.1E1 (1) & 1.54E-2$\pm$2.4E-3 (0) \\
sl-FVNN & $n=64$ & 1.91E-1$\pm$1.3E-3 (0) & 5.48E-2$\pm$3.6E-4 (0) & 2.38E-2$\pm$2.1E-3 (0) & 1.74E-2$\pm$2.2E-3 (0) \\
sl-FVNN & two hidden & 1.91E-1$\pm$6.4E-4 (0) & 5.37E-2$\pm$2.9E-4 (0) & 1.95E-2$\pm$9.0E-4 (0) & 1.21E-2$\pm$2.3E-3 (0) \\ \hline
\multicolumn{6}{|l|}{forcing (\ref{e:u0_example})} \\ \hline
FVNN & default & 5.89E0$\pm$1.1E1 (3) & 1.66E3$\pm$3.7E3 (5) & 2.48E1$\pm$3.3E1 (5) & 1.00E0$\pm$6.5E-5 (5) \\
FVNN & $M=40$ & 3.61E-1$\pm$1.5E-1 (1) & 5.21E0$\pm$1.0E1 (5) & 1.77E1$\pm$3.6E1 (5) & 1.00E0$\pm$4.2E-5 (5) \\
FVNN & $n=64$ & 2.82E-1$\pm$3.9E-3 (0) & 5.21E0$\pm$6.2E0 (5) & 3.19E1$\pm$2.7E1 (5) & 1.00E0$\pm$7.2E-5 (5) \\
FVNN & two hidden & 4.60E-1$\pm$3.1E-1 (1) & 1.91E0$\pm$1.6E0 (5) & 4.38E0$\pm$4.0E0 (5) & 1.00E0$\pm$1.3E-4 (5) \\ \hline
sl-FVNN & default & 2.69E-1$\pm$3.8E-4 (0) & 8.36E-2$\pm$4.6E-5 (0) & 2.65E-2$\pm$1.0E-4 (0) & 3.08E-3$\pm$3.1E-4 (0) \\
sl-FVNN & $M=40$ & 2.62E-1$\pm$2.0E-3 (0) & 8.37E-2$\pm$8.0E-5 (0) & 2.64E-2$\pm$2.4E-5 (0) & 3.62E-3$\pm$1.8E-4 (0) \\
sl-FVNN & $n=64$ & 2.69E-1$\pm$4.6E-4 (0) & 8.36E-2$\pm$2.2E-5 (0) & 2.65E-2$\pm$8.3E-5 (0) & 3.24E-3$\pm$3.2E-4 (0) \\
sl-FVNN & two hidden & 2.67E-1$\pm$2.1E-3 (0) & 8.36E-2$\pm$1.7E-5 (0) & 2.64E-2$\pm$3.2E-5 (0) & 3.17E-3$\pm$5.3E-4 (0) \\ \hline
\end{tabular}
\caption{Relative $L^2(\Omega)$ errors with respect to $u^0$ when the number of control volumes $M=M_x=M_y$, the number $n$ of neurons, or the number of hidden layers is changed from the default setting $M=20$, $n=32$, and one hidden layer: mean and standard deviation over five random initializations, and the number of failed runs in parentheses.}
\label{table_sens}
\end{table}

\subsection{Vector stationary Burgers equations}\label{S.Burgers_vector_comp} 
 
Concerning the full stationary vector Burgers system (\ref{e:Burgers_vector}), we consider the
cases when the viscosity parameter $\varepsilon>0$ is sufficiently small and the
viscous solution $\blds u=(u,v)$ develops boundary layers near the outflow
boundaries at $x=0$ and $y=0$.  
Motivated by the vector asymptotic expansion in
Section  \ref{S.Burgers_vector}, we construct below the FVNN and sl-FVNN approximations for the
vector Burgers equations and compare their performance.

\subsubsection{Finite Volume Neural Network (FVNN) approximations}

We introduce a two-layer vector-valued neural network
\begin{equation}\label{e:NN_vector}
\widehat{\blds u}(x,y;\Theta)
=
\bigl(\widehat u(x,y;\Theta_u),
\, \widehat v(x,y;\Theta_v)\bigr), 
\end{equation} 
where the two components are represented by two scalar neural networks of the
form defined in (\ref{e:NN}), with learning parameters $\Theta_u$ and $\Theta_v$,
respectively. The set of learning parameters $\Theta$ is the union of $\Theta_u$ and $\Theta_v$.

\bigskip

We define the standard FVNN approximation $\blds{u}_\Theta$ of $\blds u$ by
imposing the homogeneous Dirichlet boundary condition as a hard constraint in the form, 
\begin{equation}\label{e:FVNN_vector}
\begin{array}{rl}
\blds u_\Theta(x,y;\Theta)
& 
\spacer
=
\bigl(u_\Theta(x,y;\Theta_u), \, v_\Theta(x,y;\Theta_v)\bigr)\\
&
=
x(1-x)y(1-y)\widehat{\blds u}(x,y;\Theta)
+ 
(g(x, y), \, g(x, y)). 
\end{array}
\end{equation}
As in the scalar case, the function $g$ biases both trainable components toward the componentwise negative branch considered in Section \ref{S.Burgers_vector}. 
Since $g=0$ on $\pa\Omega$, it does not alter the homogeneous boundary condition. 

Using the same uniform collocation set $\mathcal T$ and control volumes $K_{ij}$
defined in (\ref{e:points_Omega_1})--(\ref{e:points_Omega_3}),  
we define the finite volume residuals for a vector-valued
approximation $\blds U=(U,V)$ 
by
\begin{equation}
\begin{aligned}
R^u_{ij}(\blds U)
={}&
-\frac{\varepsilon}{h_x}
\left(\partial_xU(x_{i+1},y_j)-\partial_xU(x_{i-1},y_j)\right)
-\frac{\varepsilon}{h_y}
\left(\partial_yU(x_i,y_{j+1})-\partial_yU(x_i,y_{j-1})\right)
\\
&+
\frac{U(x_{i+1},y_j)^2-U(x_{i-1},y_j)^2}{2h_x}
+\frac{(UV)(x_i,y_{j+1})-(UV)(x_i,y_{j-1})}{2h_y}
\\
&+\frac{V_{i,j}\bigl(U_{i,j+1}-U_{i,j-1}\bigr)-U_{i,j}\bigl(V_{i,j+1}-V_{i,j-1}\bigr)}{2h_y}
-f_1(x_i,y_j),
\end{aligned} 
\end{equation}
and
\begin{equation}
\begin{aligned}
R^v_{ij}(\blds U)
={}&
-\frac{\varepsilon}{h_x}
\left(\partial_xV(x_{i+1},y_j)-\partial_xV(x_{i-1},y_j)\right)
-\frac{\varepsilon}{h_y}
\left(\partial_yV(x_i,y_{j+1})-\partial_yV(x_i,y_{j-1})\right)
\\
&+\frac{(UV)(x_{i+1},y_j)-(UV)(x_{i-1},y_j)}{2h_x}
+
\frac{V(x_i,y_{j+1})^2-V(x_i,y_{j-1})^2}{2h_y}
\\
&+\frac{U_{i,j}\bigl(V_{i+1,j}-V_{i-1,j}\bigr)-V_{i,j}\bigl(U_{i+1,j}-U_{i-1,j}\bigr)}{2h_x}
-f_2(x_i,y_j),
\end{aligned}
\end{equation}
where $U_{k,l}=U(x_k,y_l)$ and $V_{k,l}=V(x_k,y_l)$.
Using these residuals, we define the vector finite volume loss to train
$\blds u_\Theta$ for (\ref{e:Burgers_vector}) as
\begin{equation}\label{e:loss_vector}
L^{\mathrm{vec}}_{FV}(\Theta;\mathcal T)
=
\frac{1}{M_xM_y}
\sum_{i=1}^{M_x}\sum_{j=1}^{M_y}
\left(
\left|R^u_{ij}(\blds u_\Theta)\right|^2
+
\left|R^v_{ij}(\blds u_\Theta)\right|^2
\right). 
\end{equation}

\par
In (\ref{e:loss_vector}), the terms $U\partial_xU$ and $V\partial_yV$ are written in the divergence forms $\partial_x(U^2/2)$ and $\partial_y(V^2/2)$, whereas the cross terms are written in the skew-symmetric forms
\[
V\partial_yU=\frac12\partial_y(UV)+\frac12\bigl(V\partial_yU-U\partial_yV\bigr),
\qquad
U\partial_xV=\frac12\partial_x(UV)+\frac12\bigl(U\partial_xV-V\partial_xU\bigr).
\]
The first parts are evaluated as fluxes through the faces, and the second parts by centered differences with the coefficients at the cell center. The second parts vanish at leading order across an outflow layer, because the two components of the vector corrector in Section \ref{S.Burgers_vector} share the same layer profile. Hence, as in the scalar case, the residuals capture the leading-order flux balance also in the control volumes adjacent to the outflow boundary, although the layer is not resolved by the collocation points. Since the velocity field of (\ref{e:Burgers}) is not divergence free, the second parts cannot be written as fluxes, and hence the vector loss is not conservative.
\par

This FVNN construction is a direct vector-valued analogue of the scalar FVNN
approximation in Section \ref{S.Burgers_scalar_comp}.  
It retains the practical advantage of requiring only first derivatives of the neural networks. However, its trial function does not explicitly encode the coupled outflow-layer structure predicted by the vector asymptotic analysis.

\subsubsection{Singular layer Finite Volume Neural Network (sl-FVNN) approximations}

We now construct a semi-analytic modification of the vector FVNN approximation
(\ref{e:FVNN_vector}).
To this end, we recall the vector asymptotic expansion and the corresponding corrector
function constructed in Section \ref{S.Burgers_vector}.
\smallskip

Consider the two-layer vector neural network
$\widehat{\blds u}(x,y;\Theta)=(\widehat u(x,y;\Theta_u),\widehat v(x,y;\Theta_v))$ as
in (\ref{e:NN_vector}). We define the outer part of the trial function,
\begin{equation}\label{e:u_c_vector}
\widehat{\blds u}_c(x,y;\Theta)
=
\bigl(\widehat u_c(x,y;\Theta_u),\,\widehat v_c(x,y;\Theta_v)\bigr)
=
\widehat{\blds u}(x,y;\Theta)(1-x)(1-y)
+
(g(x, y), \, g(x, y)).
\end{equation}
Following the methodology of building the analytic vector corrector in Section \ref{S.Burgers_vector},
we define a vector corrector function for $\widehat{\blds{u}}_c$, using  $\widehat u_c$ and $\widehat v_c$ instead of $u^0$ and $v^0$, in the form,
\begin{equation}\label{e:corrector_COMP_vector}
\boldsymbol\theta^\Theta(x,y;\Theta)
=
\bigl(\theta_u^\Theta(x,y;\Theta ),\theta_v^\Theta(x,y;\Theta )\bigr)
\mathrel{=}
\sum_{i=1,2,4}\bigl(\theta_{u,i}^\Theta,\theta_{v,i}^\Theta\bigr)\operatorname{ReLU}(\rho_i).
\end{equation}
Here $\theta_{u,i}^\Theta$ and $\theta_{v,i}^\Theta$ are given by (\ref{e:tht_u_v_i_simple}) with the profiles (\ref{e:tht_u_i_bar}) and (\ref{e:tht_u_i_tilde}), where $u^0$ and $v^0$ are replaced by $\widehat u_c$ and $\widehat v_c$ in these profiles and in (\ref{e:M_i_L}) and (\ref{e:M_i_R}), and $M_{i,L}$ and $M_{i,R}$ are replaced by their negative parts $M^\Theta_{i,L}=-\operatorname{ReLU}(-M_{i,L})$ and $M^\Theta_{i,R}=-\operatorname{ReLU}(-M_{i,R})$, as in the scalar case. Unlike in (\ref{e:u_c_scalar}), we do not use the shift $-1$ in (\ref{e:u_c_vector}).

Using the corrector $\blds{\tht}^\Tht$ in (\ref{e:corrector_COMP_vector}), we define the vector
sl-FVNN approximation by
\begin{equation}\label{e:sl_FVNN_vector}
\begin{array}{rl}
\widetilde{\blds u}_\Theta(x,y)
& \spacer
=
\bigl(\widetilde u_\Theta(x,y),\widetilde v_\Theta(x,y)\bigr)\\
&
=
\widehat{\blds u}_c(x,y;\Theta)+\boldsymbol\theta^\Theta(x,y;\Theta),
\end{array}
\end{equation}
and use the vector loss function defined in (\ref{e:loss_vector}) to train this sl-FVNN
approximation, with $\blds u_\Theta$ replaced by $\widetilde{\blds u}_\Theta$.

The factor $(1-x)(1-y)$ in (\ref{e:u_c_vector}) enforces the inflow boundary condition on $x=1$ and
$y=1$, where $\boldsymbol\theta^\Theta$ vanishes, while the corrector $\boldsymbol\theta^\Theta$ enforces the outflow boundary
behavior on $x=0$ and $y=0$. As in the scalar case, the amplitudes and the decay rate of each layer profile are given by the same boundary traces of $\widehat{\blds u}_c$.  Thus the ansatz is designed to satisfy the homogeneous
Dirichlet condition on the whole boundary while explicitly incorporating the vector
outflow layer structure.  

The vector construction is more than a componentwise application of the scalar corrector. The two components of the layer corrector share the decay rate $M^\Tht_{i,*}$, $*=L,R$, which is determined by the network-dependent normal transport coefficient, that is, by $\widehat v_c$ on the side $y=0$ and by $\widehat u_c$ on the side $x=0$.
Consequently, changes in either trainable component alter the layer scale experienced by both components. This reflects the coupled transport mechanism derived in Section \ref{S.Burgers_vector} and constitutes the principal novelty of the vector sl-FVNN ansatz.

\subsubsection{Numerical Comparison}\label{S.COMP_vector}

To compare the FVNNs and sl-FVNNs applied to the stationary vector Burgers system
(\ref{e:Burgers_vector}), 
we choose smooth forcing $\blds f=(f_1,f_2)$, 
\begin{equation}\label{e:forcing_vector_F}
    f_1(x, y) = -0.5, 
\qquad
    f_2(x, y) = -0.5\, e^{x+y}.  
\end{equation}
Both forcing component functions are smooth and negative throughout the domain, in accordance with the componentwise negative regime considered in Section \ref{S.Burgers_vector}. As in the scalar case, since the forcing does not vanish on the inflow sides, the limit solution is not smooth up to the inflow sides.  

\begin{figure}
    \centering
    \includegraphics[width=\linewidth]{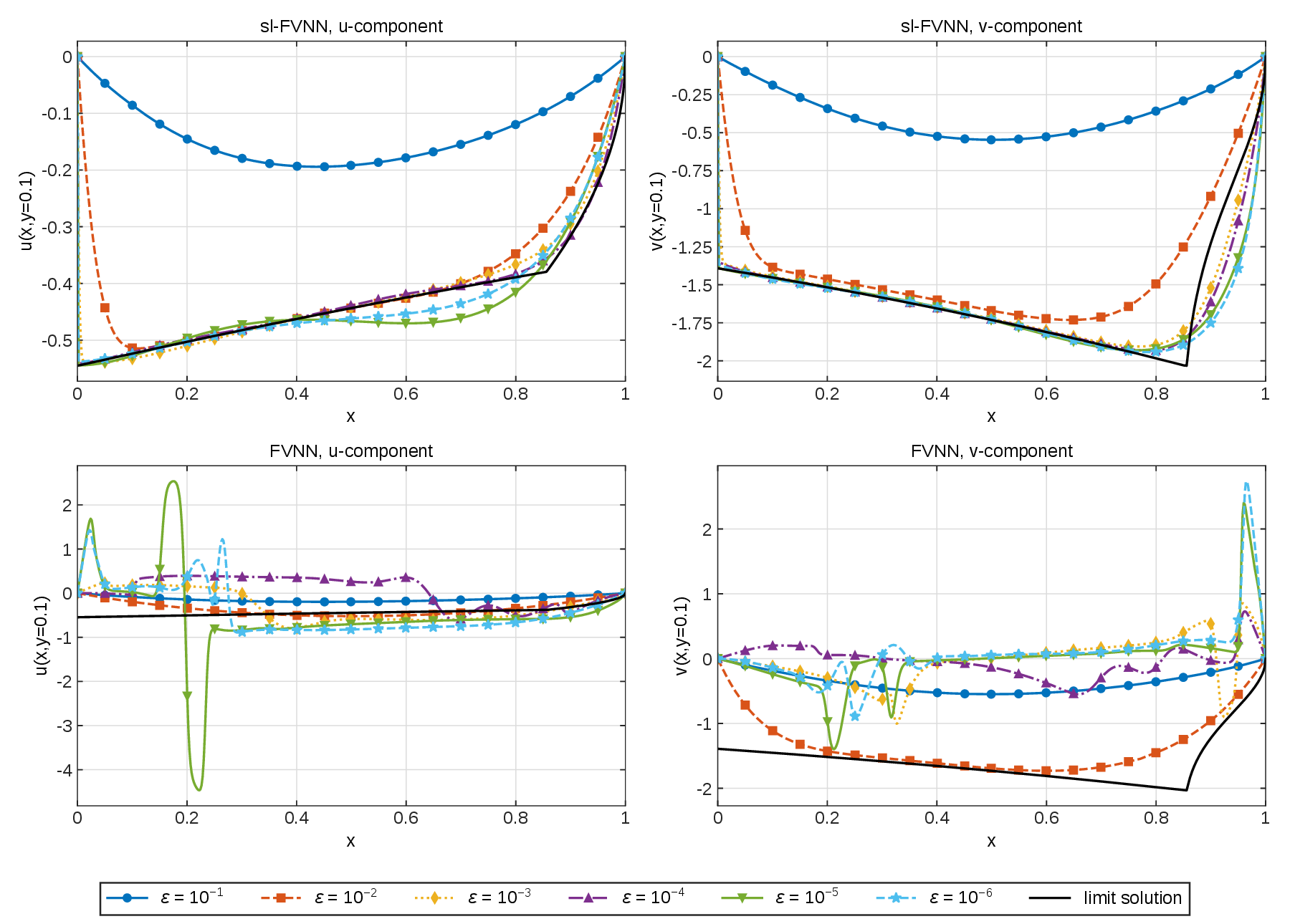}
    \caption{Slices at $y=0.1$ of the sl-FVNN prediction $\widetilde{\blds u}_\Theta$ (top) and the FVNN prediction $\blds u_\Theta$ (bottom) for (\ref{e:Burgers_vector}) with (\ref{e:forcing_vector_F}) and $M_x=M_y=20$, for the $u$-component (left) and the $v$-component (right), and the limit solution $(u^0,v^0)$.}
    \label{f:vec_slices}
\end{figure}

\begin{figure}
    \centering
    \includegraphics[width=\linewidth]{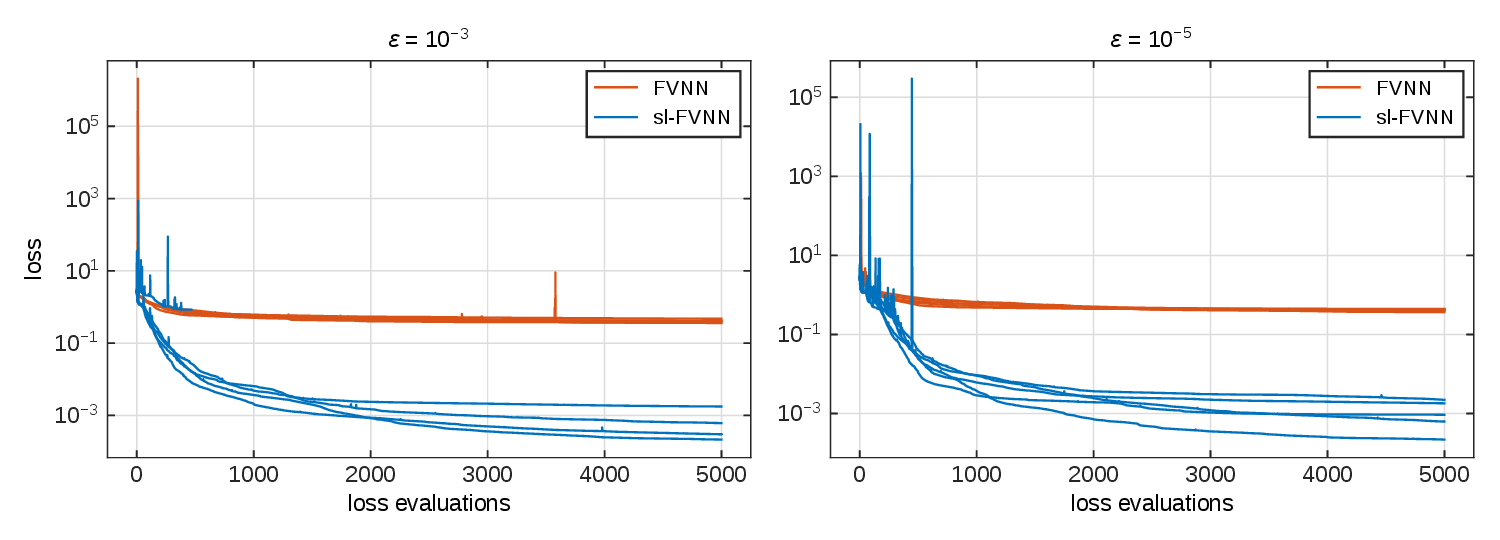}
    \caption{The loss versus the number of its evaluations for (\ref{e:Burgers_vector}) with (\ref{e:forcing_vector_F}) and $M_x=M_y=20$, for $\ep=10^{-3}$ (left) and $\ep=10^{-5}$ (right): five runs of the FVNN and five runs of the sl-FVNN.}
    \label{f:loss_vec}
\end{figure}

Table \ref{table_vec} reports the relative errors in $\Omega'=(0.1,0.9)^2$ of both methods with respect to the limit solution $(u^0,v^0)$, which we compute by integrating the characteristic equations $\dot x=u^0$, $\dot y=v^0$, $\dot u^0=f_1$, $\dot v^0=f_2$ from rest on the inflow sides. For $\ep\leq10^{-3}$, we count a run as failed if one of the two errors is larger than $0.3$. The standard FVNN fails in all runs for $\ep\leq10^{-3}$: its loss stays near $0.4$ (Figure \ref{f:loss_vec}), and its predictions oscillate and, for some $\ep$, have the wrong sign in the interior (the bottom row of Figure \ref{f:vec_slices}). The sl-FVNN reduces the loss to about $10^{-3}$, and, for $\ep\leq10^{-4}$, its errors are $(2.6$--$6.0)\times10^{-2}$ for $u$ and $(1.9$--$2.0)\times10^{-2}$ for $v$. For $\ep=10^{-3}$, one of the five sl-FVNN runs stops at the loss $0.85$ after $467$ evaluations of the loss.

\begin{figure}
    \centering
    \includegraphics[width=0.95\textwidth]{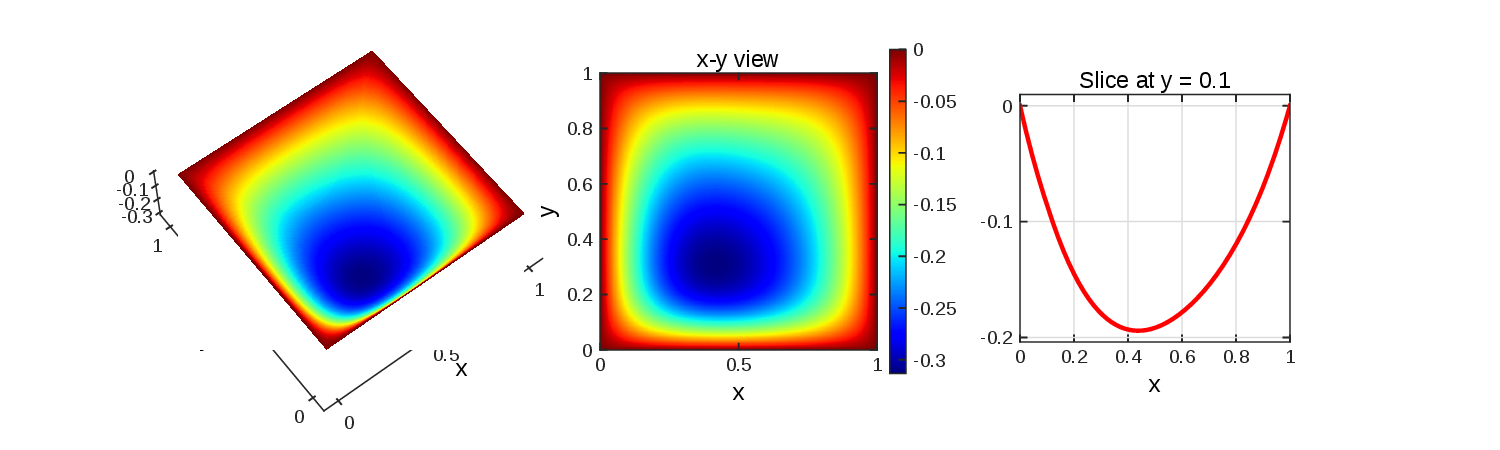}

    \vspace{0.5em}
    \includegraphics[width=0.95\textwidth]{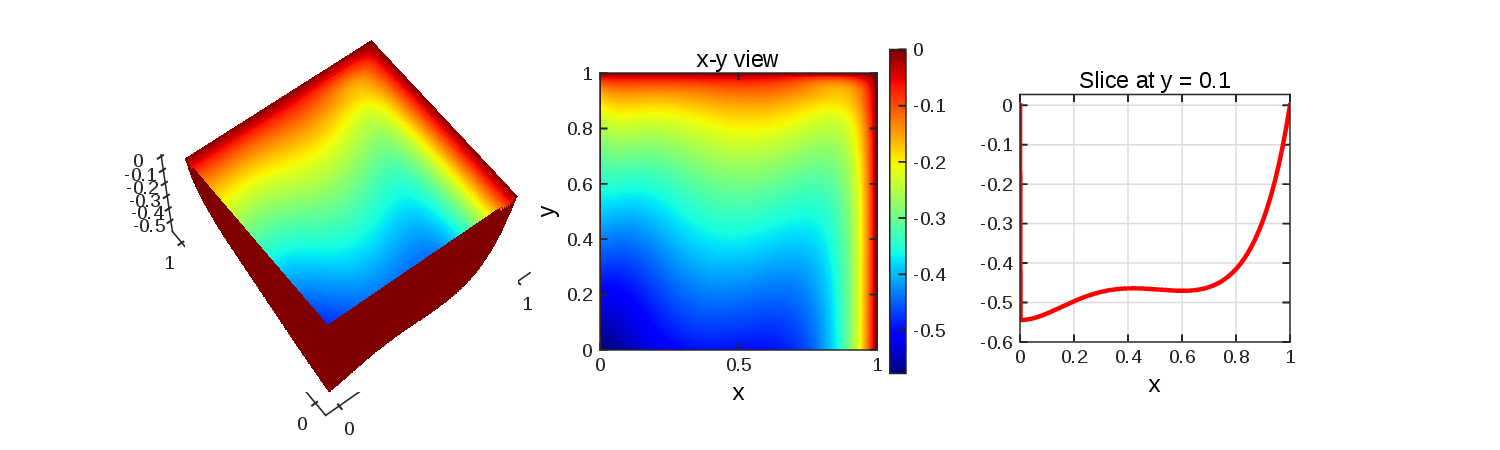}

    \vspace{0.5em}
    \includegraphics[width=0.95\textwidth]{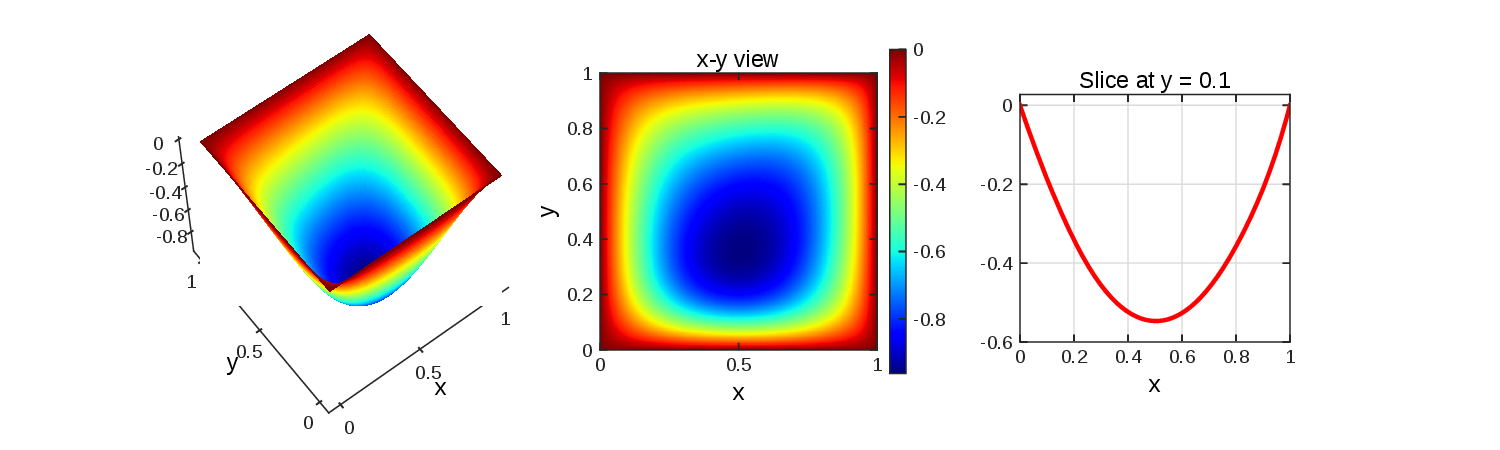}

    \vspace{0.5em}
    \includegraphics[width=0.95\textwidth]{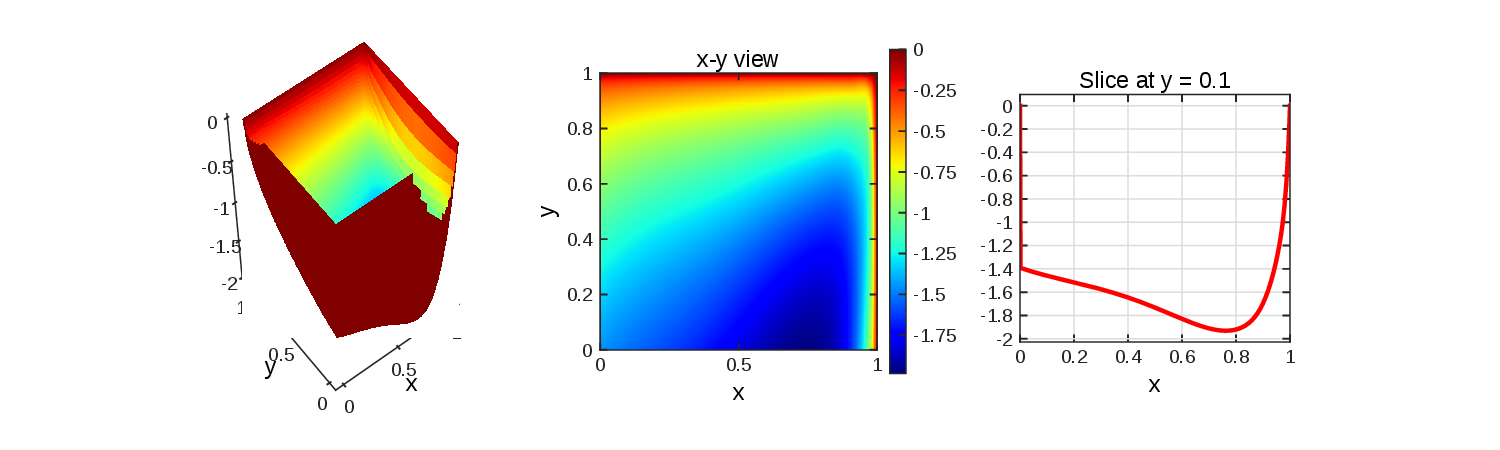}
        \caption{sl-FVNN predictions $\widetilde{u}_\Theta$ and $\widetilde{v}_\Theta$ for the solution $(u,v)$ to (\ref{e:Burgers_vector}) with $f_1 = -0.5,\ f_2= -0.5\exp(x+y)$ in a square domain with $M_x = M_y = 20$: $\widetilde u_\Theta$ with $\ep=10^{-1}$ (first row) and $\ep=10^{-5}$ (second row), and $\widetilde v_\Theta$ with $\ep=10^{-1}$ (third row) and $\ep=10^{-5}$ (fourth row).}\label{f:Burgers_vector_1}
\end{figure}

Figure \ref{f:Burgers_vector_1} shows the two components of the sl-FVNN prediction for $\ep=10^{-1}$ and $\ep=10^{-5}$. As $\ep$ decreases, the interior smooth part becomes increasingly stable, while the changes needed to satisfy the homogeneous boundary condition are concentrated in the boundary layers near $x=0$ and $y=0$, and the corner $P_1=(0,0)$ contains the simultaneous influence of the two adjacent layers. The $v$-component has a larger magnitude and a more strongly nonuniform interior structure than the $u$-component, and it exhibits the same separation of scales. The top row of Figure \ref{f:vec_slices} shows the slices at $y=0.1$ for all $\ep$.

\begin{table}[]
\footnotesize
\setlength{\tabcolsep}{4pt}
\begin{tabular}{|l|ll|ll|}
\hline
 & \multicolumn{2}{c|}{\textbf{FVNN}} & \multicolumn{2}{c|}{\textbf{sl-FVNN}} \\ \hline
 & $u$ & $v$ & $u$ & $v$ \\ \hline
$\epsilon=10^{-1}$ & 4.20E-1$\pm$1.5E-4 & 5.40E-1$\pm$6.0E-5 & 4.20E-1$\pm$8.9E-4 & 5.41E-1$\pm$3.3E-4 \\
$\epsilon=10^{-2}$ & 3.00E-1$\pm$1.1E-1 & 1.48E-1$\pm$1.7E-2 & 5.56E-2$\pm$3.7E-3 & 1.26E-1$\pm$2.1E-3 \\
$\epsilon=10^{-3}$ & 2.09E0$\pm$6.0E-1 (5) & 9.15E-1$\pm$1.9E-1 & 2.50E-1$\pm$4.9E-1 (1) & 1.60E-1$\pm$2.9E-1 \\
$\epsilon=10^{-4}$ & 1.89E0$\pm$4.8E-1 (5) & 9.71E-1$\pm$1.4E-1 & 2.63E-2$\pm$1.2E-2 (0) & 1.93E-2$\pm$1.7E-4 \\
$\epsilon=10^{-5}$ & 2.76E0$\pm$1.5E0 (5) & 8.94E-1$\pm$1.7E-1 & 5.98E-2$\pm$4.1E-2 (0) & 2.03E-2$\pm$1.1E-3 \\
$\epsilon=10^{-6}$ & 2.10E0$\pm$5.8E-1 (5) & 9.03E-1$\pm$2.1E-1 & 3.75E-2$\pm$1.0E-2 (0) & 2.03E-2$\pm$4.8E-4 \\ \hline
\end{tabular}
\caption{Relative $L^2(\Omega')$ errors, $\Omega'=(0.1,0.9)^2$, of the two components of the FVNN and sl-FVNN approximations for (\ref{e:Burgers_vector}) with (\ref{e:forcing_vector_F}) and $M_x=M_y=20$, with respect to the limit solution $(u^0,v^0)$: mean and standard deviation over five random initializations, and, for $\epsilon\leq10^{-3}$, the number of failed runs in parentheses.}
\label{table_vec}
\end{table}

\clearpage
\section*{Conclusion}

We developed FVNN and sl-FVNN methods for stationary two-dimensional viscous Burgers equations in a square domain. For the scalar equation, we derived explicit nonlinear layer correctors in local polar coordinates and combined them through angular interpolation and partition functions. We established estimates for these correctors and justified the resulting asymptotic expansion and vanishing-viscosity limit under a stationary stability condition.

For the vector system, the boundary layer equations are nonlinear and coupled. The square geometry provides a sequential side-layer structure that leads to a practical vector-valued sl-FVNN ansatz.  

The numerical experiments show that a standard FVNN may become unreliable as the outflow layers become increasingly thin. In contrast, the sl-FVNN remains stable because the layer amplitudes, decay rates, and corner geometry are incorporated directly into the approximation space. Since the two methods use the same finite volume residuals and the same network architectures, the improvement is attributable to the asymptotically enriched trial function.

These results demonstrate that embedding known singular structures into neural-network approximations can substantially improve their robustness for nonlinear singular perturbation problems. Future work will address the rigorous vector theory, higher-order correctors, adaptive control-volume grids, and extensions to more general domains.

\section*{Acknowledgments}
Gie was partially supported by the Fulbright U.S. Scholar Program, which is sponsored by the U.S. Department of State and the Korean-American Educational Commission. 
Gie also gratefully acknowledges the hospitality of Seoul National University during his visit.
Jung was supported by a grant from the National Research Foundation of Korea (NRF) funded by the Korea government (MSIT) (No. 2023R1A2C1003120) and by the 2025 Research Fund (1.250007.01) of UNIST (Ulsan National Institute of Science \& Technology).
We acknowledge the use of the Zurada system at the University of Louisville for the computations in this study.

\section*{Code availability}
The codes used for the computations in this article are available from the authors upon reasonable request.

\appendix

\section{\texorpdfstring{Proofs of Lemma \ref{l:tht_est} and Theorem \ref{thm:scalar}}{Proofs of Lemma 2.1 and Theorem 2.2}}
\label{app:coercivity}

\par
In this appendix, we prove Lemma \ref{l:tht_est} and Theorem \ref{thm:scalar}. We collect pointwise bounds on the elementary profiles and prove Lemma \ref{l:tht_est} in Section \ref{app:profiles}, introduce a truncated approximation and prove the coercivity of the associated energy form in Section \ref{app:coer}, estimate the residual of $u^0+\theta$ in Section \ref{app:residual}, and complete the proof in Section \ref{app:proof}.

Throughout this appendix, we write
\[
D=\partial_x+\partial_y,
\qquad
L_0=\|\nabla u^0\|_{L^\infty(\Omega)},
\qquad
\|\cdot\|=\|\cdot\|_{L^2(\Omega)},
\]
and, for $i=1,2,4$,
\[
R_i=\operatorname{ReLU}(\rho_i),
\qquad
\Psi_i=\operatorname{ReLU}(1-r_i),
\qquad
T_i=\{(x,y)\in\Omega:\rho_i(x,y)>0\},
\]
so that $T_i$ is the open triangle with vertices $P_{i-1}$, $P_i$, and $P_{i+1}$. We denote by $C$ and $c$ generic positive constants that depend only on $u^0$, $\sigma_0$, and the cutoff function $\chi$ in Section \ref{app:coer}. In particular, they are independent of $\varepsilon$ and of the parameters $K$ and $c_\ell$ in Section \ref{app:coer}. We assume $0<\varepsilon\le1/2$.

\subsection{The elementary profiles}\label{app:profiles}

For $i=1,2,4$, we use the polar coordinates $(r,\eta)=(r_i,\eta_i)$ centered at $P_i$ in the sector $\Omega_i$, and we write $T_i(r)=\{\eta:(r,\eta)\in T_i\}$ for $0<r<1$. We write the nonzero elementary profiles in (\ref{e:Corrector_scalar_SIMPLE}) as
\[
\theta_{1,L}=\bar\theta_1,
\qquad
\theta_{1,R}=\tilde\theta_1,
\qquad
\theta_{2,R}=\tilde\theta_2,
\qquad
\theta_{4,L}=\bar\theta_4 .
\]
In what follows, $(i,*)$ denotes one of the four pairs $(1,L)$, $(1,R)$, $(2,R)$, and $(4,L)$, and the sums over $*$ are over these pairs. For each $(i,*)$, we let $\zeta_{i,*}=|\eta-\eta_{i,*}|\in(0,\pi/2)$ be the angular distance to the side $\eta=\eta_{i,*}$ of $\Omega_i$, and we set
\[
\alpha_{i,*}=1-\frac2\pi\zeta_{i,*},
\qquad
\hat\zeta=\min\{\eta-\eta_{i,L},\,\eta_{i,R}-\eta\}\in(0,\pi/4],
\]
so that $\theta_i=\sum_*\alpha_{i,*}\theta_{i,*}$ by (\ref{e:Corrector_scalar_SIMPLE}), and $\hat\zeta$ is the angular distance to the nearer side of $\Omega_i$. Using
\begin{equation}\label{eq:app-Q}
Q(z)=\frac{e^{-z}}{1+e^{-z}},
\qquad
0<Q(z)\le e^{-z},
\qquad
|Q'(z)|=Q(z)\bigl(1-Q(z)\bigr)\le e^{-z},
\qquad z\ge0,
\end{equation}
and $\gamma_1(s)=-u^0(s,0)$ and $\gamma_4(s)=-u^0(0,s)$ for $0\le s\le1$, we write the profiles in (\ref{theta0_explicit_bar}) and (\ref{theta0_explicit_tilde}) in the form
\begin{equation}\label{eq:app-profile}
\theta_{i,*}=2a_{i,*}(r)\,Q(z_{i,*}),
\qquad
z_{i,*}=\frac{\lambda_{i,*}(r)\,\zeta_{i,*}}{\varepsilon},
\qquad
\lambda_{i,*}(r)=r\,a_{i,*}(r),
\end{equation}
where $a_{i,*}(r)$ is the value of $-u^0$ at the point of the side $\eta=\eta_{i,*}$ at distance $r$ from $P_i$, that is,
\[
a_{1,L}(r)=\gamma_1(r),
\qquad
a_{1,R}(r)=\gamma_4(r),
\qquad
a_{2,R}(r)=\gamma_1(1-r),
\qquad
a_{4,L}(r)=\gamma_4(1-r).
\]
In the polar coordinates centered at $P_i$, $D=(\cos\eta+\sin\eta)\partial_r+(\cos\eta-\sin\eta)r^{-1}\partial_\eta$. We set $c_{i,*}=\cos\eta_{i,*}-\sin\eta_{i,*}$, so that $c_{1,L}=c_{4,L}=1$ and $c_{1,R}=c_{2,R}=-1$. Then (\ref{obl_0}) and (\ref{obl_1}) read
\begin{equation}\label{eq:app-profile-eq}
-\frac{\varepsilon}{r^2}\partial_\eta^2\theta_{i,*}
+\bigl(u^0|_{\eta=\eta_{i,*}}+\theta_{i,*}\bigr)\frac{c_{i,*}}{r}\partial_\eta\theta_{i,*}
=0 .
\end{equation}
Finally, we set $d_1(r)=1-r$ and $d_2(r)=d_4(r)=r$, which is the distance from the point of the outflow side at distance $r$ from $P_i$ to the inflow end of this side, and we introduce
\begin{equation}\label{eq:app-E}
\hat\lambda_i(r)=\frac{\sigma_0}{2}\,r\,d_i(r),
\qquad
\mathcal E_\nu=\exp\Bigl(-\nu\frac{\hat\lambda_i(r)\,\hat\zeta}{\varepsilon}\Bigr)
\quad\text{in }\Omega_i,
\qquad \nu>0 .
\end{equation}

\begin{lemma}\label{lem:app-amplitude}
For $j=1,4$ and $0\le s\le1$,
\begin{equation}\label{eq:app-g}
\frac{\sigma_0}{2}(1-s)\le \gamma_j(s)\le L_0(1-s),
\qquad
|\gamma_j'(s)|\le L_0 .
\end{equation}
Consequently, for every $(i,*)$ and $0<r<1$,
\begin{equation}\label{eq:app-a}
\frac{\sigma_0}{2}d_i\le a_{i,*}\le L_0d_i,
\qquad
|a_{i,*}'|\le L_0,
\qquad
\hat\lambda_i\le\lambda_{i,*}\le L_0rd_i,
\end{equation}
and $|\lambda_{1,*}'|\le L_0$ and $|\lambda_{i,*}'|\le2L_0r$ for $i=2,4$.
\end{lemma}

\begin{proof}
For $0\le s\le1$, the segment $\{(s+t,t):0\le t\le1-s\}$ joins $(s,0)$ to the point $(1,1-s)$ of the inflow side $x=1$, where $u^0=0$. Since $r_3(s+t,t)\ge1-t$, we deduce from (\ref{e:stability_condition}) that
\[
\gamma_1(s)
=\int_0^{1-s}Du^0(s+t,t)\,dt
\ge\sigma_0\int_0^{1-s}(1-t)\,dt
=\frac{\sigma_0}{2}(1-s)(1+s)
\ge\frac{\sigma_0}{2}(1-s).
\]
Since $u^0(1,0)=0$, we have $\gamma_1(s)\le L_0(1-s)$, and $|\gamma_1'|=|\partial_xu^0(\cdot,0)|\le L_0$. The function $\gamma_4$ is treated in the same way. Then (\ref{eq:app-g}) implies (\ref{eq:app-a}), which in turn implies the bounds for $\lambda_{i,*}'=a_{i,*}+ra_{i,*}'$.
\end{proof}

\begin{lemma}\label{lem:app-geometry}
For $i\in\{1,2,4\}$, we have $T_i\subset\Omega_i$, and, in $\Omega_i$,
\begin{equation}\label{eq:app-R}
\rho_i=1-r(\cos\zeta+\sin\zeta),
\qquad
0\le R_i\le\Psi_i,
\qquad
|\partial_\eta R_i|\le r,
\end{equation}
where $\zeta$ is the angular distance to either side of $\Omega_i$. Moreover,
\begin{equation}\label{eq:app-geo}
\begin{aligned}
&\hat\zeta\le3(1-r)
\ \text{ and }\ 
|u^0|\le4L_0d_i
\ \text{ in }T_i,\\
&\bigl|u^0-u^0|_{\eta=\eta_{i,*}}\bigr|\le L_0r\zeta_{i,*}
\ \text{ and }\ 
\alpha_{i,*}\zeta_{i,*}\le\hat\zeta
\ \text{ in }\Omega_i,
\end{aligned}
\end{equation}
and
\begin{equation}\label{eq:app-M}
\Psi_1+\Psi_2+\Psi_4\le M_\Psi:=2-\frac{1}{\sqrt2}
\qquad\text{in }\Omega .
\end{equation}
\end{lemma}

\begin{proof}
In $T_1$, $r_1\le x+y<1$, and, in $T_2$, $r_2^2=(1-x)^2+y^2<(1-x)^2+x^2\le1$. Hence $T_1\subset\Omega_1$ and $T_2\subset\Omega_2$, and, in the same way, $T_4\subset\Omega_4$. Using (\ref{e:rho}), a direct computation gives the formula for $\rho_i$ in (\ref{eq:app-R}). Since $\cos\zeta+\sin\zeta\ge1$ for $0\le\zeta\le\pi/2$, we have $R_i\le\Psi_i$, and $|\partial_\eta R_i|=r|\cos\zeta-\sin\zeta|\le r$ in $T_i$, while $\partial_\eta R_i=0$ in $\Omega_i\setminus\overline{T_i}$. The function $\cos s+\sin s$ is concave, and hence $\cos s+\sin s\ge1+\frac4\pi(\sqrt2-1)s\ge1+s/2$ for $0\le s\le\pi/4$. Since $\cos\zeta+\sin\zeta$ is symmetric with respect to $\zeta=\pi/4$, we have $1+\hat\zeta/2<1/r$ in $T_i$, that is, $\hat\zeta<2(1-r)/r$, which implies $\hat\zeta\le3(1-r)$ if $r\ge2/3$, and the same inequality holds if $r<2/3$, since $\hat\zeta\le\pi/4<1$.

For $i=2,4$, since $u^0(P_i)=0$, we have $|u^0|\le L_0r=L_0d_i$. For $(x,y)\in T_1$ with $\eta\le\pi/4$, we have $\hat\zeta=\eta\le3(1-r)$, and hence
\[
|(x,y)-P_2|^2=(1-r)^2+2r(1-\cos\eta)\le(1-r)^2+\eta^2\le10(1-r)^2,
\]
and $u^0(P_2)=0$ implies $|u^0(x,y)|\le\sqrt{10}\,L_0(1-r)\le4L_0d_1$. The case $\eta\ge\pi/4$ is the same with $P_4$ in place of $P_2$. The third inequality in (\ref{eq:app-geo}) holds, since the distance between the points $(r,\eta)$ and $(r,\eta_{i,*})$ is $2r\sin(\zeta_{i,*}/2)\le r\zeta_{i,*}$. For the last one, we notice that
\[
\alpha_{i,*}\zeta_{i,*}=\frac2\pi\zeta_{i,*}\Bigl(\frac\pi2-\zeta_{i,*}\Bigr)\le\min\Bigl\{\zeta_{i,*},\frac\pi2-\zeta_{i,*}\Bigr\}=\hat\zeta .
\]
Finally, if $r_1,r_2,r_4<1$, the triangle inequality shows that $r_1+r_2\ge1$, $r_1+r_4\ge1$, and $r_2+r_4\ge\sqrt2$, so that $\Psi_1+\Psi_2+\Psi_4=3-(r_1+r_2+r_4)\le2-1/\sqrt2$. If $r_j\ge1$ for some $j$, then the sum of the two other functions is at most $2-1=1\le M$, since $r_k+r_l\ge1$ for $k\neq l$.
\end{proof}

\begin{lemma}\label{lem:app-pointwise}
For every $(i,*)$, the following hold in $\Omega_i$, where $z=z_{i,*}$ and $\zeta=\zeta_{i,*}$:
\begin{enumerate}[label=(\roman*)]
\item
$\theta_{i,*}$ and $\partial_\zeta\theta_{i,*}$ satisfy
\[
0<\theta_{i,*}\le2a_{i,*}e^{-z}\le2L_0d_i\mathcal E_1,
\qquad
0<-\partial_\zeta\theta_{i,*}\le\frac{2a_{i,*}\lambda_{i,*}}{\varepsilon}e^{-z}\le\frac{2L_0^2rd_i^2}{\varepsilon}\mathcal E_1;
\]
\item
$\partial_\zeta(\alpha_{i,*}\theta_{i,*})<0$ and $\int_0^{\pi/2}\theta_{i,*}\,d\zeta\le2\varepsilon\log2/r$;
\item
$|\partial_r\theta_{1,*}|\le C\min\{r^{-1},\varepsilon^{-1}\}e^{-z/2}$, and $|\partial_r\theta_{i,*}|\le Ce^{-z/2}$ for $i=2,4$.
\end{enumerate}
Moreover, $|\theta_{1,L}-\theta_{1,R}|\le C\min\{d_1,r/\varepsilon\}\mathcal E_1$ in $\Omega_1$. Consequently, in $\Omega_i$,
\[
0\le\theta_i\le2L_0d_i\mathcal E_1,
\qquad
|\partial_r\theta_i|\le Cm_i\mathcal E_{1/2},
\qquad
m_1=\min\{r^{-1},\varepsilon^{-1}\},
\quad
m_2=m_4=1,
\]
and
\begin{equation}\label{eq:app-deta}
|\partial_\eta\theta_1|\le C\Bigl(\min\Bigl\{d_1,\frac r\varepsilon\Bigr\}+\frac{rd_1^2}{\varepsilon}\Bigr)\mathcal E_1,
\qquad
|\partial_\eta\theta_i|\le C\Bigl(r+\frac{r^3}{\varepsilon}\Bigr)\mathcal E_1,
\quad i=2,4.
\end{equation}
\end{lemma}

\begin{proof}
Since $\lambda_{i,*}\ge\hat\lambda_i$ and $\zeta_{i,*}\ge\hat\zeta$, we have $e^{-z}\le\mathcal E_1$. Thanks to (\ref{eq:app-Q}), (\ref{eq:app-profile}), and (\ref{eq:app-a}), we obtain (i), since $\partial_\zeta\theta_{i,*}=2a_{i,*}\lambda_{i,*}\varepsilon^{-1}Q'(z)$. Using (i), we observe that $\partial_\zeta(\alpha_{i,*}\theta_{i,*})=-\frac2\pi\theta_{i,*}+\alpha_{i,*}\partial_\zeta\theta_{i,*}<0$, and
\[
\int_0^{\pi/2}\theta_{i,*}\,d\zeta
=\frac{2a_{i,*}\varepsilon}{\lambda_{i,*}}\int_0^{\lambda_{i,*}\pi/(2\varepsilon)}Q(z)\,dz
\le\frac{2\varepsilon}{r}\int_0^\infty Q(z)\,dz
=\frac{2\varepsilon\log2}{r}.
\]
For (iii), we write
\[
\partial_r\theta_{i,*}
=2a_{i,*}'Q(z)+2a_{i,*}Q'(z)\frac{\lambda_{i,*}'\zeta}{\varepsilon}.
\]
The first term is bounded by $2L_0e^{-z}$. In the second term, we use either $\zeta\le\pi/2$, or $\zeta/\varepsilon=z/\lambda_{i,*}$ together with $ze^{-z}\le\frac2ee^{-z/2}$, and find that it is bounded by
\[
\min\Bigl\{\frac{\pi a_{i,*}|\lambda_{i,*}'|}{\varepsilon}e^{-z},\,\frac{4|\lambda_{i,*}'|}{e\,r}e^{-z/2}\Bigr\}.
\]
Using Lemma \ref{lem:app-amplitude}, we then obtain (iii).

We write $a_L=\gamma_1(r)$, $a_R=\gamma_4(r)$, $z_L=z_{1,L}$, and $z_R=z_{1,R}$. Since $\gamma_1(0)=\gamma_4(0)=-u^0(P_1)$, we have $|a_L-a_R|\le2L_0r$, and $0\le z_L,z_R\le\pi L_0r/(2\varepsilon)$ by (\ref{eq:app-a}). Since $|Q'|\le1/4$, we see that
\[
|\theta_{1,L}-\theta_{1,R}|
\le2|a_L-a_R|+2a_R|Q(z_L)-Q(z_R)|
\le4L_0r+\frac{\pi L_0^2r}{4\varepsilon}
\le C\frac r\varepsilon .
\]
If $r\le\varepsilon$, then $\hat\lambda_1\hat\zeta/\varepsilon\le\sigma_0\pi/8$, so that $\mathcal E_1\ge e^{-\sigma_0\pi/8}$, and $r/\varepsilon\le2\min\{d_1,r/\varepsilon\}$, since $d_1\ge1/2$. If $r>\varepsilon$, then $\min\{d_1,r/\varepsilon\}=d_1$, and the bound follows from (i).

Finally, the bounds for $\theta_i$ follow from $\theta_i=\sum_*\alpha_{i,*}\theta_{i,*}$, $\alpha_{i,*}\ge0$, $\sum_*\alpha_{i,*}\le1$, and
\[
\partial_\eta\theta_1=\sum_*\alpha_{1,*}\partial_\eta\theta_{1,*}+\frac2\pi(\theta_{1,R}-\theta_{1,L}),
\qquad
\partial_\eta\theta_i=\alpha_{i,*}\partial_\eta\theta_{i,*}+\frac{d\alpha_{i,*}}{d\eta}\theta_{i,*},
\quad i=2,4,
\]
with $|d\alpha_{i,*}/d\eta|=2/\pi$.
\end{proof}

\begin{proof}[Proof of Lemma \ref{l:tht_est}]
Since $\hat\zeta\le\pi/4$ is the angular distance to the nearer side of $\Omega_i$, we deduce from (\ref{eq:app-E}) that
\begin{equation}\label{e:tht_est_pf}
\int_{\eta_{i,L}}^{\eta_{i,R}}\mathcal E_\nu\,d\eta_i
\le2\int_0^{\pi/4}\exp\Bigl(-\frac{\nu\sigma_0r_id_is}{2\varepsilon}\Bigr)ds
\le C\min\Bigl\{1,\frac{\varepsilon}{r_id_i}\Bigr\},
\qquad\nu=1,2 .
\end{equation}
Using $0\le\theta_i\le2L_0d_i\mathcal E_1$ in Lemma \ref{lem:app-pointwise} and (\ref{e:tht_est_pf}), we find that
\[
\|\theta_i\|_{L^2(\Omega_i)}^2\le C\int_0^1d_i^2\,r\,\frac{\varepsilon}{rd_i}\,dr\le C\varepsilon,
\]
which implies (\ref{e:Cor_est_1}). Thanks to (\ref{eq:app-deta}), we notice that
\[
\frac{|\partial_{\eta_1}\theta_1|}{r}\le C\Bigl(\min\Bigl\{\frac{d_1}{r},\frac1\varepsilon\Bigr\}+\frac{d_1^2}{\varepsilon}\Bigr)\mathcal E_1
\ \text{ in }\Omega_1,
\qquad
\frac{|\partial_{\eta_i}\theta_i|}{r}\le C\Bigl(1+\frac{r^2}{\varepsilon}\Bigr)\mathcal E_1
\ \text{ in }\Omega_i,\ i=2,4,
\]
where $r=r_i$. Hence, by (\ref{e:tht_est_pf}),
\[
\|r_1^{-1}\partial_{\eta_1}\theta_1\|_{L^2(\Omega_1)}^2
\le C\int_0^\varepsilon\frac{r}{\varepsilon^2}\,dr+C\int_\varepsilon^1\frac{\varepsilon}{r^2}\,dr+C\int_0^1\frac{d_1^3}{\varepsilon}\,dr
\le\frac{C}{\varepsilon},
\]
and $\|r_i^{-1}\partial_{\eta_i}\theta_i\|_{L^2(\Omega_i)}^2\le C\int_0^1(1+r^4\varepsilon^{-2})\,r\min\{1,\varepsilon r^{-2}\}\,dr\le C\varepsilon^{-1}$ for $i=2,4$. We then obtain (\ref{e:Cor_est_3}) and, since $r_i<1$, (\ref{e:Cor_est_2}). Moreover, $|\partial_{r_i}\theta_i|\le Cm_i\mathcal E_{1/2}$, where $m_1=\min\{r_1^{-1},\varepsilon^{-1}\}$ and $m_2=m_4=1$, and hence
\[
\|\partial_{r_1}\theta_1\|_{L^2(\Omega_1)}^2
\le C\int_0^\varepsilon\frac{r}{\varepsilon^2}\,dr+C\int_\varepsilon^{1/2}\frac{\varepsilon}{r^2}\,dr+C\int_{1/2}^1dr\le C,
\]
and $\|\partial_{r_i}\theta_i\|_{L^2(\Omega_i)}^2\le C$ for $i=2,4$, which is (\ref{e:Cor_est_4}). The elementary profiles satisfy the same bounds by Lemma \ref{lem:app-pointwise}(i) and (iii). Finally, since $\theta=\sum_iR_i\theta_i$ with $0\le R_i\le1$, $|\nabla R_i|\le\sqrt2$, and $R_i=0$ outside $T_i\subset\Omega_i$, and since $|\nabla\theta_i|\le|\partial_{r_i}\theta_i|+r_i^{-1}|\partial_{\eta_i}\theta_i|$, the bounds for $\theta$ follow from (\ref{e:Cor_est_1}), (\ref{e:Cor_est_3}), and (\ref{e:Cor_est_4}).
\end{proof}

\begin{lemma}\label{lem:app-P3}
The set $T_1$ does not meet $\{r_3<1/\sqrt2\}$. For $i=2,4$, the functions $\theta_{i,*}$, $\partial_r\theta_{i,*}$, and $r^{-1}\partial_\eta\theta_{i,*}$ are bounded by $Ce^{-c/\varepsilon}$ in $T_i\cap\{r_3<1/2\}$.
\end{lemma}

\begin{proof}
The first assertion holds, since the distance from $P_3$ to $L_1$ is $1/\sqrt2$. For $(x,y)\in T_2$ with $r_3<1/2$, we have $x,y>1/2$, and hence $r>1/2$ and $\zeta_{2,R}=\arctan\bigl(y/(1-x)\bigr)>\pi/4$. Using (\ref{eq:app-a}), we find $\lambda_{2,R}\ge\sigma_0/8$ and $z_{2,R}\ge\sigma_0\pi/(32\varepsilon)$. The bounds in the proof of Lemma \ref{lem:app-pointwise} show that the three functions are bounded by $C\varepsilon^{-1}e^{-z_{2,R}}$, which implies the assertion for $i=2$. The case $i=4$ is the same.
\end{proof}

\begin{lemma}\label{lem:app-1d}
For $\phi\in H^1_0(\Omega)$, $i\in\{1,2,4\}$, and a.e. $0<r<1$, we have $\phi(r,\cdot)\in H^1_0(\eta_{i,L},\eta_{i,R})$, and, writing $\|\cdot\|_r$ for the norm of $L^2(\eta_{i,L},\eta_{i,R})$, the following hold.
\begin{enumerate}[label=(\alph*)]
\item
$|\phi(r,\eta)|^2\le\zeta\,\|\partial_\eta\phi(r,\cdot)\|_r^2$ for $\zeta=\zeta_{i,L}$, $\zeta=\zeta_{i,R}$, and $\zeta=\hat\zeta$.
\item
For $\zeta=\zeta_{i,*}$, an integrable function $g\ge0$ in $(0,\pi/2)$, and $q>0$ in $[0,\pi/2)$, we have, with $G(s)=\int_s^{\pi/2}g\,d\zeta$,
\[
\int_0^{\pi/2}g\,\phi(r,\cdot)^2\,d\zeta
\le
\Bigl(\int_0^{\pi/2}\frac{G}{q}\,d\zeta\Bigr)
\Bigl(\int_0^{\pi/2}q\,|\partial_\zeta\phi(r,\cdot)|^2\,d\zeta\Bigr).
\]
\item
For every measurable function $g$ in $\Omega_i$,
\[
\Bigl|\int_{\Omega_i}g\,\phi\,dxdy\Bigr|
\le\mathcal G(g)\,\|r^{-1}\partial_\eta\phi\|_{L^2(\Omega_i)},
\qquad
\mathcal G(g)^2=\int_0^1r^3\Bigl(\int_{\eta_{i,L}}^{\eta_{i,R}}|g|\,\hat\zeta^{1/2}\,d\eta\Bigr)^2dr .
\]
\item
If $g=0$ in $\Omega_i\setminus T_i$ and $|g|\le A(r)\hat\zeta^{\,k}\mathcal E_\nu$ in $T_i$ for some $k\ge0$, $\nu>0$, and $A\ge0$, then
\[
\mathcal G(g)^2\le C_{k,\nu}\int_0^1r^3A(r)^2\min\Bigl\{\Bigl(\frac{\varepsilon}{rd_i}\Bigr)^{2k+3},(1-r)^{2k+3}\Bigr\}dr .
\]
\end{enumerate}
\end{lemma}

\begin{proof}
We extend $\phi$ by zero to a function in $H^1(\mathbb R^2)$. In the polar coordinates centered at $P_i$, for a.e. $0<r<1$, its restriction to the circle of radius $r$ is absolutely continuous with square integrable derivative, and it vanishes on the arc outside $[\eta_{i,L},\eta_{i,R}]$, which lies outside $\overline\Omega$. Hence $\phi(r,\cdot)\in H^1_0(\eta_{i,L},\eta_{i,R})$ for a.e. $r$. Integrating $\partial_\eta\phi$ from the corresponding side and using the Cauchy--Schwarz inequality, we obtain (a). For (b), we suppress $r$ and write $\phi(\zeta)=\int_0^{\pi/2}\mathbf 1_{\{s<\zeta\}}\partial_\zeta\phi(s)\,ds$, where $\zeta=0$ is the side $\eta=\eta_{i,*}$. Minkowski's integral inequality in $L^2\bigl((0,\pi/2);g\,d\zeta\bigr)$ and the Cauchy--Schwarz inequality give
\[
\Bigl(\int_0^{\pi/2}g\phi^2\,d\zeta\Bigr)^{1/2}
\le\int_0^{\pi/2}|\partial_\zeta\phi(s)|\,G(s)^{1/2}\,ds
\le\Bigl(\int_0^{\pi/2}q|\partial_\zeta\phi|^2\,ds\Bigr)^{1/2}\Bigl(\int_0^{\pi/2}\frac Gq\,ds\Bigr)^{1/2}.
\]
For (c), (a) with $\zeta=\hat\zeta$ and the Cauchy--Schwarz inequality in $r$ give
\[
\begin{aligned}
\int_{\Omega_i}|g\phi|\,dxdy
&\le\int_0^1\Bigl(r^{3/2}\int_{\eta_{i,L}}^{\eta_{i,R}}|g|\hat\zeta^{1/2}d\eta\Bigr)\Bigl(r^{-1/2}\|\partial_\eta\phi(r,\cdot)\|_r\Bigr)dr\\
&\le\mathcal G(g)\Bigl(\int_0^1\frac{\|\partial_\eta\phi(r,\cdot)\|_r^2}{r}\,dr\Bigr)^{1/2},
\end{aligned}
\]
and the last integral is equal to $\|r^{-1}\partial_\eta\phi\|^2_{L^2(\Omega_i)}$. For (d), by (\ref{eq:app-geo}), $T_i(r)$ is contained in $\{\hat\zeta\le s_0\}$, $s_0=\min\{\pi/4,3(1-r)\}$, which consists of two intervals of length $s_0$. Hence we see that
\[
\int_{\eta_{i,L}}^{\eta_{i,R}}|g|\hat\zeta^{1/2}d\eta
\le2A\int_0^{s_0}s^{k+1/2}e^{-\nu\hat\lambda_is/\varepsilon}ds
\le2A\min\Bigl\{\Gamma\Bigl(k+\frac32\Bigr)\Bigl(\frac{\varepsilon}{\nu\hat\lambda_i}\Bigr)^{k+3/2},\,s_0^{k+3/2}\Bigr\},
\]
which implies (d), since $\hat\lambda_i=\sigma_0rd_i/2$ and $s_0\le3(1-r)$.
\end{proof}

\subsection{A truncated approximation and coercivity}\label{app:coer}

The energy form of the error contains the term $\frac12\int_\Omega D(u^0+\theta)\,\phi^2\,dxdy$, where $D\theta$ is negative and of order $\varepsilon^{-1}$ in the boundary layers. We control this term by the angular diffusion, using the monotonicity of the profiles in Lemma \ref{lem:app-pointwise}(ii). The argument requires a layer strength $\lambda_{i,*}$ larger than a multiple of $\varepsilon$, and we therefore remove the correctors in $\{r_1\le2K\varepsilon\}$ and $\{r_i^2\le2K\varepsilon\}$, $i=2,4$, and restore the boundary condition by a lifting of $u^0$ in a boundary strip of width of order $\varepsilon$.

Introducing $\chi\in C^\infty(\mathbb R)$ such that $0\le\chi\le1$, $\chi(s)=0$ for $s\le1$, and $\chi(s)=1$ for $s\ge2$, we set, for $K\ge1$ and $0<c_\ell\le1$, $\ell_\varepsilon=c_\ell\varepsilon$,
\begin{equation}\label{eq:app-cutoff}
\delta_1=\chi\Bigl(\frac{r_1}{K\varepsilon}\Bigr),
\qquad
\delta_i=\chi\Bigl(\frac{r_i^2}{K\varepsilon}\Bigr),
\quad i=2,4,
\end{equation}
\begin{equation}\label{eq:app-omega}
\omega_1=1-\chi\Bigl(\frac{x}{\ell_\varepsilon}\Bigr)\chi\Bigl(\frac{y}{\ell_\varepsilon}\Bigr),
\qquad
\omega_2=1-\chi\Bigl(\frac{y}{\ell_\varepsilon}\Bigr),
\qquad
\omega_4=1-\chi\Bigl(\frac{x}{\ell_\varepsilon}\Bigr),
\end{equation}
and we define
\begin{equation}\label{theta_tr}
\theta_\varepsilon^{\mathrm{tr}}=\sum_{i=1,2,4}R_i\delta_i\theta_i,
\qquad
u^{0,\mathrm{tr}}_\varepsilon=\sum_{i=1,2,4}u^0(1-\delta_i)R_i\omega_i,
\qquad
U^{\mathrm{tr}}_\varepsilon=u^0-u^{0,\mathrm{tr}}_\varepsilon+\theta^{\mathrm{tr}}_\varepsilon .
\end{equation}
We assume $\varepsilon\le1/(32K)$, so that $1-\delta_i=0$ for $r_i\ge1/4$, $i=1,2,4$.

\begin{lemma}\label{lem:app-truncation}
The functions $U=u^0+\theta$ and $U^{\mathrm{tr}}_\varepsilon$ belong to $W^{1,\infty}(\Omega)$ and vanish on $\partial\Omega$, and $\varrho=U^{\mathrm{tr}}_\varepsilon-U$ satisfies
\begin{equation}\label{eq:app-varrho}
\|\varrho\|_{L^\infty(\Omega)}\le C,
\qquad
\|\varrho\|\le CK\varepsilon,
\qquad
\|\nabla\varrho\|\le CKc_\ell^{-1}.
\end{equation}
\end{lemma}

\begin{proof}
Thanks to Lemma \ref{lem:app-pointwise}, we notice that $|\nabla\theta_i|\le|\partial_r\theta_i|+r^{-1}|\partial_\eta\theta_i|\le C\varepsilon^{-1}$ in $\Omega_i$, and $\theta_i$ is continuous in $\overline{\Omega_i}$. Since $R_i$, $\delta_i$, $\omega_i$, and $u^0$ are Lipschitz continuous, $U$ and $U^{\mathrm{tr}}_\varepsilon$ belong to $W^{1,\infty}(\Omega)$. On the side $y=0$, we have $R_4=0$, $R_1+R_2=1$, $\omega_1=\omega_2=1$, and $\theta_1=\theta_2=-u^0$ by (\ref{eq:app-profile}), since $Q(0)=1/2$, $\alpha_{1,L}=\alpha_{2,R}=1$, and $\alpha_{1,R}=0$ there. Hence $U^{\mathrm{tr}}_\varepsilon=u^0(1-R_1-R_2)=0$ on $y=0$, and the side $x=0$ is treated in the same way. On the sides $x=1$ and $y=1$, we have $u^0=0$ and $R_i\theta_i=0$, $i=1,2,4$, since $R_1=0$ there, $\alpha_{2,R}=0$ on $x=1$, $R_2=0$ on $y=1$, and similarly for $R_4\theta_4$. Thus $U^{\mathrm{tr}}_\varepsilon=0$ on $\partial\Omega$, and the same argument with $\delta_i=1$ shows that $U=0$ on $\partial\Omega$; see also (\ref{e:BV_zero_scalar}).

We have $\varrho=-\sum_i(1-\delta_i)R_i(\theta_i+u^0\omega_i)$ and $|\theta_i|+|u^0|\le C$, which implies the first bound in (\ref{eq:app-varrho}). The support of $1-\delta_1$ is contained in $\{r_1\le2K\varepsilon\}$, where $|\nabla\theta_1|\le C\varepsilon^{-1}$, $|\nabla\delta_1|\le C(K\varepsilon)^{-1}$, and $|\nabla\omega_1|\le C\ell_\varepsilon^{-1}$. Hence the term with $i=1$ and its gradient are bounded by $C$ and $Cc_\ell^{-1}\varepsilon^{-1}$, respectively, and they vanish outside a set of area at most $CK^2\varepsilon^2$. The support of $1-\delta_2$ is contained in $\{r_2^2\le2K\varepsilon\}$, where $|\theta_2|+|u^0|\le Cr_2$, $|\nabla\theta_2|\le C(1+r_2^2\varepsilon^{-1})\le CK$ by Lemma \ref{lem:app-pointwise}, and $|\nabla\delta_2|\le Cr_2(K\varepsilon)^{-1}$. Thus
\[
\|(1-\delta_2)R_2(\theta_2+u^0\omega_2)\|^2\le C\int_0^{(2K\varepsilon)^{1/2}}r^3\,dr\le CK^2\varepsilon^2,
\]
and the gradient of this term is bounded by $CK$, except for $(1-\delta_2)R_2u^0\nabla\omega_2$, which is bounded by $Cr_2\ell_\varepsilon^{-1}\le CK^{1/2}c_\ell^{-1}\varepsilon^{-1/2}$ and vanishes outside a set of area at most $C(K\varepsilon)^{1/2}\ell_\varepsilon$. Combining these bounds with the same bounds for $i=4$, we obtain (\ref{eq:app-varrho}), since $K\varepsilon\le1$.
\end{proof}

\begin{proposition}\label{prop:app-coercivity}
Setting $\kappa_*=1-M_\Psi\log2>0$ with $M_\Psi$ in (\ref{eq:app-M}), there exist $K\ge1$, $0<c_\ell\le1$, and $0<\varepsilon_0\le1/(32K)$, depending only on $u^0$, $\sigma_0$, and $\chi$, such that, for $0<\varepsilon\le\varepsilon_0$ and $\phi\in H^1_0(\Omega)$,
\begin{equation}\label{eq:app-global-coercivity}
\varepsilon\|\nabla\phi\|^2+\frac12\int_\Omega DU^{\mathrm{tr}}_\varepsilon\,\phi^2\,dxdy
\ge\frac{\sigma_0}{2}\|r_3^{1/2}\phi\|^2+\frac{\kappa_*}{2}\varepsilon\|\nabla\phi\|^2 .
\end{equation}
\end{proposition}

\begin{proof}
For $K\ge1$, $0<c_\ell\le1$, $0<\varepsilon\le1/(32K)$, and $\phi\in H^1_0(\Omega)$, we consider the three parts of $DU^{\mathrm{tr}}_\varepsilon=Du^0-Du^{0,\mathrm{tr}}_\varepsilon+D\theta^{\mathrm{tr}}_\varepsilon$ separately. First, thanks to the stability condition (\ref{e:stability_condition}), we observe that
\begin{equation}\label{eq:app-coer-u0}
\frac12\int_\Omega Du^0\,\phi^2\,dxdy\ge\frac{\sigma_0}{2}\|r_3^{1/2}\phi\|^2 .
\end{equation}
Next, $u^{0,\mathrm{tr}}_\varepsilon$ vanishes outside $\{x<2\ell_\varepsilon\}\cup\{y<2\ell_\varepsilon\}$, and $|u^{0,\mathrm{tr}}_\varepsilon|\le3\|u^0\|_{L^\infty(\Omega)}$. Since $\phi=0$ on $y=0$, we have $\phi(x,y)^2\le y\int_0^y|\partial_y\phi(x,t)|^2dt$, so that $\|\phi\|_{L^2(\{y<2\ell_\varepsilon\})}\le\sqrt2\,\ell_\varepsilon\|\partial_y\phi\|$, and similarly near $x=0$. Integrating by parts, we have $\frac12\int_\Omega Du^{0,\mathrm{tr}}_\varepsilon\,\phi^2\,dxdy=-\int_\Omega u^{0,\mathrm{tr}}_\varepsilon\phi\,D\phi\,dxdy$, and hence
\begin{equation}\label{eq:app-coer-lift}
\begin{aligned}
\Bigl|\frac12\int_\Omega Du^{0,\mathrm{tr}}_\varepsilon\,\phi^2\,dxdy\Bigr|
&\le3\|u^0\|_{L^\infty(\Omega)}\int_{\{x<2\ell_\varepsilon\}\cup\{y<2\ell_\varepsilon\}}|\phi|\,|D\phi|\,dxdy\\
&\le C_2c_\ell\varepsilon\|\nabla\phi\|^2,
\qquad
C_2=9\|u^0\|_{L^\infty(\Omega)} .
\end{aligned}
\end{equation}

It remains to estimate the integral of $D\theta^{\mathrm{tr}}_\varepsilon\phi^2$. Since $D\rho_1=-2$ and $D\rho_2=D\rho_4=0$, we have
\[
D\theta^{\mathrm{tr}}_\varepsilon=\sum_{i=1,2,4}R_iD(\delta_i\theta_i)-2\,\mathbf 1_{T_1}\delta_1\theta_1
\qquad\text{a.e. in }\Omega .
\]
In the polar coordinates centered at $P_i$,
\[
D(\delta_i\theta_i)=(\cos\eta+\sin\eta)\,\partial_r(\delta_i\theta_i)+\delta_i\sum_*(\cos\eta-\sin\eta)\,r^{-1}\partial_\eta(\alpha_{i,*}\theta_{i,*}),
\]
and, in the variable $\zeta=\zeta_{i,*}$, $(\cos\eta-\sin\eta)\partial_\eta=b_i(\zeta)\partial_\zeta$, where
\[
b_1(\zeta)=\cos\zeta-\sin\zeta\le1,
\qquad
b_2(\zeta)=b_4(\zeta)=\cos\zeta+\sin\zeta\le1+\zeta .
\]
Hence
\begin{equation}\label{eq:app-coer-split}
\frac12\int_\Omega D\theta^{\mathrm{tr}}_\varepsilon\,\phi^2\,dxdy
=\sum_{(i,*)}A_{i,*}+\sum_{i=1,2,4}B_i-\int_{T_1}\delta_1\theta_1\phi^2\,dxdy,
\end{equation}
where
\[
\begin{aligned}
A_{i,*}&=\frac12\int_0^1\delta_i\int_0^{\pi/2}R_i\,b_i\,\partial_\zeta(\alpha_{i,*}\theta_{i,*})\,\phi^2\,d\zeta\,dr,\\
B_i&=\frac12\int_{\Omega_i}R_i(\cos\eta+\sin\eta)\,\partial_r(\delta_i\theta_i)\,\phi^2\,dxdy .
\end{aligned}
\]

{\it Angular terms.} We recall from Lemma \ref{lem:app-pointwise}(ii) that $\partial_\zeta(\alpha_{i,*}\theta_{i,*})<0$. Since $0\le R_i\le\Psi_i$ by (\ref{eq:app-R}), we have
\[
\begin{aligned}
R_1b_1\partial_\zeta(\alpha_{1,*}\theta_{1,*})&\ge\Psi_1\partial_\zeta(\alpha_{1,*}\theta_{1,*}),\\
R_ib_i\partial_\zeta(\alpha_{i,*}\theta_{i,*})&\ge(1+\zeta)\Psi_i\partial_\zeta(\alpha_{i,*}\theta_{i,*}),
\qquad i=2,4.
\end{aligned}
\]
Applying Lemma \ref{lem:app-1d}(b) with $g=-\partial_\zeta(\alpha_{i,*}\theta_{i,*})$, $G=\alpha_{i,*}\theta_{i,*}$, and $q=\alpha_{i,*}$, and using Lemma \ref{lem:app-pointwise}(ii), we have
\[
\int_0^{\pi/2}\bigl(-\partial_\zeta(\alpha_{i,*}\theta_{i,*})\bigr)\phi^2\,d\zeta
\le\frac{2\varepsilon\log2}{r}\int_0^{\pi/2}\alpha_{i,*}|\partial_\zeta\phi|^2\,d\zeta .
\]
Therefore,
\begin{equation}\label{eq:app-coer-A}
A_{i,*}\ge-\log2\,\varepsilon\int_{\Omega_i}\delta_i\Psi_i\alpha_{i,*}\frac{|\partial_\eta\phi|^2}{r^2}\,dxdy-E_{i,*},
\end{equation}
where $E_{1,*}=0$ and, for $i=2,4$,
\[
E_{i,*}=-\frac12\int_0^1\delta_i\Psi_i\int_0^{\pi/2}\zeta\,\partial_\zeta(\alpha_{i,*}\theta_{i,*})\,\phi^2\,d\zeta\,dr\ge0 .
\]
Since $\sum_*\alpha_{1,*}=1$, $0\le\alpha_{i,*},\delta_i\le1$, and $r_i^{-2}|\partial_{\eta_i}\phi|^2\le|\nabla\phi|^2$, we deduce from (\ref{eq:app-M}) that
\begin{equation}\label{eq:app-coer-main}
\begin{aligned}
\log2\,\varepsilon\sum_{(i,*)}\int_{\Omega_i}\delta_i\Psi_i\alpha_{i,*}\frac{|\partial_\eta\phi|^2}{r^2}\,dxdy
&\le\log2\,\varepsilon\int_\Omega(\Psi_1+\Psi_2+\Psi_4)|\nabla\phi|^2\,dxdy\\
&\le M_\Psi\log2\,\varepsilon\|\nabla\phi\|^2 .
\end{aligned}
\end{equation}

{\it Remainders.} We show that
\begin{equation}\label{eq:app-coer-rem}
\sum_{i=2,4}E_{i,*}+\sum_{i=1,2,4}|B_i|+\int_{T_1}\delta_1\theta_1\phi^2\,dxdy
\le C_1\bigl(K^{-1}+\varepsilon^{1/2}\bigr)\varepsilon\|\nabla\phi\|^2 .
\end{equation}
Since $\int_0^1\varepsilon r^{-1}\|\partial_\eta\phi(r,\cdot)\|_r^2\,dr=\varepsilon\|r^{-1}\partial_\eta\phi\|^2_{L^2(\Omega_i)}\le\varepsilon\|\nabla\phi\|^2$, it suffices to bound each term in (\ref{eq:app-coer-rem}) by $\int_0^1h(r)\,\varepsilon r^{-1}\|\partial_\eta\phi(r,\cdot)\|_r^2\,dr$ with $0\le h\le C(K^{-1}+\varepsilon^{1/2})$. We use Lemma \ref{lem:app-1d}(a).

For $i=2,4$, let $a=a_{i,*}$, $\lambda=\lambda_{i,*}$, and $\zeta=\zeta_{i,*}$. Using Lemma \ref{lem:app-pointwise}(i), we notice that $|\partial_\zeta(\alpha_{i,*}\theta_{i,*})|\le\frac2\pi\theta_{i,*}+|\partial_\zeta\theta_{i,*}|\le2a(1+\lambda/\varepsilon)e^{-\lambda\zeta/\varepsilon}$, and $\phi^2\le\zeta\|\partial_\eta\phi(r,\cdot)\|_r^2$. Hence
\[
\int_0^{\pi/2}\zeta\bigl|\partial_\zeta(\alpha_{i,*}\theta_{i,*})\bigr|\phi^2\,d\zeta
\le4a\Bigl(1+\frac\lambda\varepsilon\Bigr)\frac{\varepsilon^3}{\lambda^3}\|\partial_\eta\phi(r,\cdot)\|_r^2
=\frac{4\varepsilon}{r}\Bigl(\frac{\varepsilon^2}{\lambda^2}+\frac{\varepsilon}{\lambda}\Bigr)\|\partial_\eta\phi(r,\cdot)\|_r^2 .
\]
On the support of $\delta_i$, we have $r^2\ge K\varepsilon$, and hence $\lambda\ge\sigma_0r^2/2\ge\sigma_0K\varepsilon/2$ by (\ref{eq:app-a}). Thus $E_{i,*}$ satisfies the required bound with $h=2\delta_i\Psi_i(\varepsilon^2\lambda^{-2}+\varepsilon\lambda^{-1})\le CK^{-1}$.

For $B_1$ and the last term in (\ref{eq:app-coer-rem}), we use $R_1\le\Psi_1=d_1$, $\partial_r(\delta_1\theta_1)=\sum_*\alpha_{1,*}(\delta_1'\theta_{1,*}+\delta_1\partial_r\theta_{1,*})$, and Lemma \ref{lem:app-pointwise}:
\[
R_1|\partial_r(\delta_1\theta_1)|+\delta_1\theta_1
\le Cd_1\bigl(|\delta_1'|d_1+\delta_1m_1+1\bigr)\mathcal E_{1/2}
\qquad\text{in }T_1 .
\]
By $\phi^2\le\hat\zeta\|\partial_\eta\phi(r,\cdot)\|_r^2$ and $\hat\zeta\le3d_1$ in $T_1$,
\[
\int_{T_1(r)}\mathcal E_{1/2}\,\phi^2\,d\eta
\le2\|\partial_\eta\phi(r,\cdot)\|_r^2\int_0^{3d_1}s\,e^{-\sigma_0rd_1s/(4\varepsilon)}ds
\le C\min\Bigl\{\frac{\varepsilon^2}{r^2d_1^2},d_1^2\Bigr\}\|\partial_\eta\phi(r,\cdot)\|_r^2 .
\]
Since the area element is $r\,d\eta\,dr$, $|B_1|$ and the last term in (\ref{eq:app-coer-rem}) are bounded as required with
\[
h(r)=C\frac{r^2d_1}{\varepsilon}\bigl(|\delta_1'|d_1+\delta_1m_1+1\bigr)\min\Bigl\{\frac{\varepsilon^2}{r^2d_1^2},d_1^2\Bigr\}.
\]
If $r\le1/2$, then $d_1\ge1/2$. Since $\delta_1=0$ for $r\le K\varepsilon$, and since $\delta_1'$ vanishes outside $[K\varepsilon,2K\varepsilon]$ and satisfies $|\delta_1'|\le C(K\varepsilon)^{-1}$, we find $h\le C\varepsilon(|\delta_1'|+\delta_1r^{-1}+1)\le C(K^{-1}+\varepsilon)$. If $r>1/2$, then $\delta_1=1$, $\delta_1'=0$, and $m_1\le2$, so that
\[
h\le\frac{Cd_1}{\varepsilon}\min\Bigl\{\frac{\varepsilon^2}{d_1^2},d_1^2\Bigr\}=C\min\Bigl\{\frac{\varepsilon}{d_1},\frac{d_1^3}{\varepsilon}\Bigr\}\le C\varepsilon^{1/2}.
\]

For $B_i$, $i=2,4$, we use $R_i\le1$, the variable $\zeta=\zeta_{i,*}$, and $\phi^2\le\zeta\|\partial_\eta\phi(r,\cdot)\|_r^2$. Using Lemma \ref{lem:app-pointwise} and (\ref{eq:app-a}), we have
\[
|\partial_r(\delta_i\theta_i)|\le C\bigl(|\delta_i'|r+\delta_i\bigr)e^{-\sigma_0r^2\zeta/(4\varepsilon)},
\qquad
\int_0^{\pi/2}\zeta e^{-\sigma_0r^2\zeta/(4\varepsilon)}d\zeta\le\frac{C\varepsilon^2}{r^4},
\]
and hence $|B_i|$ is bounded as required with
\[
h(r)=C\varepsilon\,\frac{|\delta_i'|r+\delta_i}{r^2}\le CK^{-1},
\]
since $\delta_i=0$ for $r^2\le K\varepsilon$ and $|\delta_i'|\le Cr(K\varepsilon)^{-1}$. This proves (\ref{eq:app-coer-rem}).

{\it Conclusion.} Combining (\ref{eq:app-coer-u0})--(\ref{eq:app-coer-rem}), we find that
\[
\varepsilon\|\nabla\phi\|^2+\frac12\int_\Omega DU^{\mathrm{tr}}_\varepsilon\,\phi^2\,dxdy
\ge\frac{\sigma_0}{2}\|r_3^{1/2}\phi\|^2
+\bigl(\kappa_*-C_1K^{-1}-C_1\varepsilon^{1/2}-C_2c_\ell\bigr)\varepsilon\|\nabla\phi\|^2 .
\]
We choose
\[
c_\ell=\min\Bigl\{1,\frac{\kappa_*}{8C_2}\Bigr\},
\qquad
K=\max\Bigl\{1,\frac{8C_1}{\kappa_*}\Bigr\},
\qquad
\varepsilon_0=\min\Bigl\{\frac1{32K},\frac{\kappa_*^2}{64C_1^2}\Bigr\},
\]
which implies (\ref{eq:app-global-coercivity}).
\end{proof}

\subsection{The residual of $u^0+\theta$}\label{app:residual}

For $V\in W^{1,\infty}(\Omega)$ and $\phi\in H^1_0(\Omega)$, we define
\begin{equation}\label{e:R}
\langle\mathcal R(V),\phi\rangle
=\varepsilon\int_\Omega\nabla V\cdot\nabla\phi\,dxdy+\int_\Omega\bigl(VDV-f\bigr)\phi\,dxdy .
\end{equation}

{\bf Products of correctors of different vertices.}
Let $S=R_1+R_2+R_4$. Since $R_2R_4=0$, $D\rho_1=-2$, $D\rho_2=D\rho_4=0$, and $\theta_1D\theta_j+\theta_jD\theta_1=\theta_1D\theta_1+\theta_jD\theta_j-(\theta_1-\theta_j)D(\theta_1-\theta_j)$, a direct computation shows that, a.e. in $\Omega$,
\begin{equation}\label{e:cross_identity}
D\theta=\sum_{i=1,2,4}R_iD\theta_i-2\,\mathbf 1_{T_1}\theta_1,
\qquad
\theta D\theta=\sum_{i=1,2,4}R_i\theta_iD\theta_i+X-2\,\mathbf 1_{T_1}\theta\,\theta_1,
\end{equation}
where
\begin{equation}\label{e:cross_X}
X=(S-1)\sum_{i=1,2,4}R_i\theta_iD\theta_i-\sum_{j=2,4}R_1R_j(\theta_1-\theta_j)D(\theta_1-\theta_j).
\end{equation}
The terms in $X$ are not small separately, since, for instance, $\theta_1$ and $\theta_2$ both carry the layer along $y=0$ in $T_1\cap T_2$, and $R_1+R_2=1$ on $y=0$.

\begin{lemma}\label{lem:app-cross}
We have $\|X\|\le C\varepsilon^{1/2}$, and $|X|\le Ce^{-c/\varepsilon}$ in $\{r_3<1/2\}$.
\end{lemma}

\begin{proof}
Up to a null set, $\Omega$ is the union of $T_1\cap T_2$, $T_2\setminus T_1$, $T_1\cap T_4$, and $T_4\setminus T_1$. We consider the first two sets. The other two are treated in the same way with $x$ and $y$ interchanged.

In $T_1\cap T_2=\{0<y<\min\{x,1-x\}\}$, we have $S-1=-2y$, and $0<\eta_1,\zeta_2<\pi/4$, where $\zeta_2=\zeta_{2,R}$. Since $\sin s\ge\frac{2\sqrt2}{\pi}s$ for $0\le s\le\pi/4$ and $x^2+\min\{x,1-x\}^2\le(1+x)^2/4$ for $0\le x\le1$, we see that
\begin{equation}\label{eq:app-cross-geo}
y\le r_1\eta_1\le2y,
\qquad
y\le r_2\zeta_2\le2y,
\qquad
\frac{1-x}{2}\le1-r_1\le1-x\le r_2\le\sqrt2(1-x),
\end{equation}
and $R_1\le1-x$ and $R_2\le r_1$. Setting $E=\exp\bigl(-\sigma_0(1-x)y/(8\varepsilon)\bigr)$, we find from (\ref{eq:app-a}) and (\ref{eq:app-cross-geo}) that $z_{1,L}\ge\sigma_0(1-x)y/(4\varepsilon)$, $z_{1,R}\ge\sigma_0\pi(1-x)y/(16\varepsilon)$, and $z_{2,R}\ge\sigma_0(1-x)y/(2\varepsilon)$, so that $e^{-z_{i,*}}\le E$. Moreover, $a_{i,*}\le C(1-x)$, $|\lambda_{2,R}'|\le C(1-x)$, and $\mathcal E_1\le E$ in $T_1\cap T_2$. Hence, using the bounds in the proof of Lemma \ref{lem:app-pointwise}, we find
\[
\begin{gathered}
\theta_{i,*}\le C(1-x)E,
\qquad
|\partial_r\theta_{i,*}|+r^{-1}|\partial_\eta\theta_{i,*}|\le C\Bigl(1+\frac{1-x}{\varepsilon}\Bigr)E,\\
\frac{|\theta_{1,L}-\theta_{1,R}|}{r_1}+\frac{\theta_{2,R}}{r_2}\le C\Bigl(1+\frac{1-x}{\varepsilon}\Bigr)E,
\end{gathered}
\]
where we used, for the third bound, $\min\{d_1,r_1/\varepsilon\}/r_1\le2$ if $r_1\ge1/2$ and $\le\varepsilon^{-1}\le2(1-x)\varepsilon^{-1}$ if $r_1<1/2$. Therefore,
\begin{equation}\label{e:cross_pointwise}
|\theta_1|+|\theta_2|\le C(1-x)E,
\qquad
|\nabla\theta_1|+|\nabla\theta_2|\le C\Bigl(1+\frac{1-x}{\varepsilon}\Bigr)E
\qquad\text{in }T_1\cap T_2 .
\end{equation}

To estimate $\theta_1-\theta_2$, we write
\[
\theta_1-\theta_2=(\theta_{1,L}-\theta_{2,R})-\frac2\pi\bigl(\eta_1\theta_{1,L}-\zeta_2\theta_{2,R}\bigr)+\frac2\pi\eta_1\theta_{1,R},
\]
and we compare $\theta_{1,L}$ and $\theta_{2,R}$ with $\Phi_0=\Phi(\gamma_1(x),y)$, where $\Phi(a,Y)=2aQ(aY/\varepsilon)$, so that $\theta_{1,L}=\Phi(\gamma_1(r_1),r_1\eta_1)$ and $\theta_{2,R}=\Phi(\gamma_1(1-r_2),r_2\zeta_2)$. With $z=aY/\varepsilon$, we have $|\partial_a\Phi|=2|Q(z)+zQ'(z)|\le2(1+z)e^{-z}$ and $|\partial_Y\Phi|\le2a^2\varepsilon^{-1}e^{-z}$. On the segment joining $(\gamma_1(x),y)$ and $(\gamma_1(r_1),r_1\eta_1)$, we have $\sigma_0(1-x)/4\le a\le L_0(1-x)$ and $Y\ge y$, so that $z\ge\sigma_0(1-x)y/(4\varepsilon)$, and hence $(1+z)e^{-z}\le CE$ and $(1-x)y\varepsilon^{-1}e^{-z}\le CE$. Since
\[
0\le r_1-x=\frac{y^2}{r_1+x}\le y\eta_1,
\qquad
0\le r_1\eta_1-y=r_1(\eta_1-\sin\eta_1)\le y\eta_1^2,
\]
we deduce from the mean value theorem that
\[
|\theta_{1,L}-\Phi_0|\le C\bigl(y\eta_1+(1-x)\eta_1^2\bigr)E .
\]
In the same way, using $0\le r_2-(1-x)\le y\zeta_2$ and $0\le r_2\zeta_2-y\le y\zeta_2^2$, we find $|\theta_{2,R}-\Phi_0|\le C(y\zeta_2+(1-x)\zeta_2^2)E$. Since $y<1-x$ and $\eta_1,\zeta_2<1$, we obtain $|\theta_1-\theta_2|\le C(1-x)(\eta_1+\zeta_2)E$, and, since $R_1R_2\eta_1\le r_1\eta_1\le2y$ and $R_1R_2\zeta_2\le(1-x)\zeta_2\le r_2\zeta_2\le2y$,
\[
R_1R_2|\theta_1-\theta_2|\le Cy(1-x)E
\qquad\text{in }T_1\cap T_2 .
\]
Combining this with (\ref{e:cross_pointwise}) and $|S-1|=2y$, we obtain
\[
|X|\le Cy(1-x)\Bigl(1+\frac{1-x}{\varepsilon}\Bigr)E^2\le C(1-x)E
\qquad\text{in }T_1\cap T_2,
\]
and hence $\|X\|^2_{L^2(T_1\cap T_2)}\le C\int_0^1(1-x)^2\int_0^\infty E^2\,dy\,dx\le C\varepsilon$.

In $T_2\setminus T_1$, we have $R_1=0$, $|S-1|=1-x+y\le2y\le2r_2$, and $\zeta_2\ge\pi/4$, so that $z_{2,R}\ge\sigma_0\pi r_2^2/(8\varepsilon)$ by (\ref{eq:app-a}). Using the bounds in the proof of Lemma \ref{lem:app-pointwise}, we notice that $\theta_2\le Cr_2e^{-z_{2,R}}$ and $|\nabla\theta_2|\le C(1+r_2^2\varepsilon^{-1})e^{-z_{2,R}}$. Hence $|X|=|S-1|R_2\theta_2|D\theta_2|\le Cr_2^2e^{-z_{2,R}}$, and
\[
\|X\|^2_{L^2(T_2\setminus T_1)}\le C\int_0^1r^5e^{-\sigma_0\pi r^2/(4\varepsilon)}\,dr\le C\varepsilon^3 .
\]
Finally, $X=(S-1)(R_2\theta_2D\theta_2+R_4\theta_4D\theta_4)$ in $\{r_3<1/2\}$ by Lemma \ref{lem:app-P3}, and hence $|X|\le Ce^{-c/\varepsilon}$ there by the same lemma.
\end{proof}

\begin{proposition}\label{prop:app-residual}
For $U=u^0+\theta$ and $\phi\in H^1_0(\Omega)$, we have
\begin{equation}\label{eq:app-residual}
|\langle\mathcal R(U),\phi\rangle|\le C\varepsilon^{1/2}\|r_3^{1/2}\phi\|+C\varepsilon\|\nabla\phi\| .
\end{equation}
\end{proposition}

\begin{proof}
{\it The residual identity.} Since $u^0Du^0=f$, we deduce from (\ref{e:cross_identity}) that
\[
UDU-f=\theta Du^0+\sum_{i=1,2,4}R_i(u^0+\theta_i)D\theta_i-2\,\mathbf 1_{T_1}(u^0+\theta)\theta_1+X .
\]
Moreover, $\nabla(R_i\theta_i)=R_i\nabla\theta_i+\theta_i\nabla R_i$ a.e., and, in the polar coordinates centered at $P_i$, $\nabla\theta_i\cdot\nabla\phi=\partial_r\theta_i\,\partial_r\phi+r^{-2}\partial_\eta\theta_i\,\partial_\eta\phi$. For a.e. $r$, $\phi(r,\cdot)\in H^1_0(\eta_{i,L},\eta_{i,R})$ and $R_i\partial_\eta\theta_i(r,\cdot)$ is Lipschitz continuous, and, integrating by parts in $\eta$, we write
\[
\varepsilon\int_{\Omega_i}R_i\frac{\partial_\eta\theta_i\,\partial_\eta\phi}{r^2}\,dxdy
=-\varepsilon\int_{\Omega_i}R_i\frac{\partial_\eta^2\theta_i}{r^2}\,\phi\,dxdy
-\varepsilon\int_{\Omega_i}\frac{\partial_\eta R_i\,\partial_\eta\theta_i}{r^2}\,\phi\,dxdy .
\]
We write $\theta_i=\sum_*\alpha_{i,*}\theta_{i,*}$, with $\alpha_{i,*}'=d\alpha_{i,*}/d\eta=\pm2/\pi$, so that $\partial_\eta^2\theta_i=\sum_*(\alpha_{i,*}\partial_\eta^2\theta_{i,*}+2\alpha_{i,*}'\partial_\eta\theta_{i,*})$, and we use (\ref{eq:app-profile-eq}) for $-\varepsilon r^{-2}\partial_\eta^2\theta_{i,*}$. We then find
\[
\begin{aligned}
&-\varepsilon R_i\frac{\partial_\eta^2\theta_i}{r^2}
+R_i(u^0+\theta_i)\frac{\cos\eta-\sin\eta}{r}\partial_\eta\theta_i
=\sum_*R_i\alpha_{i,*}\frac{\partial_\eta\theta_{i,*}}{r}\,J_{i,*}\\
&\qquad+\sum_*R_i\alpha_{i,*}'\Bigl[-\frac{2\varepsilon}{r^2}\partial_\eta\theta_{i,*}+(u^0+\theta_i)\frac{\cos\eta-\sin\eta}{r}\theta_{i,*}\Bigr],
\end{aligned}
\]
where
\[
J_{i,*}=c_{i,*}\bigl(u^0-u^0|_{\eta=\eta_{i,*}}\bigr)+c_{i,*}(\theta_i-\theta_{i,*})+(u^0+\theta_i)(\cos\eta-\sin\eta-c_{i,*}).
\]
Collecting the terms, we obtain
\begin{equation}\label{e:R_2}
\langle\mathcal R(U),\phi\rangle=\sum_{k=1}^{11}I_k,
\end{equation}
where, with the integrals over $\Omega_i$ taken with respect to $dxdy$ and the sums over $i=1,2,4$ and over the pairs $(i,*)$,
\[
\begin{aligned}
I_1&=\varepsilon\int_\Omega\nabla u^0\cdot\nabla\phi\,dxdy,
\qquad
I_2=\varepsilon\sum_i\int_{\Omega_i}R_i\,\partial_r\theta_i\,\partial_r\phi,\\
I_3&=\sum_i\int_{\Omega_i}R_i(u^0+\theta_i)(\cos\eta+\sin\eta)\,\partial_r\theta_i\,\phi,
\qquad
I_5=\int_\Omega\theta\,Du^0\,\phi\,dxdy,\\
I_4&=\sum_{(i,*)}\int_{\Omega_i}R_i\alpha_{i,*}c_{i,*}\bigl(u^0-u^0|_{\eta=\eta_{i,*}}\bigr)\frac{\partial_\eta\theta_{i,*}}{r}\phi,\\
I_6&=\sum_{(i,*)}\int_{\Omega_i}R_i\alpha_{i,*}(u^0+\theta_i)(\cos\eta-\sin\eta-c_{i,*})\frac{\partial_\eta\theta_{i,*}}{r}\phi,\\
I_7&=\sum_{(i,*)}\int_{\Omega_i}R_i\alpha_{i,*}c_{i,*}(\theta_i-\theta_{i,*})\frac{\partial_\eta\theta_{i,*}}{r}\phi,\\
I_8&=\sum_{(i,*)}\int_{\Omega_i}R_i\alpha_{i,*}'\Bigl(-\frac{2\varepsilon}{r^2}\partial_\eta\theta_{i,*}+(u^0+\theta_i)\frac{\cos\eta-\sin\eta}{r}\theta_{i,*}\Bigr)\phi,\\
I_9&=\sum_i\Bigl(-\varepsilon\int_{\Omega_i}\frac{\partial_\eta R_i\,\partial_\eta\theta_i}{r^2}\phi+\varepsilon\int_{T_i}\theta_i\nabla R_i\cdot\nabla\phi\,dxdy\Bigr),\\
I_{10}&=-2\int_{T_1}(u^0+\theta)\theta_1\phi\,dxdy,
\qquad
I_{11}=\int_\Omega X\phi\,dxdy .
\end{aligned}
\]
The terms $I_4$, $I_7$, and $I_6$ come from the variation of $u^0$, of $\theta_i$, and of the angular coefficient of $D$ away from the side $\eta=\eta_{i,*}$, respectively, $I_8$ comes from the derivatives of the angular weights, and $I_9$ from the derivatives of the partition functions $R_i$. All these integrals converge absolutely by the bounds in (a)--(c) below; in particular, the proof of Lemma \ref{lem:app-1d}(c) bounds $\int_{\Omega_i}|g\phi|\,dxdy$.

{\it Estimates.} (a) By the Cauchy--Schwarz inequality, Lemma \ref{l:tht_est}, and $|\nabla R_i|\le\sqrt2$, we have
\[
|I_1|+|I_2|+\varepsilon\Bigl|\sum_i\int_{T_i}\theta_i\nabla R_i\cdot\nabla\phi\,dxdy\Bigr|\le C\varepsilon\|\nabla\phi\| .
\]

(b) The terms $I_4$, $I_5$, $I_{10}$, and $I_{11}$ are of the form $\int_\Omega G\phi\,dxdy$, where $|G|\le Ce^{-c/\varepsilon}$ in $\{r_3<1/2\}$ by Lemmas \ref{lem:app-P3} and \ref{lem:app-cross}. Since $\int_{\{r_3<1/2\}}r_3^{-1}dxdy=\pi/4$, we have
\begin{equation}\label{e:weight_trick}
\Bigl|\int_\Omega G\phi\,dxdy\Bigr|
\le\|r_3^{-1/2}G\|\,\|r_3^{1/2}\phi\|
\le C\bigl(\|G\|+e^{-c/\varepsilon}\bigr)\|r_3^{1/2}\phi\| .
\end{equation}
For $I_5$ and $I_{10}$, $\|G\|\le C(\|\theta\|+\|\theta_1\|_{L^2(\Omega_1)})\le C\varepsilon^{1/2}$ by Lemma \ref{l:tht_est}, since $|u^0+\theta|\le C$, and, for $I_{11}$, $\|G\|=\|X\|\le C\varepsilon^{1/2}$ by Lemma \ref{lem:app-cross}. For $I_4$, using (\ref{eq:app-geo}) and Lemma \ref{lem:app-pointwise}(i), we see that
\[
\Bigl|R_i\alpha_{i,*}\bigl(u^0-u^0|_{\eta=\eta_{i,*}}\bigr)\frac{\partial_\eta\theta_{i,*}}{r}\Bigr|
\le2L_0a_{i,*}\,z_{i,*}e^{-z_{i,*}}
\le Cd_i\mathcal E_{1/2},
\]
and, since $\int_{\eta_{i,L}}^{\eta_{i,R}}\mathcal E_1\,d\eta\le2\int_0^\infty e^{-\hat\lambda_is/\varepsilon}ds=4\varepsilon/(\sigma_0rd_i)$,
\[
\|G\|^2\le C\sum_i\int_0^1d_i^2\,r\,\frac{\varepsilon}{rd_i}\,dr\le C\varepsilon .
\]
Thus $|I_4|+|I_5|+|I_{10}|+|I_{11}|\le C\varepsilon^{1/2}\|r_3^{1/2}\phi\|$.

(c) The remaining terms $I_3$, $I_6$, $I_7$, $I_8$, and the first part of $I_9$ are sums of integrals $\int_{\Omega_i}g\phi\,dxdy$, where $g=0$ outside $T_i$, and, thanks to Lemma \ref{lem:app-1d}(c), $|\int_{\Omega_i}g\phi\,dxdy|\le\mathcal G(g)\|\nabla\phi\|$. We bound $\mathcal G(g)$ by Lemma \ref{lem:app-1d}(d). In $T_i$, we have $R_1\le\Psi_1=d_1$, $R_i\le1$, and $|u^0+\theta_i|\le6L_0d_i$ by (\ref{eq:app-geo}) and Lemma \ref{lem:app-pointwise}. Moreover, $|\cos\eta-\sin\eta-c_{i,*}|\le\sqrt2\,\zeta_{i,*}$ and $\alpha_{i,*}\zeta_{i,*}\le\hat\zeta$ by (\ref{eq:app-geo}). For $I_7$, we have $\theta_1-\theta_{1,L}=\frac2\pi\zeta_{1,L}(\theta_{1,R}-\theta_{1,L})$, $\theta_1-\theta_{1,R}=\frac2\pi\zeta_{1,R}(\theta_{1,L}-\theta_{1,R})$, and $\theta_i-\theta_{i,*}=-\frac2\pi\zeta_{i,*}\theta_{i,*}$ for $i=2,4$, so that $\alpha_{i,*}|\theta_i-\theta_{i,*}|\le Cd_i\hat\zeta\mathcal E_1$. Using Lemma \ref{lem:app-pointwise}, we notice that the integrands $g_k$ of $I_k$, $k=3,6,7,8$, and $g_9$ of the first part of $I_9$ satisfy the assumption of Lemma \ref{lem:app-1d}(d) with the following $k$, $\nu$, and $A$, where the first value of $A$ is for $i=1$ and the second one for $i=2,4$:
\[
\begin{array}{llll}
g_3: & k=0,\ \nu=\frac12, & A=Cd_1^2m_1, & A=Cr,\\[1mm]
g_6,\,g_7: & k=1,\ \nu=1, & A=Cd_1^4\varepsilon^{-1}, & A=Cr^3\varepsilon^{-1},\\[1mm]
g_8: & k=0,\ \nu=1, & A=Cd_1^3r^{-1}, & A=Cr,\\[1mm]
g_9: & k=0,\ \nu=1, & A=C\bigl(\min\{\varepsilon d_1r^{-1},1\}+d_1^2\bigr), & A=C(\varepsilon+r^2),
\end{array}
\]
where, for $g_9$, we used $|\partial_\eta R_i|\le r$ and (\ref{eq:app-deta}). For $i=1$, if $r\le1/2$, then $d_1\in[1/2,1]$ and $\min\{(\varepsilon/(rd_1))^s,(1-r)^s\}\le C\min\{(\varepsilon/r)^s,1\}$, and, if $r>1/2$, then $\min\{(\varepsilon/(rd_1))^s,(1-r)^s\}\le C\min\{(\varepsilon/d_1)^s,d_1^s\}$ and $\min\{\varepsilon d_1r^{-1},1\}\le2\varepsilon d_1$. Thus, for $i=1$,
\[
\begin{aligned}
\mathcal G(g_3)^2&\le C\int_0^\varepsilon\frac{r^3}{\varepsilon^2}\,dr+C\int_\varepsilon^{1/2}\frac{\varepsilon^3}{r^2}\,dr+C\int_{1/2}^1d_1^4\min\Bigl\{\frac{\varepsilon^3}{d_1^3},d_1^3\Bigr\}dr,\\
\mathcal G(g_6)^2+\mathcal G(g_7)^2&\le\frac{C}{\varepsilon^2}\int_0^{1/2}r^3\min\Bigl\{\frac{\varepsilon^5}{r^5},1\Bigr\}dr+\frac{C}{\varepsilon^2}\int_{1/2}^1d_1^8\min\Bigl\{\frac{\varepsilon^5}{d_1^5},d_1^5\Bigr\}dr,\\
\mathcal G(g_8)^2&\le C\int_0^{1/2}r\min\Bigl\{\frac{\varepsilon^3}{r^3},1\Bigr\}dr+C\int_{1/2}^1d_1^6\min\Bigl\{\frac{\varepsilon^3}{d_1^3},d_1^3\Bigr\}dr,\\
\mathcal G(g_9)^2&\le C\int_0^{1/2}r^3\min\Bigl\{\frac{\varepsilon^3}{r^3},1\Bigr\}dr+C\int_{1/2}^1(\varepsilon^2d_1^2+d_1^4)\min\Bigl\{\frac{\varepsilon^3}{d_1^3},d_1^3\Bigr\}dr,
\end{aligned}
\]
and, for $i=2,4$,
\[
\begin{aligned}
\mathcal G(g_3)^2+\mathcal G(g_8)^2&\le C\int_0^1r^5\min\Bigl\{\frac{\varepsilon^3}{r^6},1\Bigr\}dr,\\
\mathcal G(g_6)^2+\mathcal G(g_7)^2&\le\frac{C}{\varepsilon^2}\int_0^1r^9\min\Bigl\{\frac{\varepsilon^5}{r^{10}},1\Bigr\}dr,\\
\mathcal G(g_9)^2&\le C\int_0^1(\varepsilon^2r^3+r^7)\min\Bigl\{\frac{\varepsilon^3}{r^6},1\Bigr\}dr .
\end{aligned}
\]
Splitting the integrals over $(0,1/2)$ at $r=\varepsilon$, those over $(1/2,1)$ at $d_1=\varepsilon^{1/2}$, and those over $(0,1)$ at $r=\varepsilon^{1/2}$, we find that each right-hand side is bounded by $C\varepsilon^2(1+\varepsilon|\log\varepsilon|)\le C\varepsilon^2$. Hence $|I_3|+|I_6|+|I_7|+|I_8|+\varepsilon|\sum_i\int_{\Omega_i}r^{-2}\partial_\eta R_i\,\partial_\eta\theta_i\,\phi\,dxdy|\le C\varepsilon\|\nabla\phi\|$.

Combining (a)--(c) with (\ref{e:R_2}), we obtain (\ref{eq:app-residual}).
\end{proof}

\subsection{Proof of Theorem \ref{thm:scalar}}\label{app:proof}

We use $K$, $c_\ell$, and $\varepsilon_0$ in Proposition \ref{prop:app-coercivity}, and we consider a weak solution $u\in H^1_0(\Omega)$ of (\ref{e:Burgers_scalar}), that is,
\[
\varepsilon\int_\Omega\nabla u\cdot\nabla\phi\,dxdy+\int_\Omega uDu\,\phi\,dxdy=\int_\Omega f\phi\,dxdy,
\qquad\phi\in H^1_0(\Omega).
\]
We first assume $0<\varepsilon\le\varepsilon_0$ and set
\begin{equation}\label{e:difference_sol_pri}
w'=u-U^{\mathrm{tr}}_\varepsilon\in H^1_0(\Omega).
\end{equation}
Subtracting (\ref{e:R}) with $V=U^{\mathrm{tr}}_\varepsilon$ from the weak formulation, we find, for $\phi\in H^1_0(\Omega)$,
\[
\varepsilon\int_\Omega\nabla w'\cdot\nabla\phi\,dxdy+\int_\Omega\bigl(U^{\mathrm{tr}}_\varepsilon Dw'+w'DU^{\mathrm{tr}}_\varepsilon+w'Dw'\bigr)\phi\,dxdy
=-\langle\mathcal R(U^{\mathrm{tr}}_\varepsilon),\phi\rangle .
\]
We take $\phi=w'$. Since $H^1_0(\Omega)\subset L^4(\Omega)$, an approximation of $w'$ in $H^1(\Omega)$ by functions in $C^\infty_c(\Omega)$ shows that $w'^2,w'^3\in W^{1,1}_0(\Omega)$ and $w'^2Dw'=\frac13D(w'^3)$, and hence
\[
\int_\Omega U^{\mathrm{tr}}_\varepsilon\,Dw'\,w'\,dxdy=-\frac12\int_\Omega DU^{\mathrm{tr}}_\varepsilon\,w'^2\,dxdy,
\qquad
\int_\Omega w'^2Dw'\,dxdy=0 .
\]
Therefore,
\begin{equation}\label{e:w_energy_4}
\varepsilon\|\nabla w'\|^2+\frac12\int_\Omega DU^{\mathrm{tr}}_\varepsilon\,w'^2\,dxdy=-\langle\mathcal R(U^{\mathrm{tr}}_\varepsilon),w'\rangle .
\end{equation}
Since $U^{\mathrm{tr}}_\varepsilon DU^{\mathrm{tr}}_\varepsilon-UDU=D(U\varrho+\varrho^2/2)$ with $\varrho=U^{\mathrm{tr}}_\varepsilon-U$, we have
\[
\langle\mathcal R(U^{\mathrm{tr}}_\varepsilon),\phi\rangle
=\langle\mathcal R(U),\phi\rangle+\varepsilon\int_\Omega\nabla\varrho\cdot\nabla\phi\,dxdy-\int_\Omega\Bigl(U\varrho+\frac{\varrho^2}{2}\Bigr)D\phi\,dxdy,
\]
and, thanks to Lemma \ref{lem:app-truncation}, $\|U\|_{L^\infty(\Omega)}\le C$, and Proposition \ref{prop:app-residual}, we have
\begin{equation}\label{e:Thm_pf_8}
|\langle\mathcal R(U^{\mathrm{tr}}_\varepsilon),\phi\rangle|
\le C_3\varepsilon^{1/2}\|r_3^{1/2}\phi\|+C_3\varepsilon\|\nabla\phi\|,
\qquad\phi\in H^1_0(\Omega).
\end{equation}
Using (\ref{eq:app-global-coercivity}), (\ref{e:w_energy_4}), (\ref{e:Thm_pf_8}), and Young's inequality, we find
\[
\begin{aligned}
\frac{\sigma_0}{2}\|r_3^{1/2}w'\|^2+\frac{\kappa_*}{2}\varepsilon\|\nabla w'\|^2
&\le C_3\varepsilon^{1/2}\|r_3^{1/2}w'\|+C_3\varepsilon\|\nabla w'\|\\
&\le\frac{\sigma_0}{4}\|r_3^{1/2}w'\|^2+\frac{\kappa_*}{4}\varepsilon\|\nabla w'\|^2+C_3^2\Bigl(\frac1{\sigma_0}+\frac1{\kappa_*}\Bigr)\varepsilon,
\end{aligned}
\]
and hence
\begin{equation}\label{e:FFFFFFF_FFFFFFF}
\|r_3^{1/2}w'\|^2+\varepsilon\|\nabla w'\|^2\le C\varepsilon .
\end{equation}
Since $w=w'+\varrho$ and $r_3\le\sqrt2$, we deduce from Lemma \ref{lem:app-truncation} that
\[
\|r_3^{1/2}w\|\le\|r_3^{1/2}w'\|+2^{1/4}\|\varrho\|\le C\varepsilon^{1/2},
\qquad
\|\nabla w\|\le\|\nabla w'\|+\|\nabla\varrho\|\le C,
\]
which is (\ref{w_err2}) for $0<\varepsilon\le\varepsilon_0$. For $\varepsilon_0<\varepsilon\le1/2$, the bound $\|\nabla u\|\le C\varepsilon^{-1}\|f\|$ in Remark \ref{rem:thm_scalar} and Lemma \ref{l:tht_est} give $\|\nabla w\|\le C$, and (\ref{w_err2}) follows from the Poincar\'e inequality, since $\varepsilon_0$ depends only on the data.

To prove (\ref{w_err3}), we first observe that
\[
\|w\|_{L^2(\{r_3\geq\delta\})}\leq\delta^{-1/2}\|r_3^{1/2}w\|\leq C\delta^{-1/2}\varepsilon^{1/2}
\]
by (\ref{w_err2}). Near the inflow corner, we use the polar coordinates $(r_3,\eta_3)$ centered at $(1,1)$. Since $w=0$ on the two sides $x=1$ and $y=1$, the Poincar\'e inequality in the angular variable on the interval of length $\pi/2$ gives the Hardy inequality
\begin{equation}\label{e:Hardy_P3}
\int_{\{r_3<1\}}\frac{w^2}{r_3^2}\,dxdy
\leq
\int_{\{r_3<1\}}\frac{1}{4r_3^2}|\partial_{\eta_3}w|^2\,dxdy
\leq
\frac14\|\nabla w\|^2.
\end{equation}
Hence, for $0<\delta<1$,
\begin{equation*}
\|w\|^2
\leq
\delta^2\int_{\{r_3<\delta\}}\frac{w^2}{r_3^2}\,dxdy
+
\delta^{-1}\|r_3^{1/2}w\|^2
\leq
C\delta^2+C\delta^{-1}\varepsilon,
\end{equation*}
where we used $\|\nabla w\|\leq C$. Choosing $\delta=\varepsilon^{1/3}$, we obtain $\|w\|\leq C\varepsilon^{1/3}$, which completes the proof of (\ref{w_err3}).

Finally, the vanishing viscosity estimate (\ref{e:VVL_scalar}) follows from
\[
\|u-u^0\|\le\|w\|+\|\theta\|\le C\varepsilon^{1/3},
\]
the same inequality on $\{r_3\geq\delta\}$, and Lemma \ref{l:tht_est}. This completes the proof of Theorem \ref{thm:scalar}.
\par

\bibliographystyle{amsalpha}

\end{document}